\documentclass[reqno]{amsart}
\usepackage{subcaption}

\usepackage{graphicx}
\usepackage[vflt]{floatflt}
\usepackage{rotating}
\usepackage{pdflscape}

\usepackage[dvipsnames]{xcolor}
\usepackage{colortbl}

\usepackage{mathtools}
\usepackage{nicematrix}
\usepackage{blkarray}
\usepackage{tikz-cd}
\usepackage[all]{xy}

\usepackage[T1]{fontenc}
\usepackage{amssymb}
\usepackage{mathrsfs}
\usepackage{textcomp}

\usepackage{enumitem}
\usepackage{setspace}

\usepackage{todonotes}
\usepackage[normalem]{ulem}
\usepackage{comment}

\usepackage{etoolbox}

\usepackage[hypertexnames=false,
    colorlinks,
    citecolor=red,
    linkcolor=blue,
    pdfstartview=FitB,
    bookmarksopen,
    backref=page]{hyperref}
\usepackage[nameinlink,noabbrev]{cleveref}
\usepackage[depth=3]{bookmark}

\makeatletter
\renewcommand{\l@section}{\@tocline{1}{5pt}{0em}{}{}}
\renewcommand{\l@subsection}{\@tocline{2}{4pt}{1.8em}{}{}}
\renewcommand{\l@subsubsection}{\@tocline{3}{3pt}{4.4em}{}{}}
\makeatother

\newcounter{dummy}
\makeatletter
\newcommand\myitem[1][]{%
  \item[#1]\refstepcounter{dummy}\def\@currentlabel{#1}}
\makeatother

\numberwithin{equation}{section}
\newtheorem{theorem}{Theorem}[section]
\newtheorem{lemma}[theorem]{Lemma}
\newtheorem{proposition}[theorem]{Proposition}

\newtheorem{corollary}[theorem]{Corollary}
\newtheorem*{thm*}{Theorem}

\theoremstyle{definition}
\newtheorem{example}[theorem]{Example}
\newtheorem{remark}[theorem]{Remark}
\newtheorem{definition}[theorem]{Definition}

\AddToHook{env/theorem/begin}{\crefalias{theorem}{theorem}}
\AddToHook{env/lemma/begin}{\crefalias{theorem}{lemma}}
\AddToHook{env/proposition/begin}{\crefalias{theorem}{proposition}}
\AddToHook{env/conjecture/begin}{\crefalias{theorem}{conjecture}}
\AddToHook{env/corollary/begin}{\crefalias{theorem}{corollary}}
\AddToHook{env/remarks/begin}{\crefalias{theorem}{remarks}}
\AddToHook{env/notation/begin}{\crefalias{theorem}{notation}}
\AddToHook{env/exremark/begin}{\crefalias{theorem}{exremark}}
\AddToHook{env/conclremarks/begin}{\crefalias{theorem}{conclremarks}}
\AddToHook{env/example/begin}{\crefalias{theorem}{example}}
\AddToHook{env/remark/begin}{\crefalias{theorem}{remark}}
\AddToHook{env/definition/begin}{\crefalias{theorem}{definition}}
\AddToHook{env/problem/begin}{\crefalias{theorem}{problem}}

\crefname{remarks}{remarks}{remarks}
\Crefname{remarks}{Remarks}{Remarks}

\crefname{notation}{notation}{notations}
\Crefname{notation}{Notation}{Notations}

\crefname{exremark}{extended remark and notation}{extended remarks and notation}
\Crefname{exremark}{Extended Remark and Notation}{Extended Remarks and Notation}

\crefname{conclremarks}{concluding remarks}{concluding remarks}
\Crefname{conclremarks}{Concluding Remarks}{Concluding Remarks}

\crefname{problem}{problem}{problems}
\Crefname{problem}{Problem}{Problems}

\theoremstyle{plain}
\newtheorem{mainthm}{Theorem}

\newtheorem{maincor}[mainthm]{Corollary}

\theoremstyle{definition}

\AddToHook{env/mainthm/begin}{\crefalias{mainthm}{mainthm}}
\AddToHook{env/maincor/begin}{\crefalias{mainthm}{maincor}}
\AddToHook{env/mainprop/begin}{\crefalias{mainthm}{mainprop}}
\AddToHook{env/mainexample/begin}{\crefalias{mainthm}{mainexample}}

\crefname{mainthm}{theorem}{theorems}
\Crefname{mainthm}{Theorem}{Theorems}
\crefname{maincor}{corollary}{corollaries}
\Crefname{maincor}{Corollary}{Corollaries}
\crefname{mainprop}{proposition}{propositions}
\Crefname{mainprop}{Proposition}{Propositions}
\crefname{mainexample}{example}{examples}
\Crefname{mainexample}{Example}{Examples}

\newcommand{\be}{\begin{equation}}
\newcommand{\ee}{\end{equation}}
\newcommand{\bes}{\begin{equation*}}
\newcommand{\ees}{\end{equation*}}

\newcommand{\cA}{\mathcal{A}}
\newcommand{\cB}{\mathcal{B}}
\newcommand{\cC}{\mathcal{C}}

\newcommand{\cE}{\mathcal{E}}
\newcommand{\cF}{\mathcal{F}}

\newcommand{\cH}{\mathcal{H}}
\newcommand{\cI}{\mathcal{I}}
\newcommand{\cJ}{\mathcal{J}}
\newcommand{\cK}{\mathcal{K}}

\newcommand{\cM}{\mathcal{M}}
\newcommand{\cN}{\mathcal{N}}

\newcommand{\cP}{\mathcal{P}}

\newcommand{\cR}{\mathcal{R}}
\newcommand{\cS}{\mathcal{S}}

\newcommand{\cU}{\mathcal{U}}
\newcommand{\cV}{\mathcal{V}}

\newcommand{\cZ}{\mathcal{Z}}

\newcommand{\bC}{\mathbb{C}}
\newcommand{\bD}{\mathbb{D}}

\newcommand{\bF}{\mathbb{F}}
\newcommand{\bH}{\mathbb{H}}

\newcommand{\bM}{\mathbb{M}}
\newcommand{\bN}{\mathbb{N}}

\newcommand{\bT}{\mathbb{T}}

\newcommand{\lip}{\langle}
\newcommand{\rip}{\rangle}
\newcommand{\ip}[1]{\lip #1 \rip}

\DeclareMathOperator*{\sotlim}{\textsc{sot}--lim}

\newcommand{\alg}{\operatorname{alg}}

\newcommand{\diag}{\operatorname{diag}}

\newcommand{\spn}{\operatorname{span}}

\newcommand{\col}{\operatorname{col}}

\newcommand{\fA}{{\mathfrak{A}}}
\newcommand{\fB}{{\mathfrak{B}}}
\newcommand{\fC}{{\mathfrak{C}}}
\newcommand{\fD}{{\mathfrak{D}}}
\newcommand{\fF}{{\mathfrak{F}}}

\newcommand{\fI}{{\mathfrak{I}}}
\newcommand{\fJ}{{\mathfrak{J}}}

\newcommand{\fO}{{\mathfrak{O}}}

\newcommand{\fR}{{\mathfrak{R}}}
\newcommand{\fS}{{\mathfrak{S}}}

\newcommand{\qand}{\quad\text{and}\quad}

\newcommand{\ran}{\operatorname{ran}}

\newcommand{\bmat}[1]{\begin{bmatrix} #1 \end{bmatrix}}

\newcommand{\bsmallmat}[1]{\begin{bsmallmatrix} #1 \end{bsmallmatrix}}

\newcommand{\ba}{{\mathbf{a}}}

\def\C{\mathbb{C}}

\def\D{\mathbb{D}}
\def\cJ{\mathcal{J}}
\def\cK{\mathcal{K}}

\def\bi{\begin{itemize}}
\def\ei{\end{itemize}}

\def\Ga{\Gamma}

\def\nc{\mathrm{nc}}

\def\bpm{\begin{pmatrix}}
\def\epm{\end{pmatrix}}
\newcommand{\bsm}{\left[\begin{smallmatrix}}
\newcommand{\esm}{\end{smallmatrix} \right] }

\def\ba{\begin{eqnarray*}}
\def\ea{\end{eqnarray*}}

\newcommand{\ncSADQ}{\cS\cA(\bD_Q^\nc)}
\newcommand{\SADQ}{\cS\cA(\bD_Q)}

\begin{document}

\title[Jordan jet theory, analytic zero-sets and factorization]
{Jordan Jet theory: a spectral language for analytic zero-sets and factorization}
		
\author{Poornendu Kumar}
\address{Faculty of Mathematics and Physics, University of Ljubljana, Slovenia}
\email{poornendukumar@gmail.com}
	
\author{Jeet Sampat}
\address{Department of Mathematics, University of Manitoba, Winnipeg, Canada}
\email{Jeet.Sampat@umanitoba.ca}

\makeatletter
\renewcommand{\@setauthors}{%
  \vspace{1.5em}
  \begin{center}
    \footnotesize
    \textsc{Poornendu Kumar}\\[0.3em]
    Faculty of Mathematics and Physics,
    University of Ljubljana, Slovenia\\
    Email: \href{poornendu.kumar@fmf.uni-lj.si}
                {\texttt{poornendu.kumar@fmf.uni-lj.si}}\\[1.2em]
    \textsc{Jeet Sampat}\\[0.3em]
    Department of Mathematics,
    University of Manitoba, Winnipeg, Canada\\
    Email: \href{mailto:Jeet.Sampat@umanitoba.ca}
                {\texttt{Jeet.Sampat@umanitoba.ca}}
    \vspace{0.5em}
  \end{center}%
}
\let\@setaddresses\@empty
\makeatother

\subjclass[2020]{Primary 47A48, 32A60;
Secondary 47A10, 47A13, 47A15, 32A08.}

\keywords{Jordan jet theory, analytic zero-sets,
Schur--Agler class, noncommutative function theory,
Riesz factorization, minimal unitary realizations.}

\thanks{The first named author's work was performed within the project COMPUTE, which is funded within the QuantERA II Programme that has received funding from the EU’s H2020 research and innovation programme under Grant Agreement No.~101017733}

\begin{abstract}
    We develop a theory of Jordan jets that extends classical spectral analysis using Jordan chains to linear operator pencils in several commuting and freely noncommuting variables. For Schur--Agler functions on general matrix unit balls, we show that the zeros and their orders of vanishing are completely characterized by the spectral data of any unitary transfer-function realization. In the noncommutative setting, this correspondence reveals a rigidity phenomenon relating homogeneous and directional orders of vanishing.

    Using Jordan jets, we construct canonical state-space decompositions that yield local and global factorizations preserving the zero structure, including orders of vanishing. The resulting zero-carrying factors admit an extremal characterization relative to the chosen realization. These results provide a realization-theoretic extension of classical Riesz factorization to several commuting and noncommuting variables.

    On the noncommutative unit column ball, we obtain spectral characterizations of inner, outer, singular inner, and noncommutative Blaschke functions. We establish a geometric analogue of the classical Blaschke condition, characterizing precisely which collections of zero pairs arise from noncommutative Schur--Agler functions nonzero at the origin, and explicitly reconstruct the associated Blaschke functions. This leads, in particular, to the construction of nonrational Blaschke functions that are irreducible even within the Schur--Agler class.

    Finally, we use Jordan jet equations to develop an algebraic approach to constructing unitary realizations of rational inner functions on the polydisk with prescribed coordinate profiles.
\end{abstract}

\maketitle

\newpage
\tableofcontents
\newpage

\section{Introduction to Jordan jets}

The notion of a Jordan chain is fundamental in linear algebra, operator theory and spectral theory, as it encodes the generalized eigenstructure
of a linear operator. Its extensions to matrix polynomials and
analytic operator-valued functions have found applications in
diverse areas of mathematics, ranging from 
differential equations, linear systems, and perturbation theory
to the spectral analysis of non-selfadjoint operators,
elliptic boundary-value problems, and nonlinear eigenvalue
problems; see, for instance,
\cite{Gohberg-Lancaster-Rodman,Kato,Keldysh1971,
Kozlov-Mazya-Rossmann,Guttel-Tisseur, Nagy-Foias-Book}
and the references therein.

Our point of departure is a connection between these classical
spectral objects and the zero structure of holomorphic functions.
To illustrate this connection, consider a nonzero Schur function
$f$ on the unit disk $\bD$ with a unitary transfer-function
realization
\[
    f(z)=A+zB(I-zD)^{-1}C,\qquad z\in\bD,
\]
where $U=\bsmallmat{A&B\\C&D}$ is unitary on
$\bC\oplus\cH$. The zeros of $f$ in $\bD$ coincide with the eigenvalues
of $D^*$ lying in $\bD$; see, for instance,
\cite[Theorem~1.1]{Kumar-Sampat}. Moreover, a zero
$\lambda$ of order $m$ gives rise to a maximal Jordan chain satisfying
\begin{equation}\label{eq:Jordan.chain.disk.1}
    (D^*-\lambda I)v_0=0,\quad
    (D^*-\lambda I)v_k=v_{k-1},\quad 1\leq k<m,
\end{equation}
with $v_0\ne0$; see
\Cref{thm:commutative.spectral.char.zero.orders}
for the multivariable counterpart.
Thus, the eigenvalues of $D^*$ locate the zeros of $f$,
while the lengths of maximal Jordan chains encode their
multiplicities.

In \cite{Kumar-Sampat}, we extended the spectral characterization
of zeros to holomorphic functions in several commuting and
freely noncommuting variables. This naturally raises the
question of whether their orders of vanishing can likewise
be recovered from generalized spectral data. It turns out that in several
variables, however, the structure of higher-order vanishing
is considerably richer, and its spectral description
requires a suitable analogue of classical Jordan chains. Therefore, we develop a theory of normalized
\emph{Jordan jets} for linear operator pencils in several
commuting and freely noncommuting variables. Beyond establishing
a spectral characterization of orders of vanishing, we
demonstrate the effectiveness of this theory in addressing
two fundamental directions in function theory: the factorization
of holomorphic functions and the construction of minimal
unitary realizations.

The passage from commuting to noncommuting variables has been
motivated by developments in complex analysis, operator theory,
operator algebras, and free probability. The foundations of
noncommutative (NC) function theory go back to the work of Taylor
\cite{Taylor-NC-functional-calc,Taylor-NC-functions}
and Voiculescu \cite{Voiculescu,Voiculescu2}, with subsequent
developments by Davidson and Pitts \cite{Davidson-Pitts},
Popescu \cite{Popescu-JFA-2006}, Helton, Klep, and McCullough
\cite{Helton-Klep-McCullough-JFA,Helton-Klep-McCullough-JMAA},
Agler and McCarthy
\cite{Agler-McCarthy-AJM,Agler-mcCarthy-2006},
and Kaliuzhnyi-Verbovetskyi and Vinnikov
\cite{Vinnikov-Verbovetskyi-book}.
Further developments include the study of algebras of bounded
NC functions and the geometry of NC varieties by Salomon,
Shalit, and Shamovich
\cite{Salomon-Shalit-Shamovich-algebras-1,
Salomon-Shalit-Shamovich-algebras-2},
as well as the study of NC Hardy spaces and factorization by Jury, Martin, and Shamovich
\cite{Jury-Martin-Shamovic-Blaschke,JMS-rational-Fock,Augat-Martin-Shamovich-TFR},
and NC Herglotz functions by Pascoe \cite{Pascoe-Her}. Of particular relevance to the present work is the connection between NC function theory and transfer-function realizations, as developed by Ball and Bolotnikov \cite{Ball-Bolotnikov-NC2007}, Ball, Bolotnikov and Fang \cite{Ball-Bolotnikov-Fang-TFR}, and Ball, Marx and Vinnikov \cite{Ball-Marx-Vinnikov-NCTFR,
Ball-Marx-Vinnikov-JFA-2016}.
Such realizations provide a framework in which the analytic
and geometric properties of NC functions can be investigated
through the spectral and algebraic properties of operators
on auxiliary state spaces.

We recall the relevant notions in \Cref{sec:preliminaries}.
For now, let $\cU$ and $\cV$ be finite-dimensional Hilbert spaces,
and let $Q_1,\ldots,Q_d\in\cB(\cU,\cV)$ be linearly independent.
The linear map $
    Q(z)=\sum_{j=1}^d z_jQ_j,$ for $ z\in\bC^d,$
defines the matrix unit ball
$\bD_Q=\{z\in\bC^d:\|Q(z)\|<1\}$ and its NC counterpart
\[
    \bD_Q^\nc
    =\bigsqcup_{n\in\bN}
    \Big\{X\in M_n(\bC)^d:
    \Big\|\textstyle\sum_j X_j\otimes Q_j\Big\|<1\Big\}.
\]
The diagonal map $Q(z)=\operatorname{diag}(z_1,\ldots,z_d)$
and the column map $Q(z)=[z_1 \cdots z_d]^t$ give the polydisk
and the Euclidean unit ball, respectively, together with
their NC analogues, the NC polydisk $\fD^d$ and the NC column ball $\fC_d$.

We work with the Schur--Agler classes $\SADQ$ and $\ncSADQ$.
In the NC case, this is precisely the closed unit ball of
$H^\infty(\bD_Q^\nc)$ (see \cite[Corollary~3.2]{Ball-Marx-Vinnikov-NCTFR}),
whereas in the commuting setting, it is well known that it may be
a proper subclass of the corresponding Schur class.
A fundamental feature of these classes is that their
functions admit unitary transfer-function realizations
of the form
\begin{align*}
    F(X)=I_n\otimes A+
    (I_n\otimes B) (Q(X) \otimes I_\cH)
    \big[I-(I_n\otimes D)(Q(X) \otimes I_\cH)\big]^{-1}
    (I_n\otimes C),
\end{align*}
where $U=\bsmallmat{A&B\\C&D}:\bC\oplus(\cV\otimes\cH)\to\bC\oplus(\cU\otimes\cH)$ is unitary. Conversely, such a realization gives a Schur--Agler function. The NC case can be found in \cite[Theorem 3.1]{Ball-Marx-Vinnikov-NCTFR} and the commuting one in \cite[Theorem 3]{Ambrozie-Timotin-vonNeumann-inequality}.

In the commuting setting, the entire zero structure of a holomorphic
function is described by its zero set and the associated
orders of vanishing. In the NC setting, several notions of zeros arise naturally. The ordinary zero set consists of
tuples $X$ for which $F(X)=0$, as in the study of NC varieties
and their function algebras
\cite{Salomon-Shalit-Shamovich-algebras-1,
Salomon-Shalit-Shamovich-algebras-2,Sampat-Shalit-JFA}.
The larger \emph{determinantal zero set} consists of tuples
for which $\det F(X)=0$ and appears in the study of free loci
and NC factorization
\cite{Helton-Klep-Volcic-free-loci,Jury-Martin-Shamovic-Blaschke}.
The kernels $\ker F(X)$ carry further information, recorded
by the (right) zero pairs $(\Lambda,y)$ with $0\ne y\in\ker F(\Lambda)$.
Such directional zero data already play a central role in factorizations for the NC Hardy space \cite{Jury-Martin-Shamovic-Blaschke}.

For our spectral correspondence, we distinguish the homogeneous order $m_\Lambda$ associated with exact zeros, i.e., $F(\Lambda) = 0$ from the directional homogeneous order $m_{\Lambda,y}$ associated with zero-pairs, i.e., $F(\Lambda)y = 0$. Both these homogeneous orders arise naturally from the \emph{NC Taylor--Taylor expansion}; see \Cref{def:NC.homogeneous.order}, and reduce to the standard notion of homogeneous orders in the commutative case \cite[\S 1.1.6]{Rudin-Book-Polydisk}. The spectral correspondence in our earlier work \cite{Kumar-Sampat} identifies any determinantal zero $\Lambda$ with the nontriviality of $\ker [(I_n\otimes D^*)-(Q(\Lambda) \otimes I_\cH)]$. To extend this correspondence up to orders of vanishing, we
introduce normalized \emph{$Q$-Jordan jets}. In the commuting
setting the $Q$-Jordan jet at a zero $\lambda$ consists of vectors $v_\alpha \in \cU\otimes\cH$, $\alpha = (\alpha_1, \dots, \alpha_d) \in \bN_0^d$, satisfying $[D^*- (Q(\lambda) \otimes I_\cH)]v_0=0$, $C^*v_0=1$ and
\[
    [D^*- (Q(\lambda) \otimes I_\cH)]v_\alpha
    =\sum_{j \, : \, \alpha_j > 0}
       \widehat Q_jv_{\alpha-e_j},\quad
    C^*v_\alpha=0,\quad 1\leq|\alpha|<m.
\]
Here, $\widehat Q_j=Q_j\otimes I_\cH$ and $e_j \in \bN_0^d$ has $1$ in the $j$th position and $0$ elsewhere. Note that these relationships reduce to the standard Jordan chains as in \eqref{eq:Jordan.chain.disk.1} for $\bD_Q = \bD$. In the NC setting, these vectors are replaced by ordered multilinear maps reflecting the NC Taylor--Taylor expansion; see \Cref{def:NC.Q-Jordan.type.chains,def:commutative.Jordan.jets}. Our first main result makes the connection precise: orders of vanishing are exactly the maximal lengths of the corresponding normalized Jordan jets.

\begin{mainthm}\label{main:Jordan.jets}
    Let $F\in\ncSADQ$ be nonzero. For every unitary realization of $F$, $(\Lambda,y)$ is a zero-pair for $F$ with directional homogeneous order $m_{\Lambda,y}$ if and only if the corresponding $Q$-eigenvector $\vec v_0$, normalized by $(I_n\otimes C^*)\vec v_0=y$, initiates a unique maximal NC $Q$-Jordan jet of length $m_{\Lambda,y}$. Moreover,
    \begin{equation}\label{eq:NC.directional.hom.order.+1}
        m_{\Lambda,y}\in\{m_\Lambda,m_\Lambda+1\}.
    \end{equation}
    In the commuting setting, the order of a zero
    likewise equals the maximal length of its
    normalized $Q$-Jordan jet.
\end{mainthm}

Equation \eqref{eq:NC.directional.hom.order.+1} showcases an intrinsic rigidity in the NC case: in a direction $0 \neq y$, the directional homogeneous order of a zero $\Lambda$ can only be increased by at most one. See \Cref{prop:NC.homogeneous.order.characterization} and \Cref{thm:NC.spectral.char.of.order,thm:commutative.spectral.char.zero.orders} for the full characterization. We next apply this spectral correspondence to obtain a concrete procedure for factorization of holomorphic functions.

\subsection{Main factorization results}

One of our principal motivations is the classical Riesz factorization
theorem, which asserts that a nonzero bounded holomorphic function on $\mathbb D$ can be written as
\[
    f=bg,
\]
where $b$ is the Blaschke product associated with its zeros,
counted with multiplicity, and $g$ is bounded and zero-free.
This factorization and its Hardy-space counterparts play a
central role in studying invariant subspaces, interpolation, and extremal
problems; see \cite{Duren-Book}. The separation of zeros from
a zero-free factor has also been studied in several complex
variables, notably by Ahern and Rudin \cite{AhernRudin1972}.
We ask how this separation can be carried out in Schur--Agler
classes on general matrix unit balls, including the kernel
and higher-order data that arise in the NC setting.

Passing from zero data to factorization requires a splitting of the unitary realization along admissible pairs of subspaces as shown in \Cref{thm:NC.factorization}. We apply this splitting to the local and global admissible spaces $\cJ_\Lambda$ and $\cJ_\cZ$ (see \Cref{def:local.NC.Q-Jordan.and.admissible.space}), respectively, obtained as certain invariant subspaces generated by the Jordan jets.

\begin{mainthm}\label{main:zero.factorization}
    Let $F\in\ncSADQ$ with $F(0)\ne0$ correspond to a unitary colligation $U = \bsmallmat{A & B \\ C & D}$ as above.
    \begin{enumerate}
        \item[(i)] For every determinantal zero $\Lambda$ of $F$, the local admissible subspace $\cJ_\Lambda$ gives a factorization $F = G_\Lambda b_\Lambda$ with $G_\Lambda, b_\Lambda \in \ncSADQ$, $b_\Lambda(0) > 0$ and $G_\Lambda$ invertible in a uniformly open neighborhood of $\Lambda$.

        \item[(ii)] Similarly, the global admissible subspace $\cJ_\cZ$ yields the factorization $F = Gb$ with $G, b \in \ncSADQ$, $G$ invertible on $\bD_Q^\nc$,
        \[
            \ker F(X)=\ker b(X), \quad \forall X\in\bD_Q^\nc, \qand b(0)=\sqrt{1-\|P_{\cJ_\cZ}C\|^2}>0.
        \]
    \end{enumerate}
Moreover, $b_\Lambda$ and $b$ are the unique maximizers for $b'_\Lambda(0)$ and $b'(0)$, respectively, across all such admissible factorizations $F = G' b' = G_\Lambda' b_\Lambda'$ for a fixed $U$.
\end{mainthm}

\Cref{thm:NC.local.factorization.main,thm:NC.global.factorization.main} record the proof of \Cref{main:zero.factorization} along with further properties of both these factorizations. The commutative analogues of \Cref{main:zero.factorization} are established in
\Cref{thm:comm.factorization.local,thm:comm.factorization.global}.
In particular, when specialized to the unit disk, the factors
$b_\Lambda$ and $b$ recover the corresponding elementary
Blaschke factor (with multiplicity) and the Blaschke product,
respectively. Moreover, we obtain an operator-theoretic interpretation of the classical Blaschke condition in terms of the spectral
data of $D^*$; see \Cref{cor:disk.Blaschke.factorization}.

As is well known, Riesz factorization is the first step in obtaining
the canonical inner--outer factorization of Hardy-space functions
\cite[Chapter~3]{Duren-Book}. Such a factorization is a special feature
of Hardy spaces on $\mathbb D$ and does not hold in general.
For a counterexample in the Hardy space on $\bD^2$, see
\cite[Chapter~4]{Rudin-Book-Polydisk}. For the free Hardy space over the unit NC row-ball, however, Jury, Martin, and Shamovich established the Blaschke--singular--outer factorization \cite{Jury-Martin-Shamovic-Blaschke}. Using \Cref{main:zero.factorization}, we recover the right-multiplier version of their factorization on the NC column ball $\fC_d$; see \Cref{thm:outer-singular-blaschke.factor}, and provide a spectral characterization of each factor with respect to any given unitary realization; see \Cref{cor:characterization.outer.singular.Blaschke}. To this end, we must consider determinantal zeros at the separable infinite-dimensional level as well, so we obtain the corresponding global admissible subspace $\cJ_\cZ^\infty$. The spectral characterization also depends on the maximal \emph{pure} subspace $\cM_U$ of the state operator $D$ in $\cH$; see \eqref{eq:maximal.pure.subspace} for a precise definition of $\cM_U$. This leads to our third main result.

\begin{maincor}\label{main:state.OSB}
    Let $F\in\cS\cA(\fC_d)$ satisfy $F(0)\ne0$. For any unitary realization $U$ of $F$, the admissible spaces $\cJ_\cZ^\infty\subseteq\cM_U$ give the factorization $F=\fO\fI=\fO\fS\fB$, with $\fI(0),\fS(0),\fB(0)>0$. These factors depend only on $F$ and not on the starting realization $U$. Moreover,
    \begin{enumerate}
        \item $F$ is outer if and only if
        $\cM_U=\{0\}$.

        \item $F$ is inner if and only if
        $\cM_U$ reduces each $D_j$ and
        $D|_{(\cM_U^\perp)^d}$ is unitary.

        \item $F$ is singular inner if and only if
        the condition in \textup{(2)} holds and
        $\cJ_{\cZ}^\infty=\{0\}$.

        \item $F$ is NC Blaschke if and only if
        the condition in \textup{(2)} holds and
        $\cJ_{\cZ}^\infty=\cM_U$.
    \end{enumerate}
\end{maincor}

\subsection{Further applications of Jordan jet theory}

We present two more applications of Jordan jet theory, the first of which concerns an NC generalization of the classical Blaschke condition. As mentioned above, in \Cref{cor:disk.Blaschke.factorization} we obtain a spectral interpretation of the Blaschke condition on $\bD$. The same argument can be applied for the NC column-ball $\fC_d$ to obtain a precise geometric NC Blaschke condition that characterizes the determinantal zero-variety of functions in $\cS\cA(\fC_d)$.

Let $\cP$ be a collection of pairs $(\Lambda,y)$, where $\Lambda \in \fC_d$ and $y \neq 0$ is a vector at the same level as $\Lambda$. For each finite ordered list $E=((\Lambda_i,y_i))_{i=1}^N$ from $\cP$, put $\Lambda_E=\oplus_i\Lambda_i$, $y_E=[y_1\cdots y_N]^t$. Let $G_E$ be the unique positive trace-class solution of the \emph{Stein equation} $G_E=y_Ey_E^*+\sum_j\Lambda_{E,j}G_E\Lambda_{E,j}^*$. As $G_E \succeq y_E y_E^*$, we can define
\begin{equation*}
    a(E) = \max \{t \in [0,1] \ : \ (1-t^2)G_E \succeq y_E y_E^*\}, \quad a(\varnothing) = 1.
\end{equation*}
Let $E_j$ be the list of the first $j$ pairs from $E$, with $E_0=\varnothing$. Then, the \emph{Blaschke cost} of the list $E$ and of $\cP$, respectively, is defined as
\begin{equation*}
    \cC(E) = \sum_{j = 1}^N \left( 1 - \frac{a(E_j)}{a(E_{j-1})} \right) \qand \cC(\cP) = \sup_{E} \cC(E).
\end{equation*}
Set $a(\cP)=\inf_E a(E)$ and $\cC(E)=+\infty$ if some $a(E_j)=0$. On $\bD$, zeros are counted with multiplicities $m_\lambda$. We show in \Cref{eg:disk.Blaschke.condition} (ii) that the cost $\cC(\cP)$ and $a(\cP)$ recover the classical Blaschke quantities $\sum_\lambda m_\lambda(1-|\lambda|)$ and $\prod_\lambda|\lambda|^{m_\lambda}$, respectively. When $a(\cP)>0$, we define the \emph{saturation} $\widehat{\cP}$ of $\cP$ to consist of all pairs that can be adjoined to $\cP$ without decreasing $a(\cP)$; see \Cref{def:NC.Blaschke.cost.saturation}. In essence, the saturation condition $\widehat \cP = \cP$ ensures that all zeros that are forced by an NC holomorphic function in $\cS\cA(\fC_d)$ are present in $\cP$ already, counting multiplicities.

Our \Cref{thm:NC.Blaschke.condition} then characterizes exactly when $\cP$ is the zero-pair collection $\cP_\fB$ of an NC Blaschke function $\fB$.

\begin{mainthm}\label{main:NC.Blaschke}
    For every zero-pair collection $\cP$ from $\fC_d$ with $\cC(\cP)<\infty$, there is a unique NC Blaschke $\fB \in \cS\cA(\fC_d)$ such that $\fB(0)=a(\cP)>0$ and $\cP_\fB=\widehat{\cP}$. Also, $\cP=\cP_F$ for some $F\in \cS\cA(\fC_d)$ with $F(0)\ne0$ if and only if $\cC(\cP)<\infty$ and $\widehat{\cP}=\cP$.
\end{mainthm}

We then use the NC Blaschke condition to construct a family of NC Blaschke functions on $\fC_2$ that showcases a sharp departure from the unit disk case. For $\alpha_n\geq0$ with
$0<\alpha=\sum_n\alpha_n<\infty$ and $w_n=12^n1$, let
\[
    \fB(Z)=\frac{1}{\sqrt{1+\alpha}}
    \Big[I-\sum_{n \in \bN}\alpha_n Z^{w_n}
    (\sqrt{1+\alpha_n}I-Z^{w_n})^{-1}\Big].
\]
In \Cref{prop:Blaschke.atom.family}, we show that $\fB$ is an NC Blaschke atom on $\fC_2$, and it is rational exactly when $(\alpha_n)$ has finite support. Here an atom is a  nonconstant inner function that cannot be factored into two nonconstant inner functions. On $\bD$, every Blaschke atom is a M\"obius map--a simple rational function.

Finally, we apply our Jordan jet theory to the construction
of minimal unitary realizations of certain rational inner functions (RIF)
in the Schur--Agler class on $\mathbb{D}^d$. The existence of finite-dimensional unitary realizations is well known \cite[Theorem~2.9]{Knese2011}. More precisely, one can choose a finite-dimensional state space
$\cH=\bigoplus_{j=1}^d\cH_j$ in the realization formula, where
each $\cH_j$ is the state space associated with the coordinate
variable $z_j$ (see the discussion surrounding \eqref{eq:coordinate.profile.decomp}). The tuple $(\dim\cH_1,\ldots,\dim\cH_d)$
is called the coordinate profile of the realization. Determining a
realization of minimal dimension, however, remains a subtle
problem. Combining the Jordan jet equations with a determinantal
representation for RIFs in $\cS\cA(\bD^d)$ (\Cref{thm:jet.algorithm.SARIF}), we
develop an algebraic approach to constructing unitary
realizations with prescribed coordinate profiles, without
explicitly constructing \emph{Agler decompositions}. We consider the family of RIFs on $\bD^d$ given by
\[
    F_d(z)=
    \frac{d\prod_{j=1}^d z_j-\sum_{j=1}^d\prod_{k\ne j}z_k}
         {d-\sum_{j=1}^d z_j},
    \qquad d\geq2.
\]
By \cite[Corollary~5.7]{Grinshpan-Kaliuzhnyi-Woerdeman}, $F_d\in \cS\cA(\mathbb D^d)$.
For $F_3$, the minimal coordinate profile $(2,2,2)$ is
known from Knese's lower bound
\cite[Theorem~2.11]{Knese2011} and the construction of
Bickel and Knese
\cite[Theorem~1.12 and the discussion following it]{BickelKnese2013}.
Our approach yields an explicit $7\times7$ unitary colligation
attaining this minimum. The proof is contained within the discussion in \Cref{app:unitary.F4}.

\begin{mainthm}\label{main:finite.Jordan}
    $F_3$ has minimal unitary
    size $7$ with profile $(2,2,2)$, and the following $7 \times 7$ matrix is an exact unitary colligation for it:
    \[
        U_3=\bmat{
            0&b&b&b\\
            c&D_0&D_1&D_{-1}\\
            c&D_{-1}&D_0&D_1\\
            c&D_1&D_{-1}&D_0},
    \]
    where $c=\frac{1}{\sqrt3}\bmat{1\\0}$, $b=-\frac{1}{\sqrt3}\bmat{0&1}$, $D_0=\frac13\bmat{1&1\\0&1}$ and 
    \begin{align*}
        D_{\pm 1}=\frac16\bmat{
            -1\pm\sqrt3&-1\pm\sqrt3\\
            3\mp\sqrt3&-1\pm\sqrt3}.
    \end{align*}
    Furthermore, $F_4$ and $F_5$ admit exact unitary realizations of sizes $13$ and $21$, with coordinate profiles $(3,3,3,3)$ and $(4,4,4,4,4)$, respectively.
\end{mainthm}

\section*{AI declaration}

ChatGPT-6 Sol assisted in computations and proof checking for this article. It helped with the construction of zero-pairs via the cycle matrices in \Cref{prop:Blaschke.atom.family} and aided in solving a large number of matrix equations through Python scripts in \Cref{app:unitary.F4}. All the proofs and ideas presented are those of the authors who wrote the final article and take full responsibility for the content of this article.

\section{Preliminaries}\label{sec:preliminaries}

In this article we shall consider both commutative and noncommutative (NC for short) spaces of analytic functions. As our techniques are valid in both these settings, it would be convenient to establish all the proofs in the language of NC function theory and then pick out the steps directly from these proofs to apply for the commutative counterparts. To this end, let us set up the notations used throughout this article, starting with the basics of NC function theory.

\subsection{Function Theory on NC matrix unit balls}
\label{sec:NC.operator.balls}

We recall some basic notions from noncommutative function
theory, following
\cite{Agler-mcCarthy-2006,Vinnikov-Verbovetskyi-book}.
For $n,m\in\mathbb N$, let $M_{n\times m}$ denote the space
of all $n\times m$ matrices with complex entries, and write
$M_n=M_{n\times n}$. For $d\in\mathbb N$, define the
\emph{NC universe}
\[
    \mathbb M^d
    :=
    \bigsqcup_{n\in\mathbb N}M_n^d
    =
    \bigsqcup_{n\in\mathbb N}
    \left(M_n\otimes\mathbb C^d\right).
\]
An element $X\in\mathbb M^d$ is a $d$-tuple
$X=(X_1,\ldots,X_d)$, where $X_1,\ldots,X_d\in M_n$
for some fixed, but arbitrary, $n\in\mathbb N$.
More generally, if $\mathcal U$ and $\mathcal V$ are
Hilbert spaces, let
\[
    \mathcal B(\mathcal U,\mathcal V)_{\mathrm{nc}}
    :=
    \bigsqcup_{n\in\mathbb N}
    \mathcal B
    \left(
        \mathbb C^n\otimes\mathcal U,
        \mathbb C^n\otimes\mathcal V
    \right)
    =
    \bigsqcup_{n\in\mathbb N}
    \left(M_n\otimes\mathcal B(\mathcal U,\mathcal V)\right).
\]
For $\Omega\subseteq\mathbb M^d$ and $n\in\mathbb N$,
the $n$th level of $\Omega$ is defined by
$\Omega(n):=\Omega\cap M_n^d$.
We say that $\Omega$ is an \emph{NC set} if it is closed
under direct sums; that is, if $X\in \Omega(n)$ and
$Y\in\Omega(m)$, then
\[
    X\oplus Y
    :=
    (X_1\oplus Y_1,\ldots,X_d\oplus Y_d)
    \in\Omega(n+m).
\]
Each $M_n^d$ is equipped with the supremum norm $$\|X\|_\infty := \max_{1\leq j\leq d}\|X_j\|,$$ and $\mathbb M^d$ is equipped with the disjoint-union topology, also called the \emph{finite topology}; thus, $\Omega\subseteq\mathbb M^d$ is open if and only if $\Omega(n)$ is open in $M_n^d$ for every $n\in\mathbb N$. An \emph{NC domain} $\Omega$ is then an open NC set in $\bM^d$.

Let $\mathcal U$ and $\mathcal V$ be Hilbert spaces, and let $\Omega\subseteq\mathbb M^d$ be an NC domain. A map $f:\Omega\longrightarrow \bM^1$ is called an \emph{NC function} if the following conditions hold:
\begin{enumerate}[itemsep=2mm]
    \item
    If $X\in\Omega(n)$, then
    $$f(X)\in M_n.$$

    \item
    If $X\in\Omega(n)$ and $Y\in\Omega(m)$, then $$f(X\oplus Y)=f(X)\oplus f(Y).$$
    \item
    If $X\in\Omega(n)$, $S\in\mathrm{GL}_n(\mathbb C)$, and $S^{-1}XS := (S^{-1}X_1S,\ldots,S^{-1}X_dS)\in\Omega(n)$, then $$f(S^{-1}XS) = S^{-1} f(X) S.$$
\end{enumerate}
A remarkable feature of NC functions is that every locally bounded NC function is automatically holomorphic at each matrix level (see \cite[Chapter 7]{Vinnikov-Verbovetskyi-book}), in the sense that the following limit exists for all $X\in\Omega(n)$ and directions $Y\in M_n^d$, with $t \in \bC$ small enough so that $X + tY \in \Omega$:
\begin{equation*}
    \lim_{t \to 0} \frac{f(X + t Y) - f(X)}{t}.
\end{equation*}
Let us now introduce the function spaces of primary interest to us. Consider a linear homogeneous map $$Q(Z)=\sum_{j=1}^d Z_jQ_j : \bM^d \to \cB(\cU,\cV)_{\nc},$$ where $\cU,\cV$ are finite-dimensional and the coefficients $Q_1,\ldots,Q_d \in \cB(\cU,\cV)$ are linearly independent. It is to be interpreted functionally as $Q(X) = \textstyle\sum_j X_j \otimes Q_j$ for all $X \in \bM^d$. We then define the corresponding \emph{NC matrix unit ball} $\bD_Q^{\nc}$ as
\[
    \bD_Q^\nc=\bigsqcup_{n \in \bN}\bD_Q^\nc(n), \quad \bD_Q^\nc(n)
    =
    \{X\in M_n^d:\|Q(X)\|<1\}.
\]
The NC unit polydisk $\fD^d$ and the NC unit column-ball $\fC_d$, given by
\[
    \fD^d := \{X\in\mathbb M^d:\|X\|_\infty<1\} \qand \fC_d := \Big\{
        X\in\mathbb M^d:
        \textstyle \sum_j X_j^*X_j<I
    \Big\},
\]
are examples of NC matrix unit balls. Indeed, $\fD^d$ corresponds to the linear map $Q_{\diag} = \diag(Z_1, \dots, Z_d)$ and $\fC_d$ corresponds to $Q_{\col} = \col(Z_1, \dots, Z_d)$. For $\fD^d$, the $Q_j$'s are the standard matrix units $E_{jj} \in \cB(\bC^d)$ and for $\fC_d$ they are equivalent to the standard orthonormal vectors when regarded as column operators $e_j \in \cB(\bC, \bC^d)$.

It is easy to verify that $\bD_Q^\nc$ is always a \emph{uniformly open NC set} (see \cite[Proposition 2.6]{Sampat-Shalit-JMAA}). Here, the uniformly open NC topology on $\bM^d$ is generated by
\[
    B^{\mathrm{uni}}(\Lambda,\delta)
    =
    \bigsqcup_{m\in\bN}
    \left\{
        X\in M_{mn}^d:
        \|X-(I_m\otimes\Lambda)\|_\infty<\delta
    \right\}, \quad \Lambda\in M_n^d,\quad\delta>0.
\]
On a uniformly open NC domain, an NC function is
\emph{uniformly locally bounded} if every point has a
uniformly open neighborhood on which its values are bounded
uniformly over all matrix levels. Such a function is uniformly NC analytic. In particular, if it is bounded on
$B^{\mathrm{uni}}(\Lambda,\delta)$, it exhibits an NC Taylor--Taylor
series about $\Lambda$, which converges absolutely and uniformly
on $B^{\mathrm{uni}}(\Lambda,r)$ for every $0<r<\delta$;
see \cite[Theorems~7.21 and~8.11]{Vinnikov-Verbovetskyi-book}. We introduce the full NC Taylor--Taylor expansion in \Cref{subsec:homogeneous.order.Jordan.jet} where it is used to study homogeneous orders of NC determinantal zeros. For now, we content ourselves with the knowledge that an NC function $F : \bD_Q^{\nc} \to \bM^1$ being uniformly analytic on $\bD_Q^{\nc}$ implies that it exhibits an NC power-series centered at the scalar origin $0$ (see \cite[Theorem 7.21]{Vinnikov-Verbovetskyi-book}). To this end, let $\bF_d^+$ be the collection of all \emph{words} $w = w_1 \dots w_k$ of \emph{length} $|w|:=k\in\bN_0$ in the \emph{alphabet} $\{1,\ldots,d\}$, including the empty word $\emptyset$. Write $X^w=X_{w_1}\cdots X_{w_k}$, with $X^\emptyset=I_n$ at level $n$. For a uniformly analytic $F:\bD_Q^\nc\to\bM^1$, there are coefficients $F_w\in\bC$ giving the following series, grouped by homogeneous degree. For bounded $F$, it converges absolutely by homogeneous degree and uniformly on $r\bD_Q^\nc$ for $0<r<1$, by Cauchy estimates on radial disks:
\begin{equation*}
    F(X)=\sum_{k\in \bN_0}\sum_{|w|=k}F_wX^w, \quad \forall X \in \bD_Q^{\nc}.
\end{equation*}
For a scalar-valued NC function $F$ on $\bD_Q^\nc$,
we denote its determinantal zero set by
\[
    \cZ_{\bD_Q^\nc}(F)
    :=
    \bigsqcup_{n\in\bN}
    \{X\in\bD_Q^\nc(n):\det F(X)=0\}.
\]
Similarly, for a holomorphic function $f:\bD_Q\to\mathbb C$,
we write
\[
    \cZ_{\bD_Q}(f)
    :=
    \{z\in\bD_Q:f(z)=0\}.
\]
Throughout the article, invertibility on a set is
understood pointwise. In particular, the pointwise
inverse of an everywhere invertible NC holomorphic
function is again NC holomorphic, but need not be
uniformly bounded.
\subsection{Schur--Agler classes and transfer-function realizations}

Let $\Omega\subseteq\mathbb C^d$ be a domain. The
\emph{Schur class} on $\Omega$, denoted by $\mathcal S(\Omega)$,
consists of all holomorphic functions $f:\Omega\to\mathbb C$
satisfying
\[
    \sup_{z\in\Omega}|f(z)|\leq 1.
\]
Recall that every function $f\in\mathcal S(\mathbb D)$ admits
a representation of the form
\begin{equation}\label{classcial_realizatoion}
    f(z)=A+zB(I-zD)^{-1}C,\qquad z\in\mathbb D,
\end{equation}
where $\cH$ is a Hilbert space and
$U=\bsmallmat{A&B\\C&D}$ is a unitary operator on
$\mathbb C\oplus\cH$. Conversely, every function admitting
such a representation belongs to $\mathcal S(\mathbb D)$.
The representation \eqref{classcial_realizatoion} is called
a \emph{transfer-function realization}, or simply a
\emph{realization}, and $U$ is called a
\emph{unitary colligation}.

The \emph{Schur--Agler class} $\SADQ$ consists of all
holomorphic functions $f:\bD_Q\to\mathbb C$ satisfying
the von Neumann-type inequality
\[
    \|f(T)\|\leq 1
\]
for every commuting $d$-tuple
$T=(T_1,\ldots,T_d)$ of bounded operators on a Hilbert
space $\mathcal K$ for which
\[
    \|Q(T)\|
    =
    \left\|\textstyle\sum_j T_j\otimes Q_j\right\|<1.
\]
Here, $f(T)$ is defined via the Taylor functional calculus.
The condition $\|Q(T)\|<1$ ensures that the Taylor joint
spectrum of $T$ is contained in $\bD_Q$. By considering scalar tuples, we immediately obtain
\[
    \SADQ\subseteq\mathcal S(\bD_Q).
\]
In general, this inclusion may be strict. For $Q(z)=\operatorname{diag}
(z_1,\ldots,z_d)$, the diagonal pencil, we recover the Schur--Agler class
$\mathcal{SA}(\mathbb D^d)$ on the polydisc. It is well known (see for example \cite{Agler-McCarthy-AJM}) that
\[
    \mathcal{SA}(\mathbb D^d)=\mathcal S(\mathbb D^d),
    \qquad d=1,2.
\]
However, the Kaijser--Varopoulos counterexample
\cite{Varopoulos1974} shows that
\[
    \mathcal{SA}(\mathbb D^d)
    \subsetneq\mathcal S(\mathbb D^d),
    \qquad d\geq3.
\]
For the row pencil $Q(z)=[z_1\ \cdots\ z_d]$, the
corresponding Schur--Agler class on the Euclidean unit
ball $\mathbb B^d$ is the closed unit ball of the
multiplier algebra of the Drury--Arveson space. The realization theory for the Schur--Agler class on
the polydisc was developed by Agler \cite{Agler},
and its counterpart on the Euclidean unit ball by
Ball, Trent, and Vinnikov \cite{Ball-Trent-Vinnikov}.
A common framework for these results is provided by
the realization theorem of Ambrozie and Timotin
\cite{Ambrozie-Timotin-vonNeumann-inequality}
on general matrix polynomial domains.

\medskip

We write $H^\infty(\bD_Q^\nc)$ for the algebra of bounded
scalar-valued NC functions on $\bD_Q^\nc$, equipped with
the norm
\[
    \|F\|_\infty
    :=
    \sup_{n\geq1}
    \sup_{X\in\bD_Q^\nc(n)}
    \|F(X)\|.
\]
Here, scalar-valued means that $F(X)\in M_n$ whenever
$X\in\bD_Q^\nc(n)$. The \emph{NC Schur--Agler class} on $\bD_Q^\nc$ is
precisely the closed unit ball of this algebra, that is,
\[
    \ncSADQ
    :=
    H^\infty(\bD_Q^\nc)_1
    =
    \{F\in H^\infty(\bD_Q^\nc):\|F\|_\infty\leq1\};
\]
see \cite[Corollary~3.2]{Ball-Marx-Vinnikov-NCTFR}.
Thus, unlike in the commuting setting, the Schur--Agler
class in the NC setting coincides with the class of all
contractive NC functions on the underlying domain.

We now recall the realization theorems for the Schur--Agler
classes $\ncSADQ$ and $\SADQ$. By the realization theorem of
Ball, Marx, and Vinnikov
\cite[Corollary~3.2]{Ball-Marx-Vinnikov-NCTFR},
an NC function $F$ belongs to $\ncSADQ$ if and only if there
exist a Hilbert space $\cH$ and a unitary colligation
\[
    U=
    \begin{bmatrix}
        A&B\\
        C&D
    \end{bmatrix}
    :
    \mathbb C\oplus(\mathcal V\otimes\cH)
    \longrightarrow
    \mathbb C\oplus(\mathcal U\otimes\cH)
\]
such that
\begin{equation}\label{Realization_NC}
    F(X)
    =
    A^{(n)}
    +
    B^{(n)}\widehat Q(X)
    [I-D^{(n)}\widehat Q(X)]^{-1}C^{(n)},
    \qquad X\in\bD_Q^\nc(n),
\end{equation}
for every $n\in\mathbb N$, where
\[
    \widehat Q(X):=Q(X)\otimes I_{\cH},
    \qquad T^{(n)}:=I_n\otimes T.
\]
At the scalar level ($n=1$), the realization formula
\eqref{Realization_NC} reduces to the following, which
characterizes the Schur--Agler class $\SADQ$ by the
realization theorem of Ambrozie and Timotin
\cite{Ambrozie-Timotin-vonNeumann-inequality}:
\begin{equation}\label{Realization_commutative}
    f(z)
    =
    A+B\widehat Q(z)
    [I-D\widehat Q(z)]^{-1}C,
    \qquad z\in\bD_Q.
\end{equation}
Transfer-function realizations play a fundamental role
in several complex variables, multivariable operator
theory, and NC function theory, with applications to
systems theory and engineering. We refer the reader to
\cite{Agler-McCarthy-Book,Ball-2006,Kumar-Sampat}
and the references therein for further background.
\subsection{Factorization criteria for NC transfer functions}\label{subsec:factorization.criteria}

For convenience, we shall work with functions $F \in \ncSADQ$ that satisfy $F(0) \neq 0$. As in the introduction, $Q_j:\cU\to\cV$, and we write and $\widehat Q_j=Q_j\otimes I_\cH$ for a fixed realization, suppressing amplifications of operators when the matrix level is clear.

\begin{lemma}\label{lem:D*.invertible}
Let $F\in \ncSADQ$ satisfy $F(0)\ne0$ and let a unitary realization of $F$ be given by $U = \bsmallmat{A & B \\ C & D} : \bsmallmat{\bC \\ \cV \otimes \cH} \to \bsmallmat{\bC \\ \cU \otimes \cH}$, so that $D^* : \cU \otimes \cH \to \cV \otimes \cH$ is invertible with
    \begin{equation*}
        D^{-*} := (D^*)^{-1} = D - \frac{1}{A} C B.
    \end{equation*}
\end{lemma}

\begin{proof}
    Unitarity of $U$ yields at once
    \begin{equation*}
        D D^* = I - C C^*, \quad D^* D = I - B^* B,\quad B D^* = -A C^*,
    \end{equation*}
    \begin{equation*}
        D^*C = -A B^*, \quad \|B\|^2 = 1 - |A|^2 = \|C\|^2.
    \end{equation*}
    It is then easy to verify that $D^*$ and $D - \tfrac{1}{A} C B$ are inverses of each other.
\end{proof}
We next prove a factorization criterion for transfer functions that we will use in the proofs of our main results. Related criteria for isometric colligations appear in
\cite{Bhowmik-Kumar, Brodskii1978, Ramlal-Sarkar}. These criteria use state-space decompositions involving subspaces of the form $\cV' \otimes \cH$ and $\cU' \otimes \cH$, where $\cV' \subseteq \cV$ and $\cU' \subseteq \cU$. Our criterion applies to unitary realizations and allows subspaces that need not have this tensor-product form. It is also worth pointing out that the standard factorization (cascade) hypothesis \eqref{eqn:block.NC.realization.factorization} follows automatically from our choice of state-space decomposition itself, and is not an added hypothesis.

\begin{definition}\label{def:admissible.pair}
    Let $\cK \subseteq \cV \otimes \cH$ and
    $\cJ \subseteq \cU \otimes \cH$ be closed subspaces satisfying
    \begin{equation}\label{eqn:NC.factorization.criteria}
        P_{\cK}(Q_j \otimes I_\cH)
        = (Q_j \otimes I_\cH)P_{\cJ},
        \quad 1 \leq j \leq d,
        \qand D^*\cJ = \cK.
    \end{equation}
    Then $(\cJ,\cK)$ is called an
    \emph{admissible pair of subspaces} for the realization
    $U = \bsmallmat{A & B \\ C & D}$.
\end{definition}

\begin{theorem}\label{thm:NC.factorization}
    Let $F \in \ncSADQ$ satisfy $F(0)\neq0$, and fix a unitary realization
    \[
        U=\bmat{A&B\\C&D}: \bC\oplus(\cV\otimes\cH) \longrightarrow \bC\oplus(\cU\otimes\cH).
    \]
    Suppose $(\cJ,\cK)$ is an admissible pair for $U$. Relative to the decompositions $
    \cV\otimes\cH=\cK^\perp\oplus\cK,$ and $
    \cU\otimes\cH=\cJ^\perp\oplus\cJ,$
we have
\begin{equation}\label{eqn:block.NC.realization.factorization}
    Q\otimes I_\cH=Q^{(1)}\oplus Q^{(2)}, \quad U=\bmat{
        A   & B_1    & B_2\\
        C_1 & D_{11} & D_{12}\\
        C_2 & 0      & D_{22}
    },
    \quad
    D_{12}=\frac{1}{A}C_1B_2.
\end{equation}
Set
\begin{equation}\label{eq:value.at.0}
    A_H:=\sqrt{|A|^2+\|C_1\|^2}
        =\sqrt{1-\|C_2\|^2}>0,
    \quad
    A_G:=\frac{A}{A_H}.
\end{equation}
Then the colligations
\[
    U_G:=\bmat{
        A_G & B_1\\
        \frac{1}{A_H}C_1 & D_{11}
    }:
    \bC\oplus\cK^\perp
    \longrightarrow
    \bC\oplus\cJ^\perp
\]
and
\[
    U_H:=\bmat{
        A_H & \frac{1}{A_G}B_2\\
        C_2 & D_{22}
    }:
    \bC\oplus\cK
    \longrightarrow
    \bC\oplus\cJ
\]
are unitary. Their transfer functions
\begin{equation}\label{eqn:TFR.NC.factors}
    \begin{split}
        G&=A_G+
        B_1[I-Q^{(1)}D_{11}]^{-1}
        Q^{(1)}\left(\frac{1}{A_H}C_1\right),\\
        H&=A_H+
        \left(\frac{1}{A_G}B_2\right)
        [I-Q^{(2)}D_{22}]^{-1}Q^{(2)}C_2
    \end{split}
\end{equation}
belong to $\ncSADQ$ and satisfy
\[
    F=GH,
    \quad
    H(0)=A_H>0.
\]
Conversely, every factorization $F=GH$ with
$G,H\in\ncSADQ$, $H(0)>0$ arises by this construction
from an admissible pair for a suitable unitary realization
of $F$.
\end{theorem}

\begin{proof}
    Fix a unitary realization $U$ of $F$ and an admissible pair $(\cJ,\cK)$. The first part of \eqref{eqn:NC.factorization.criteria} is equivalent to saying that $\widehat{Q} := Q \otimes I_\cH$ exhibits a block decomposition
        \begin{equation}\label{eqn:NC.factorization.proof.4}
            Q \otimes I_\cH = \bmat{Q^{(1)} & 0 \\ 0 & Q^{(2)}} : \bmat{\cJ^\perp \\ \cJ} \to \bmat{\cK^\perp \\ \cK}.
        \end{equation}
        The second part of \eqref{eqn:NC.factorization.criteria} gives a block decomposition for $D$ as $D = \bmat{D_{11} & D_{12} \\ 0 & D_{22}}.$ Since $D^*\cJ=\cK$, its inverse maps $\cK$ onto $\cJ$. Thus $D-\tfrac1A CB$ is lower triangular by \Cref{lem:D*.invertible}. In the block decomposition, this gives
        \begin{equation*}
            \bmat{* & 0 \\ * & *} = D - \frac{1}{A} CB = \bmat{D_{11} & D_{12} \\ 0 & D_{22}} - \frac{1}{A} \bmat{C_1B_1 & C_1 B_2 \\ C_2 B_1 & C_2 B_2},
        \end{equation*}
        and comparing the top-right block of the L.H.S. and R.H.S. yields $D_{12} = \tfrac{1}{A} C_1 B_2$. This proves \eqref{eqn:block.NC.realization.factorization}.
By unitarity of $U$, the columns of
\[
    U_G=\bmat{A_G&B_1\\ C_1/A_H&D_{11}}
\]
are orthonormal. Moreover,
\[
    \bmat{B_2\\D_{12}}
    =\bmat{A\\C_1}A^{-1}B_2.
\]
Thus the projection of $\ran U$ onto
$\bC\oplus\cJ^\perp$ is contained in $\ran U_G$,
so $U_G$ is unitary. The following identity then shows that $U_H$ is also unitary:
\begin{equation}\label{eqn:amplified.factor.unitaries}
    \bmat{A_G&B_1&0\\C_1/A_H&D_{11}&0\\0&0&I_{\cJ}}
    \bmat{A_H&0&B_2/A_G\\0&I_{\cK^\perp}&0\\C_2&0&D_{22}}
    =U.
\end{equation}

For the transfer functions $G,H$ in \eqref{eqn:TFR.NC.factors}, write
\[
    V_G = [I-D_{11}Q^{(1)}]^{-1}(C_1/A_H), \quad
    V_H = [I-D_{22}Q^{(2)}]^{-1}C_2.
\]
Applying the two factors in \eqref{eqn:amplified.factor.unitaries}
successively gives
\begin{equation}\label{eqn:NC.factorization.proof.3}
    U\bmat{I\\Q^{(1)}V_G H\\Q^{(2)}V_H}
    =\bmat{GH\\V_G H\\V_H},
\end{equation}
where all operators are amplified at the corresponding matrix levels.
Comparing the lower two entries gives
\[
    \bmat{V_GH\\V_H}
    =\bmat{C_1\\C_2}
    +\bmat{D_{11}&D_{12}\\0&D_{22}}
    \bmat{Q^{(1)}V_GH\\Q^{(2)}V_H}.
\]
Consequently,
\[
    [I-D\widehat Q]\bmat{V_GH\\V_H}=C
    \implies \bmat{V_GH\\V_H}
    =[I-D\widehat Q]^{-1}C=V_F.
\]
Comparing the first entries in \eqref{eqn:NC.factorization.proof.3}
now gives $GH=A+B\widehat Q V_F=F$, as desired.
        
        It remains to show that $G,H\in\ncSADQ$.
Since $U_G,U_H$ are unitary and $A_G,A_H\neq0$, the
algebraic identity in \Cref{lem:D*.invertible} shows that
$D_{11}$ and $D_{22}$ are invertible. Let
\[
    W_1:\cK^\perp\to\cJ^\perp,
    \quad
    W_2:\cK\to\cJ
\]
be their respective unitary polar parts. Then
\[
    U_{\widetilde G}:=
    \bmat{
        A_G & B_1 & 0\\
        \frac{1}{A_H}C_1 & D_{11} & 0\\
        0 & 0 & W_2
    },
    \quad
    U_{\widetilde H}:=
    \bmat{
        A_H & 0 & \frac{1}{A_G}B_2\\
        0 & W_1 & 0\\
        C_2 & 0 & D_{22}
    }
\]
are unitaries from $\bC\oplus(\cV\otimes\cH)$ onto
$\bC\oplus(\cU\otimes\cH)$. By
\eqref{eqn:NC.factorization.proof.4}, their transfer
functions with respect to $\widehat Q$ are exactly $G$
and $H$, respectively. Hence $G,H\in\ncSADQ$.

        Conversely, let $F=GH$ with $G,H\in\ncSADQ$ and $H(0)>0$, and let
        \begin{equation*}
            \begin{split}
                U_G &= \bmat{A_G & B_G \\ C_G & D_G} : \bmat{\bC \\ \cV \otimes \cH_G} \to \bmat{\bC \\ \cU \otimes \cH_G}, \\
                U_H &= \bmat{A_H & B_H \\ C_H & D_H} : \bmat{\bC \\ \cV \otimes \cH_H} \to \bmat{\bC \\ \cU \otimes \cH_H}
            \end{split}
        \end{equation*}
        be arbitrary unitary colligations associated to $G$ and $H$. Consider $\cH := \cH_G \oplus \cH_H$ and define the unitary colligation
        \begin{equation*}
            U = \bmat{A_G & B_G & 0 \\ C_G & D_G & 0 \\ 0 & 0 & I_{\cU \otimes \cH_H}} \bmat{A_H & 0 & B_H \\ 0 & I_{\cV \otimes \cH_G} & 0 \\ C_H & 0 & D_H} = \bmat{A_G A_H & B_G & A_G B_H \\ C_G A_H & D_G & C_G B_H \\ C_H & 0 & D_H}.
        \end{equation*}
        Applying the two factors successively, exactly as in
\eqref{eqn:NC.factorization.proof.3}, shows that
$F_U=GH=F$. Since $D_H^*$ is invertible by
\Cref{lem:D*.invertible}, the spaces
\[
    \cK=\cV\otimes(0\oplus\cH_H),\quad
    \cJ=\cU\otimes(0\oplus\cH_H)
\]
satisfy \eqref{eqn:NC.factorization.criteria}. Finally, since $A_H=H(0)>0$ and $|A_G|^2+\|C_G\|^2=1$, we have
        \[
            \sqrt{|A_GA_H|^2+\|C_GA_H\|^2}=A_H.
        \]
        Thus the normalization in \eqref{eq:value.at.0} and the factor construction recover the prescribed colligations $U_G,U_H$, and hence the original factors $G,H$.
\end{proof}

An immediate consequence of this is the following \emph{nested factorization criterion}.

\begin{corollary}\label{cor:nested.admissible.pairs}
    Let $F$, $U = \bsmallmat{A & B \\ C & D}$ with $F(0) \neq 0$ be as in \Cref{thm:NC.factorization}. If $(\cJ, \cK)$ is an admissible pair giving the factorization $F = G H$ with $H(0) > 0$, then, for
    \begin{equation*}
        V_F(Z) := [I - D \widehat Q(Z)]^{-1} C, \quad V_G(Z) := [I - D_{11} Q^{(1)}(Z)]^{-1} \left(\frac{1}{A_H} C_1\right)
    \end{equation*}
    as given by \eqref{eqn:TFR.NC.factors}, we have
    \begin{equation*}
        P_{\cJ^\perp} V_F(Z) = V_G(Z) H(Z), \quad H(0) = \sqrt{1 - \|P_\cJ C\|^2}.
    \end{equation*}
 Moreover, if $(\cJ_1, \cK_1)$, $(\cJ_2, \cK_2)$ are admissible pairs with $\cJ_1 \subseteq \cJ_2$ and $F = G_1 H_1 = G_2 H_2$, then $H_2 = L H_1$ for some $L \in \ncSADQ$. In particular, we always have $H_1(0) \geq H_2(0)$, with equality if and only if $H_1 = H_2$.
\end{corollary}

\begin{proof}
    The identity $ P_{\cJ^\perp} V_F(Z) = V_G(Z) H(Z)$ follows immediately from
    \eqref{eqn:NC.factorization.proof.3}, and the formula
    for $H(0)$ follows from \eqref{eq:value.at.0}. Suppose $\cJ_1\subseteq\cJ_2$. Then
    \[
        \cK_1=D^*\cJ_1\subseteq D^*\cJ_2=\cK_2.
    \]
    Let $\widetilde U_{H_2}$ be the full-space unitary lift
    constructed in the proof of \Cref{thm:NC.factorization},
    with state block $\widetilde D_{H_2}$.
    The projection-intertwining condition in
    \eqref{eqn:NC.factorization.criteria} is unchanged, and
    \[
        \widetilde D_{H_2}^*\cJ_1
        =P_{\cK_2}D^*\cJ_1
        =\cK_1.
    \]
    Thus $(\cJ_1,\cK_1)$ is admissible for
    $\widetilde U_{H_2}$. Applying
    \Cref{thm:NC.factorization} gives
    $H_2=LH_1'$ with $L,H_1'\in\ncSADQ$ and $H_1'(0)>0$.

    Since the input state vector of $\widetilde U_{H_2}$
    is $P_{\cJ_2}C$, the normalization gives
    \[
        A_{H_1'}
        =\sqrt{1-\|P_{\cJ_1}P_{\cJ_2}C\|^2}
        =A_{H_1}.
    \]
    Moreover, the resulting right-factor colligation is
    \[
        U_{H_1'}=
        \bmat{
            A_{H_1}
            & \frac{A_{H_1}}{A_{H_2}A_{G_2}}
              B\vert_{\cK_1}\\
            P_{\cJ_1}C
            & P_{\cJ_1}D\vert_{\cK_1}
        }
        =U_{H_1},
    \]
    where we used $A_{G_j}A_{H_j}=A$ for $j=1,2$.
    Hence $H_1'=H_1$ and $H_2=LH_1$.

    Finally, contractivity of $L$ gives $0<L(0)=\frac{H_2(0)}{H_1(0)}\leq1$, so $H_1(0)\geq H_2(0)$. If equality holds, then
    $L(0)=1$, and unitarity of a realization of $L$
    forces $B_L=C_L=0$. Thus $L\equiv1$ and $H_1=H_2$.
    The converse is immediate.
\end{proof}

\section{Jordan jet theory}\label{subsec:homogeneous.order.Jordan.jet}

Let $F\in\ncSADQ$ be nonzero, and fix $U = \bsmallmat{A&B\\ C&D}: \bsmallmat{\bC\\ \cV\otimes\cH} \longrightarrow \bsmallmat{\bC \\ \cU\otimes\cH}$ as before. In \cite[Theorem C]{Kumar-Sampat}, the authors characterized the NC set of determinantal zeros
as
\[
    \cZ_{\bD_Q^\nc}(F)
    =
    \sigma_p^Q(D^*)\cap\bD_Q^\nc.
\]
Here, $\Lambda\in M_n^d$ belongs to
$\sigma_p^Q(D^*)$ if there is a $0 \neq \vec v\in\bC^n\otimes\cU\otimes\cH$ such that
\[
    (I_n\otimes D^*)\vec v=(Q(\Lambda)\otimes I_\cH)\vec v.
\]
In particular,
\begin{equation*}
    \sigma_p^Q(D^*)=\bigsqcup_{n \in \bN}\left\{\Lambda\in M_n^d \ : \ \ker[(I_n\otimes D^*)-\widehat Q(\Lambda)]\neq\{0\}\right\}.
\end{equation*}
It also follows from \cite[Theorem C]{Kumar-Sampat} that, for any given \emph{zero pair} $(\Lambda, y \neq 0)$, i.e., $F(\Lambda)y = 0$, there is a unique $Q$-eigenvector (with normalization $(I_n\otimes C^*)\vec v=y$):
\begin{equation*}
    \vec v^{(\Lambda,y)}_0 := [I - (I_n \otimes D) \widehat Q(\Lambda)]^{-1} (I_n \otimes C)y.
\end{equation*}
We shall also consider \emph{exact zeros}, namely $\Lambda\in\bD_Q^\nc(n)$ satisfying $F(\Lambda)=0_n$.

\subsection{Homogeneous orders}\label{subsubsec:NC.homogeneous.order} Let us recall the full NC Taylor--Taylor (TT) expansion; see \cite[Chapters 3, 4, 7 and 8]{Vinnikov-Verbovetskyi-book} for more details. Let $L:\bD_Q^\nc\longrightarrow\cB(\bC,\cE)_\nc$ be an NC map for an auxiliary Hilbert space $\cE$ that is uniformly analytic in a neighborhood of $\Lambda\in\bD_Q^\nc(n)$. Its ordered TT coefficient maps are
\[
    L^{(k)}_\Lambda
    :=
    \Delta_R^kL(\Lambda,\ldots,\Lambda):
    (M_n^d)^k\longrightarrow M_n\otimes\cE,
    \quad k \in \bN,
\]
and $L^{(0)}_\Lambda:=L(\Lambda)$.
Their relation to the ordinary Fr\'echet derivatives is
\[
    D^kL(\Lambda)[W_1,\ldots,W_k]
    =
    \sum_{\sigma\in S_k}
    L^{(k)}_\Lambda(W_{\sigma(1)},\ldots,W_{\sigma(k)}).
\]
In particular, on the diagonal $W_1 = W_2 = \dots = W_k = W$ we have
\[
    L^{(k)}_\Lambda(W,\ldots,W)
    =
    \frac{1}{k!}
    \frac{d^k}{dt^k}L(\Lambda+tW)\bigg|_{t=0}.
\]
Following the notation from \cite[Theorems 7.21 and 7.29]{Vinnikov-Verbovetskyi-book} and \cite[Section 8.4]{Martin-Max}, for $X\in M_{mn}^d$ sufficiently close to $I_m\otimes\Lambda$, the NC TT expansion of $L$ is given by
\begin{align}
    L(X)
    &=
    \sum_{k=0}^{\infty}
    L^{(k)}_{I_m\otimes\Lambda}
    \bigl(X-(I_m\otimes\Lambda),\ldots,X-(I_m\otimes\Lambda)\bigr)
    \label{eqn:NC.homogeneous.TT.expansion}\\
    &=
    \sum_{w\in\bF_d^+}
    \sum_{\substack{\alpha,\beta\in\bF_n^+,\\
                    |\alpha|=|\beta|=|w|+1}}
    \bigl[E_{\alpha,\beta}\star e_w(X-(I_m\otimes\Lambda))\bigr]
    \otimes l_{\alpha,\beta;w}.
    \label{eqn:NC.vector-valued.power-series}
\end{align}
The coefficients at $I_m\otimes\Lambda$ are the block amplifications of those
at $\Lambda$. Explicitly, if each $W_r$ is written as an $m\times m$ matrix
of $n\times n$ blocks, then
\[
    \left[ L^{(k)}_{I_m\otimes\Lambda}(W_1,\ldots,W_k) \right]_{i_0i_k} = \sum_{i_1,\ldots,i_{k-1}=1}^{m} L^{(k)}_\Lambda \bigl( (W_1)_{i_0i_1},\ldots,(W_k)_{i_{k-1}i_k} \bigr), \quad \forall k \in \bN.
\]
For $w=w_1\cdots w_k$, $l_{\alpha,\beta;w}\in\cE$, $\alpha=\alpha_0\cdots\alpha_k$ and
$\beta=\beta_0\cdots\beta_k$, the formal evaluation in
\eqref{eqn:NC.vector-valued.power-series} is
\[
    E_{\alpha,\beta}\star e_w(Z) := (I_m \otimes E_{\alpha_0,\beta_0})Z_{w_1} (I_m \otimes E_{\alpha_1,\beta_1})Z_{w_2} \cdots Z_{w_k}(I_m\otimes E_{\alpha_k,\beta_k}).
\]
At degree zero we retain all the coefficients $l_{a,b;\emptyset}$:
\[
    L(\Lambda)
    =
    \sum_{a,b=1}^{n}E_{ab}\otimes l_{a,b;\emptyset}.
\]
For the complete matrix-unit form of the expansion, see
\cite[Section 8.4]{Martin-Max}; the vector-valued case follows by the same multilinear coefficient calculation.

Intuitively, a formal scalar NC TT expansion about $\Lambda$ in the variables $Z_1,\ldots,Z_d$, is a formal linear combination of the noncommuting matrix-coefficient `monomials'
\begin{equation*}
    A_{0;w} Z_{w_1} A_{1;w} Z_{w_2} \dots Z_{w_k} A_{k;w}
\end{equation*}
corresponding to the word $w = w_1 w_2\dots w_k \in \bF_d^+$ with matrix coefficients $A_{j;w} \in M_n$, and so a formal evaluation at some $X \in M_{mn}^d$ can be interpreted as
\begin{equation*}
    (I_m \otimes A_{0;w}) X_{w_1} (I_m \otimes A_{1;w}) X_{w_2} \dots X_{w_k} (I_m \otimes A_{k;w}).
\end{equation*}
The diagonal expression in \eqref{eqn:NC.homogeneous.TT.expansion} combines `homogeneous monomials' above, i.e., monomials with the same length $k$, whereas \eqref{eqn:NC.vector-valued.power-series} is obtained by further decomposing each $A_{j;w}$ in the above expression into the standard matrix unit form
\begin{equation*}
    A_{j;w} = \sum_{\alpha, \beta = 1}^n a_{\alpha, \beta; j;w} E_{\alpha, \beta}.
\end{equation*}
Lastly, not every formal TT expansion gives rise to an NC function automatically; one requires the matrix coefficients $A_{j;w}$ to satisfy the \emph{Lost--Abbey conditions} (see \cite[equations~(1.13)--(1.16)]{Porat-Vinnikov-Lost--Abbey}). However, since we start with an NC function, the corresponding NC TT expansion satisfies these conditions by default.

\begin{definition}\label{def:NC.homogeneous.order}
    Let $F\in\ncSADQ$, $F\not\equiv0$, and let $\Lambda\in\bD_Q^\nc(n)$.
    \begin{enumerate}[itemsep=2mm]
        \item The \emph{homogeneous order} of $\Lambda$ is defined as
        \begin{equation*}
            m_\Lambda
            :=
            \min\bigl\{k\in\bN\cup\{0\} \ : \ F^{(k)}_\Lambda\not\equiv0\bigr\}.
        \end{equation*}
        Equivalently, the complete TT coefficients satisfy
        \begin{equation}\label{eqn:def.NC.hom.order.of.Lambda}
            \begin{aligned}
                f_{\alpha,\beta;w}&=0,
                \quad\forall|w|<m_\Lambda,  &\text { and } 
                f_{\alpha,\beta;w}&\neq0,
                &&\text{ for at least one }|w|=m_\Lambda.
            \end{aligned}
        \end{equation}
        Thus $m_\Lambda=0$ when $F(\Lambda)\neq0_n$, while an exact zero has
        $m_\Lambda\geq1$.

        \item If $0\neq y\in\ker F(\Lambda)$, its \emph{directional homogeneous order} is given by
        \begin{equation*}
            m_{\Lambda,y}
            :=
            \min\left\{
              k\in\bN \ : \ F^{(k)}_\Lambda(W)y \neq 0 \text{ for some } W \in (M_n^d)^k
            \right\}.
        \end{equation*}
    \end{enumerate}
\end{definition}

\begin{remark}\label{rem:NC.order.is.finite}
    The order $m_\Lambda$ is finite. Indeed, if every full TT coefficient at
    $\Lambda$ were zero, then $F$ would vanish in a neighborhood of each
    $I_m\otimes\Lambda$. Each level of $\bD_Q^\nc$ is convex, since $Q$ is linear,
    so the identity theorem would imply that $F$ vanishes at every level $mn$.
    For an arbitrary $X\in\bD_Q^\nc(r)$, choose $m$ with $mn>r$.
    Then $X\oplus0_{mn-r}\in\bD_Q^\nc(mn)$, and the direct-sum property would give
    $F(X)=0$. This would contradict $F\not\equiv0$.
\end{remark}

A priori, an empty minimum for $m_{\Lambda, y}$ is to be interpreted as $+\infty$, but the following proposition shows that this does not occur under the present hypotheses. To this end, we must employ the TT similarity identities as recorded in \cite[Remark 4.3, equations (4.4) and (4.7)]{Vinnikov-Verbovetskyi-book}:
\begin{equation}\label{eqn:NC.TT.similarity.identity.degree.zero}
        SF(\Lambda)-F(\Lambda)S
        =
        F^{(1)}_\Lambda([S,\Lambda])
    \end{equation}
    and, for $W = (W_1, \dots, W_k) \in (M_n^d)^k$, $k \in \bN$,
    \begin{equation}\label{eqn:NC.TT.similarity.identity}
        F^{(k)}_\Lambda(W_1,\ldots,W_{k-1},W_kS) -F^{(k)}_\Lambda(W)S =
        F^{(k+1)}_\Lambda(W,[S,\Lambda]).
    \end{equation}
    These identities hold for every $S\in M_n$, where
    \[
        W_kS=((W_k)_1S,\ldots,(W_k)_dS),
        \quad
        [S,\Lambda]=(S\Lambda_j-\Lambda_jS)_{j=1}^d.
    \]
    The point is that $F^{(m_\Lambda)}_\Lambda$ may vanish in the direction of some $y \neq 0$, but the rigidity of $F^{(m_\Lambda+1)}_\Lambda$ enforced by the TT similarity identities prevents it from vanishing in the same direction.

\begin{proposition}\label{prop:NC.homogeneous.order.characterization}
    Let $0\neq y\in\ker F(\Lambda)$, and define
    \[
        \cN_{m_\Lambda}
        :=
        \bigcap_{W\in(M_n^d)^{m_\Lambda}}
        \ker F^{(m_\Lambda)}_\Lambda(W),
    \]
    with $\cN_0:=\ker F(\Lambda)$. Then
    \[
        m_{\Lambda,y}
        =
        \begin{cases}
            m_\Lambda,&y\notin\cN_{m_\Lambda},\\
            m_\Lambda+1,&y\in\cN_{m_\Lambda}.
        \end{cases}
    \]
    In particular, if $F(\Lambda)\neq0_n$, then $m_{\Lambda,y}=1$.
\end{proposition}

\begin{proof}
    First suppose $m_\Lambda=0$. Since $F(\Lambda)y=0$, \eqref{eqn:NC.TT.similarity.identity.degree.zero} gives
    \[
        F^{(1)}_\Lambda([S,\Lambda])y=-F(\Lambda)Sy.
    \]
    Choose $z\in\bC^n$ with $F(\Lambda)z\neq0$, and put
    $S=zy^*/\|y\|^2$. Then $Sy=z$, so
    \[
        F^{(1)}_\Lambda([S,\Lambda])y=-F(\Lambda)z\neq0.
    \]
    Hence $m_{\Lambda,y}=1$. In this case
    $y\in\ker F(\Lambda)=\cN_0$, as required.

    Now suppose $m_\Lambda\geq1$.
    All TT maps of degree below $m_\Lambda$ vanish identically, so
    $m_{\Lambda,y}\geq m_\Lambda$.
    If $m_{\Lambda,y}>m_\Lambda+1$, then every evaluation of
    $F^{(m_\Lambda)}_\Lambda$ and $F^{(m_\Lambda+1)}_\Lambda$ annihilates $y$.
    Applying \eqref{eqn:NC.TT.similarity.identity} to $y$, with
    $k=m_\Lambda$, therefore gives
    \[
        F^{(m_\Lambda)}_\Lambda(W)Sy=0, \quad \forall W \in (M_n^d)^{m_\Lambda}, \ S \in M_n.
    \]
    Since $y\neq0$, the vectors $Sy$ exhaust $\bC^n$:
    for any $z\in\bC^n$, the choice $S=zy^*/\|y\|^2$ gives $Sy=z$,
    and so $F^{(m_\Lambda)}_\Lambda\equiv0$, a contradiction.
    Thus, $m_\Lambda\leq m_{\Lambda,y}\leq m_\Lambda+1$.

    If $y\in\cN_{m_\Lambda}$, every degree-$m_\Lambda$ evaluation also
    annihilates $y$, so $m_{\Lambda,y}\geq m_\Lambda+1$ and hence
    $m_{\Lambda,y}=m_\Lambda+1$.
    If $y\notin\cN_{m_\Lambda}$, some degree-$m_\Lambda$ evaluation is
    nonzero on $y$, giving $m_{\Lambda,y}=m_\Lambda$.
\end{proof}

We record the case of scalar zeros separately to show that the directional behaviour reduces to the usual homogeneous behaviour.

\begin{corollary}\label{cor:NC.hom.order.scalar.point}
    Let $\lambda\in\bD_Q^\nc(1)$ satisfy $F(\lambda)=0$ and put $\Lambda=I_n\otimes\lambda$. Then, $m_{\Lambda,y}=m_\Lambda$ for all $0\neq y\in\bC^n$.
\end{corollary}

\begin{proof}
    The direct-sum property gives $F(\Lambda)=F(\lambda)I_n=0_n$, and thus $m_\Lambda\geq1$. Also, $[S,\Lambda]=0$ for every $S\in M_n$, and so
    \eqref{eqn:NC.TT.similarity.identity} gives
    \[
        F^{(m_\Lambda)}_\Lambda (W_1,\ldots,W_{m_\Lambda-1},W_{m_\Lambda}S)y =         F^{(m_\Lambda)}_\Lambda(W_1,\ldots,W_{m_\Lambda})Sy.
    \]
    If $y\in\cN_{m_\Lambda}$, the left side is zero for all $W$ and $S$. Since $Sy$ exhausts $\bC^n$, the right side then forces $F^{(m_\Lambda)}_\Lambda\equiv0$, a contradiction.
    Thus $y\notin\cN_{m_\Lambda}$, and \Cref{prop:NC.homogeneous.order.characterization} applies.
\end{proof}

\subsection{NC \texorpdfstring{$Q$}{Q}-Jordan jets}\label{subsubsec:NC.Q-Jordan.jets} Fix $F \in \ncSADQ$ along with a unitary realization $U$.

\begin{definition}\label{def:NC.Q-Jordan.type.chains}
    For any $\Lambda \in \bD_Q^\nc(n)$ and $0 \neq \vec v_0 \in \ker[(I_n\otimes D^*)-(Q(\Lambda)\otimes I_\cH)]$, a \emph{normalized NC $Q$-Jordan jet of length $m$} with initial vector
    $\vec v_0$ consists of $k$-linear maps
    \[
        \vec v_k:(M_n^d)^k
        \longrightarrow\bC^n\otimes\cU\otimes\cH,
        \quad \forall 1\leq k<m,
    \]
    such that, for each $W = (W_1, \dots, W_k) \in (M_n^d)^k$, we have
    \begin{equation}\label{eqn:NC.Q.Jordan.jet.normalization}
        (I_n\otimes C^*)\vec v_k(W)=0
    \end{equation}
    and
    \begin{equation}\label{eqn:NC.Q.Jordan.jet.recurrence}
        \bigl[(I_n\otimes D^*)-(Q(\Lambda)\otimes I_\cH)\bigr] \vec v_k(W) = (Q(W_1)\otimes I_\cH) \vec v_{k-1}(W_2,\ldots,W_k).
    \end{equation}
    At $k=1$, the last factor on the right is the initial vector $\vec v_0$.

    We say that the jet is \emph{maximal}, or that it has maximal length $m$ if no $m$-linear map can be adjoined while satisfying both conditions for every $W \in (M_n^d)^m$.
\end{definition}

\begin{remark}\label{rem:Q-Jordan.jets.depend.only.on.D}
    By unitarity, $CC^*+DD^*=I_{\cU\otimes\cH}$ and so $\ker C^*=\ker(I-DD^*)$. Consequently,  \eqref{eqn:NC.Q.Jordan.jet.normalization} says that $\vec v_k(W)\in\bC^n\otimes\ker(I-DD^*)$ for every $k\geq1$ and every $W$. It can therefore be expressed using $D^*$ alone.
\end{remark}

\begin{example}\label{eg:Q-Jordan.type.chain.level.1}
    We motivate this terminology by showing that the NC $Q$-Jordan jets simplify when considering scalar points as well as for the case $\bD_Q^\nc = \fD_1 = \bD^\nc$. The latter is particularly informative as the jets reduce to the usual Jordan chains.
    \begin{enumerate}[itemsep=2mm, wide]
        \item In the ordinary disk case $d=1$, $Q(Z)=Z$, and level $n=1$, the $k$-linear maps $\vec v_k$ are simply vectors $v_k \in \cH$, and the above equations for $1 \leq k < m$ become
        \[
            (D^*-\lambda I) v_0=0,\quad (D^*-\lambda I) v_k= v_{k-1}, \quad C^*v_0=1,\quad C^* v_k=0.
        \]
        Thus they are ordinary Jordan chains with an additional normalization.
        
        \item At a scalar center, i.e., $\Lambda = \lambda \in \bD_Q^\nc(1)$, the jets can be indexed by words.
        If $\vec v_w$ denotes the coefficient indexed by $w\in\bF_d^+$, then
        \[
            [D^*-(Q(\lambda)\otimes I_\cH)]\vec v_\emptyset=0
        \]
        and, for $|ju|<m$,
        \[
            [D^*-(Q(\lambda)\otimes I_\cH)]\vec v_{ju}
            =(Q_j\otimes I_\cH)\vec v_u,
            \quad C^*\vec v_{ju}=0.
        \]
        The initial vector can be scaled so that $C^*\vec v_\emptyset=1$.
        Indeed, if $C^*\vec v_\emptyset=0$, then
        \[
            [I-D(Q(\lambda)\otimes I_\cH)]\vec v_\emptyset = CC^*\vec v_\emptyset + D[D^*-(Q(\lambda)\otimes I_\cH)]\vec v_\emptyset
            =0,
        \]
        which contradicts invertibility of $I-D(Q(\lambda)\otimes I_\cH)$.
    \end{enumerate}
\end{example}

Our next result provides a complete characterization of the homogeneous orders of zeros of Schur--Agler functions in terms of the associated NC $Q$-Jordan jets arising from an arbitrary unitary realization.
\begin{theorem}\label{thm:NC.spectral.char.of.order}
   For every $\Lambda\in \cZ_{\bD_Q^\nc}(F)\cap M_n^d$, the following statements hold, where $V(Z)=[I-D\widehat Q(Z)]^{-1}C$.
    \begin{enumerate}[itemsep=2mm]
        \item[(i)] The map $I_n\otimes C^* : \ker[(I_n\otimes D^*)-\widehat Q(\Lambda)]\to \ker F(\Lambda)$ is a linear isomorphism, with inverse $y\mapsto V(\Lambda)y$.
        In particular,
        \[
            m_\Lambda=0
            \quad\Longleftrightarrow\quad
            \dim\ker\bigl[(I_n\otimes D^*)-\widehat Q(\Lambda)\bigr]<n.
        \]

        \item[(ii)] Let $0\neq y\in\ker F(\Lambda)$ and
        \[
            \vec v_0
            :=
            [I-(I_n\otimes D)\widehat Q(\Lambda)]^{-1}
            (I_n\otimes C)y.
        \]
        Then $m_{\Lambda,y}=m$ if and only if $\vec v_0$ is the initial
        vector of a normalized NC $Q$-Jordan jet of maximal length $m$. Moreover,
        \begin{equation}\label{eqn:NC.Q.Jordan.jet.explicit.recursion}
            \vec v_k(W) = [I-(I_n\otimes D)\widehat Q(\Lambda)]^{-1} (I_n\otimes D)\widehat Q(W_1) \vec v_{k-1}(W_2,\ldots,W_k).
        \end{equation}

        \item[(iii)] For $m\geq1$, we have $m_\Lambda=m$ if and only if all of the following hold:
        \begin{enumerate}
            \item $\dim\ker[(I_n\otimes D^*)-\widehat Q(\Lambda)]=n$;

            \item every $\vec v \neq \vec 0$ in this kernel initiates a normalized NC $Q$-Jordan jet of length $m$;

            \item  at least one $\vec v \neq \vec 0$ in this kernel admits no normalized jet of length $m+1$.
        \end{enumerate}
    \end{enumerate}
\end{theorem}

\begin{proof}
    At level $n$, applying the adjoint of the unitary colligation to
    \[
        (I_n\otimes U)\bmat{I_n\\\widehat Q(Z)V(Z)}
        =\bmat{F(Z)\\V(Z)}
    \]
    gives
    \begin{align}
        (I_n\otimes C^*)V(Z)&=I_n-A^*F(Z),
        \label{eqn:NC.hom.order.proof.2}\\
        [(I_n\otimes D^*)-\widehat Q(Z)]V(Z)
        &=-(I_n\otimes B^*)F(Z).
        \label{eqn:NC.hom.order.proof.3}
    \end{align}

    \noindent\textbf{Proof of (i).}
    For $y\in\ker F(\Lambda)$, these identities give
    $$V(\Lambda)y\in\ker[(I_n\otimes D^*)-\widehat Q(\Lambda)] \qand (I_n\otimes C^*)V(\Lambda)y=y.$$
    Conversely, if $\vec v_0$ is in the above kernel
    and $y=(I_n\otimes C^*)\vec v_0$, then
    \[
        (I_n\otimes U^*)\bmat{0\\\vec v_0}
        =\bmat{y\\\widehat Q(\Lambda)\vec v_0}.
    \]
    Applying $I_n\otimes U$ and comparing the second
    components gives $\vec v_0=V(\Lambda)y$, while the
    first components give $F(\Lambda)y=0$.
    Thus the two maps are inverse, and $m_\Lambda=0$
    if and only if the kernel has dimension less than $n$.

    \smallskip
    \noindent\textbf{Proof of (ii).}
    For any normalized jet with initial vector
    $V(\Lambda)y$, its defining equations give
    \[
        (I_n\otimes U^*)\bmat{0\\\vec v_k(W)}
        =\bmat{0\\\widehat Q(\Lambda)\vec v_k(W)
        +\widehat Q(W_1)\vec v_{k-1}(W_2,\ldots,W_k)}.
    \]
    Applying $I_n\otimes U$ and comparing the second
    components gives
    \eqref{eqn:NC.Q.Jordan.jet.explicit.recursion}.
    On the other hand, comparing TT coefficients in
    $V=(I_n\otimes C)+(I_n\otimes D)\widehat QV$ gives
    \[
        [I-(I_n\otimes D)\widehat Q(\Lambda)]V_\Lambda^{(k)}(W) =(I_n\otimes D)\widehat Q(W_1)V_\Lambda^{(k-1)}(W_2,\ldots,W_k).
    \]
    Thus the recursion uniquely determines
    \begin{equation}\label{eqn:NC.hom.order.jet.equals.state.TT}
        \vec v_k(W)=V_\Lambda^{(k)}(W)y.
    \end{equation}
    Conversely, defining $\vec v_k$ by this formula
    for every $k$, comparison of TT coefficients in
    \eqref{eqn:NC.hom.order.proof.2} and
    \eqref{eqn:NC.hom.order.proof.3} gives, for $k\geq1$,
    \begin{equation}\label{eqn:NC.hom.order.terminal.obstruction}
            \bmat{
                (I_n\otimes C^*)\vec v_k(W)\\
                [(I_n\otimes D^*)-\widehat Q(\Lambda)]
                \vec v_k(W)-\widehat Q(W_1)
                \vec v_{k-1}(W_2,\ldots,W_k)
            } =-\bmat{A^*I_n\\I_n\otimes B^*}
            F_\Lambda^{(k)}(W)y.
    \end{equation}
    The column on the right is an isometry by unitarity.
    Hence the jet equations at degree $k$ hold for every
    $W$ if and only if $F_\Lambda^{(k)}(W)y=0$ for every
    $W$. By definition of $m_{\Lambda,y}$, the maximal
    jet has length precisely $m_{\Lambda,y}$.

    \smallskip
    \noindent\textbf{Proof of (iii).}
    By (i), the kernel has dimension $n$ precisely when
    $F(\Lambda)=0_n$. In that case,
    \[
        m_\Lambda=\min_{0\ne y\in\bC^n}m_{\Lambda,y},
    \]
    since all TT coefficients below degree $m_\Lambda$
    vanish, whereas some degree-$m_\Lambda$ coefficient
    acts nontrivially on some $y$.
    The assertion now follows from (i) and (ii).
\end{proof}

From the final assertion of \Cref{thm:NC.spectral.char.of.order} (ii), we can define the canonical NC $Q$-Jordan jet for any zero pair $(\Lambda, y)$ of $F$.

\begin{definition}\label{def:canonical.NC.Q-Jordan.jet.at.Lambda}
    For any zero pair $(\Lambda, y)$ of $F$, i.e., $0 \neq y \in \ker F(\Lambda)$ with $\Lambda \in \bD_Q^\nc(n)$, $y \in \bC^n$, the \emph{canonical NC $Q$-Jordan jet} at $(\Lambda, y)$ is the maximal jet
    \begin{equation*}
        \vec v_k^{(\Lambda, y)} : (M_n^d)^k \to \bC^n \otimes \cU \otimes \cH, \quad \forall 1 \leq k < m_{\Lambda, y}
    \end{equation*}
    determined by \eqref{eqn:NC.Q.Jordan.jet.explicit.recursion}:
    \begin{equation*}
        \vec v_k^{(\Lambda, y)}(W) = [I-(I_n\otimes D)\widehat Q(\Lambda)]^{-1} (I_n\otimes D)\widehat Q(W_1) \vec v_{k-1}^{(\Lambda, y)}(W_2,\ldots,W_k).
    \end{equation*}
    Here, $$\vec v_0^{(\Lambda, y)} := [I - (I_n \otimes D) \widehat Q(\Lambda)]^{-1} (I_n \otimes C) y$$ is the initial vector for the jet. Moreover, \eqref{eqn:NC.hom.order.jet.equals.state.TT} gives
    \begin{equation*}
        \vec v_k^{(\Lambda,y)}(W) = V_\Lambda^{(k)} (W)y, \quad \forall 0 \leq k < m^F_{\Lambda, y},
    \end{equation*}
    where $V(Z) = [I - D \widehat Q(Z)]^{-1} C$ as before.
\end{definition}

\subsection{Local and global admissible subspaces}\label{subsec:local.and.global.admissible.subspaces}

Let $F \in \ncSADQ$ be such that $F(0) \neq 0$, and fix an arbitrary unitary realization $U = \bsmallmat{A & B \\ C & D}$ as before. Recall from \Cref{lem:D*.invertible} that $D^*$ is invertible with
\begin{equation*}
    D^{-*} := (D^*)^{-1} = D - \tfrac{1}{A} CB.
\end{equation*}
Also recall that our general factorization criterion (\Cref{thm:NC.factorization}) required obtaining admissible subspaces $\cK \subset \cV \otimes \cH$ and $\cJ \subset \cU \otimes \cH$ such that
\begin{equation*}
    P_\cK(Q_j \otimes I_\cH) = (Q_j \otimes I_\cH) P_\cJ; \quad 1 \leq j \leq d, \qand D^* \cJ = \cK.
\end{equation*}
For convenience, we shall write $\widehat Q_j := Q_j \otimes I_\cH$ for each $1 \leq j \leq d$.

In this subsection, we now construct the canonical subspaces for a given unitary realization of $F$ that yield a local factorization $F = G_\Lambda b_\Lambda$ with $b_\Lambda$ encoding the precise zero data at $\Lambda$ (up to homogeneous orders), and with $G_\Lambda$ invertible in a (uniformly open) neighborhood of $\Lambda$. We then use this local factorization to obtain a global factorization $F = G b$ where $b$ now encodes all zero data of $F$, and $G(X)$ is invertible for all $X \in \bD_Q^\nc$.

The properties of NC functions force the following: if $\Lambda$ is a determinantal zero of $F$, then each upper-triangular block $\widetilde \Lambda \in \bD_Q^\nc$ with $\Lambda$ on the diagonal, i.e.,
\begin{equation*}
    \widetilde \Lambda := \bmat{\Lambda & * & * & * & * \\ 0 & \Lambda & * & * & * \\ \vdots & \ddots & \ddots & * & * \\ \vdots &  & \ddots & \Lambda & * \\ 0 & \dots & \dots & 0 & \Lambda}
\end{equation*}
is also a determinantal zero of $F$. Therefore any local factorization as above must also capture the zero data at all such upper-triangular blocks. For any $\Lambda \in \bM^d$, let us use the notation $S_\Lambda \subset \bD_Q^\nc$ for the collection of all such upper-triangular blocks of any size with $\Lambda$'s on the main diagonal; we shall refer to this set as the \emph{local $Q$-Jordan seed at $\Lambda$}.

\begin{definition}\label{def:local.NC.Q-Jordan.and.admissible.space}
    The \emph{local $Q$-Jordan space} (at $\Lambda \in \bD_Q^\nc(n)$) is defined as
    \begin{equation*}
        \fJ_\Lambda := \spn \left\{ (u^* \otimes I_{\cU \otimes \cH})\vec v_0^{(\widetilde \Lambda, \widetilde y)} \, : \ \begin{array}{@{}l@{}}
             u \in \bC^{kn}, \, 0 \neq \widetilde y \in \ker F(\widetilde \Lambda),\\
             \widetilde \Lambda \in S_\Lambda \cap M_{kn}^d, \, k \in \bN
        \end{array} \right\},
    \end{equation*}
    and the \emph{local admissible space} $\cJ_\Lambda \subset \cU \otimes \cH$ is then defined as $$\cJ_\Lambda := \overline{\spn} (\fA \fJ_\Lambda),$$ where
    \begin{equation*}
        \fA := \operatorname{alg} \left\{ I, \, D^{-*} \widehat Q_j, \, \widehat Q_j^* D^* \in \cB(\cU \otimes \cH) \ : \ 1 \leq j \leq d \right\}.
    \end{equation*}
    This gives the local admissible subspace pair $(\cJ_\Lambda, \cK_\Lambda := D^* \cJ_\Lambda)$. Similarly, the \emph{global $Q$-Jordan space} is defined as
    \begin{equation*}
        \fJ_\cZ := \spn \left\{ (u^* \otimes I_{\cU \otimes \cH}) \vec v_0^{(\Lambda, y)} \, : \, u \in \bC^n, 0 \neq y \in \ker F(\Lambda), \, \Lambda \in \cZ_{\bD_Q^\nc}(F) \right\},
    \end{equation*}
    and the \emph{global admissible space} $\cJ_\cZ$ is defined as $\cJ_\cZ := \overline \spn (\fA \fJ_\cZ)$, along with the global admissible pair $(\cJ_\cZ, \cK_\cZ := D^* \cJ_\cZ)$.
\end{definition}

The pair $(\cJ_\Lambda, \cK_\Lambda)$ is admissible for factorization since the invariance property imposed by $\fA$ shows that $\widehat Q_j \cJ_\Lambda \subseteq D^* \cJ_\Lambda$ and $\widehat Q_j^* D^* \cJ_\Lambda \subseteq \cJ_\Lambda$. Similarly, $(\cJ_\cZ, \cK_\cZ)$ is also admissible.

\begin{remark}
    We motivate the terminology used above by once again considering the case $Q(z) = z$, i.e., $\bD_Q^\nc = \fD_1$. In this case, the local Jordan space $\fJ_\lambda$ is simply the generalized eigenspace for $\lambda \in \sigma_p(D^*)\cap\bD$ given by the Jordan chain $\{v_0, v_1, \dots, v_{m_\lambda-1} \}$. In particular, $\cJ_\lambda = \fJ_\lambda$ since $D^* \fJ_\lambda = \fJ_\lambda$. The global admissible space is then the closed linear span of all generalized eigenspaces of $D^*$ corresponding to eigenvalues within $\bD$.
\end{remark}

The crucial property of $S_\Lambda$ to note is that we only use the initial vectors $\vec v_0^{(\widetilde\Lambda,\widetilde y)}$ since the higher-order Jordan jets at $\Lambda$ can be captured by these. To see this, we simply use the NC TT property (see \cite[Theorem 3.11]{Vinnikov-Verbovetskyi-book}) to obtain:
\begin{equation}\label{eqn:NC.Jordan.lift.eval}
    \begin{split}
        &F \underbrace{\left( \bmat{\Lambda & \epsilon W_1 & 0 & \dots & 0 \\ 0 & \Lambda & \epsilon W_2 & \ddots & \vdots \\ \vdots & \ddots & \ddots & \ddots & 0 \\ \vdots & & \ddots & \Lambda & \epsilon W_k \\ 0 & \dots & \dots & 0 & \Lambda} \right)}_{\widetilde \Lambda_\epsilon} \\
        &\qquad\qquad= \bmat{F(\Lambda) & \epsilon F_\Lambda^{(1)}(W_1) & \dots & \dots & \epsilon^k F_{\Lambda}^{(k)}(W_1, \dots, W_k) \\ 0 & F(\Lambda) & \ddots &  & \epsilon^{k - 1} F_\Lambda^{(k-1)}(W_2, \dots, W_k) \\ \vdots & \ddots & \ddots & \ddots & \vdots \\ \vdots & & \ddots & F(\Lambda) & \epsilon F_\Lambda^{(1)}(W_k) \\ 0 & \dots & \dots & 0 & F(\Lambda)},
    \end{split}
\end{equation}
where $\epsilon > 0$ is small enough so that $\widetilde \Lambda_\epsilon \in \bD_Q^\nc$. Now, let $0 \neq y \in \ker F(\Lambda)$, fix $1 \leq k < m^F_{\Lambda, y}$, and define $\widetilde y = e_{k + 1} \otimes y = [0 \, \dots \, 0 \, y]^t \in \bC^{(k+1)n}$. Then, note that $F(\widetilde \Lambda_\epsilon)\widetilde y = 0$. Applying the above NC TT identity to $V(Z) = [I - D \widehat Q(Z)]^{-1} C$ and using \Cref{thm:NC.spectral.char.of.order} (ii) (and \Cref{def:canonical.NC.Q-Jordan.jet.at.Lambda}), we get
\begin{equation*}
    \vec v_0^{(\widetilde \Lambda_\epsilon, \widetilde y)} = V(\widetilde \Lambda_\epsilon) \widetilde y = \bmat{\epsilon^k \vec v_k^{(\Lambda, y)}(W_1, \dots, W_k) \\ \epsilon^{k - 1} \vec v_{k - 1}^{(\Lambda, y)}(W_2, \dots, W_k) \\ \vdots \\ \vec v_0^{(\Lambda, y)}}.
\end{equation*}
In particular, this shows that
\begin{equation*}
    \spn \left\{ (u^* \otimes I_{\cU \otimes \cH}) \vec v_k^{(\Lambda, y)}(W) \, : \,\begin{array}{@{}l@{}}
        u \in \bC^{n}, \, 0 \neq y \in \ker F(\Lambda), \\
        W \in (M_n^d)^k, \, 0 \leq k < m^F_{\Lambda, y}
    \end{array}
    \right\} \subseteq \fJ_\Lambda.
\end{equation*}

\begin{lemma}\label{lemma:NC.Jordan.lift}
    Let $H : \bD_Q^\nc \to \bM^1$ be NC holomorphic with $H(0)\ne0$ and let $\Lambda \in \bD_Q^\nc(n)$, $n \in \bN$ be arbitrarily chosen. Then, for each $0 \neq y \in \bC^n$, there exists $\widetilde \Lambda \in S_\Lambda \cap M_{kn}^d$, $0 \neq \widetilde y \in \bC^{kn}$, $k \in \bN$ such that $H(\widetilde \Lambda) \widetilde y = e_1 \otimes y$.
\end{lemma}

\begin{proof}
    Choose $\epsilon>0$ such that
    $(1+\epsilon)\|Q(\Lambda)\|<1$.
    Since $H(0)\ne0$, the function
    $\det H((1-\epsilon t)\Lambda)$
    is not identically zero for $t \in [0,1/\epsilon]$. Hence, for some $k\in\bN$,
    \[
        g(t):=t^{k-1}H((1-\epsilon t)\Lambda)^{-1}y
        =\sum_{j=0}^\infty g_jt^j
    \]
    is analytic near $0$ and satisfies
    $H((1-\epsilon t)\Lambda)g(t)=t^{k-1}y$.

    Let $\widetilde\Lambda=\widetilde\Lambda_\epsilon$
    be as in \eqref{eqn:NC.Jordan.lift.eval} with $k$ diagonal blocks and
    $W_j=-\Lambda$ for every $1 \leq j < k$, and let $\widetilde y=(g_{k-1},\ldots,g_0)^t$. By \eqref{eqn:NC.Jordan.lift.eval}, the $i$th block
    of $H(\widetilde\Lambda)\widetilde y$ is precisely
    the $(k-i)$th Taylor coefficient of
    $H((1-\epsilon t)\Lambda)g(t)$.
    Thus, $H(\widetilde\Lambda)\widetilde y=e_1\otimes y$.
\end{proof}

\section{Commutative factorizations and Jordan jet theory}\label{subsec:commutative.counterparts}

Let us consider the Schur--Agler class $\cS\cA(\bD_Q)$ on the scalar/commutative matrix unit ball $\bD_Q \subset \bC^d$ for some $d \in \bN$, where $Q(z) = \sum_j z_j Q_j$ is an $s \times r$ matrix ($s, r \in \bN$) of linear homogeneous polynomials in $d$ variables. Let us use $\cU := \bC^r$ and $\cV := \bC^s$ to be consistent with the notation from the NC case.

\subsection{The basic factorization criteria}

Similar to \Cref{subsec:factorization.criteria}, let $f \in \cS\cA(\bD_Q)$ be associated with a unitary colligation $U = \bsmallmat{A & B \\ C & D} : \bsmallmat{\bC \\ \cV \otimes \cH} \to \bsmallmat{\bC \\ \cU \otimes \cH}$. We say that the closed subspaces $\cK \subseteq \cV \otimes \cH$ and $\cJ \subseteq \cU \otimes \cH$ form an \emph{admissible pair of subspaces} if $P_\cK (Q_j \otimes I_\cH) = (Q_j \otimes I_\cH) P_\cJ$ for all $1 \leq j \leq d$, and $D^* \cJ = \cK$. Here, $P_\cK, P_\cJ$ are, respectively, the orthogonal projections onto $\cK, \cJ$.

The proofs of \Cref{thm:NC.factorization} and \Cref{cor:nested.admissible.pairs} are solely based on the resolvent and the unitary colligation identities. In fact the same argument applies by simply considering the scalar level case, i.e., fixing $n = 1$ throughout the proof. The only subtlety is showing containment of the resulting factors within $\cS\cA(\bD_Q)$, since in the commutative case, being a contractive function on $\bD_Q$ is generally not sufficient for this. Nevertheless, our proof directly shows that, in the factorization $F = GH$, both $G, H$ have a unitary colligation associated to $Q$ that yields their containment in the noncommutative Schur--Agler class. However, in the commutative case, this is precisely how the Schur--Agler class $\cS\cA(\bD_Q)$ is defined: as the collection of all holomorphic functions that exhibit such a transfer-function realization. Therefore, we obtain the same conclusions here.

\begin{theorem}\label{thm:commutative.factorization.criteria}
    The conclusions from \Cref{thm:NC.factorization} and \Cref{cor:nested.admissible.pairs} also hold when $\ncSADQ$ is replaced with $\cS\cA(\bD_Q)$.
\end{theorem}

\subsection{Commutative Jordan jet theory}

First, let us recall the standard multi-index notations: $\bN_0 = \{0, 1, \dots\}$, $\alpha = (\alpha_1, \dots, \alpha_d) \in \bN_0^d$, $z^\alpha = z_1^{\alpha_1} \dots z_d^{\alpha_d}$, $|\alpha| = \sum_j \alpha_j$, and $\alpha ! = \prod_j \alpha_j !$. Fix a matrix unit ball $\bD_Q \subset \bC^d$ and some $f \in \cS\cA(\bD_Q)$ with $f\not\equiv0$. For any $\lambda \in \bD_Q$ with $f(\lambda) = 0$, its \emph{homogeneous order} (or simply, \emph{order}) is defined as
\begin{equation*}
    m_\lambda := \min \left\{|\alpha| \ : \ \partial^\alpha f(\lambda) := \frac{\partial^\alpha f}{\partial z^\alpha} \bigg\vert_{z = \lambda} \neq 0\right\}.
\end{equation*}
If $\lambda$ is not a zero of $f$, then we set $m_\lambda = 0$.

The corresponding (commuting) $Q$-Jordan jets that encode these orders are as follows. Once again, we use the notation $\widehat Q(\lambda) := Q(\lambda) \otimes I_\cH$ for convenience.

\begin{definition}\label{def:commutative.Jordan.jets}
    For $\lambda \in \bD_Q$ and $0\neq v_0 \in \ker [D^* - \widehat Q(\lambda)]$, a \emph{normalized (commutative) $Q$-Jordan jet of length $m$} with initial vector $v_0$ is a family of vectors
    \begin{equation*}
        \{v_\alpha \in \cU \otimes \cH \ : \ \alpha \in \bN_0^d, \, |\alpha| < m \}
    \end{equation*}
    satisfying
    \begin{equation}\label{eq:comm-jet-relations}
        [D^* - \widehat Q(\lambda)] v_\alpha = \sum_{j \, : \, \alpha_j > 0} \widehat Q_j v_{\alpha - e_j}, \quad C^* v_\alpha =0, \quad \forall 1 \leq |\alpha| < m.
    \end{equation}
    Here, $e_j$ is the $j$th coordinate multi-index $(0, \dots, 1, \dots 0 )$.

    We say that the jet is \emph{maximal}, or that it has maximal length $m$ if there is no other vector jet of length $m+1$ containing the one above and satisfying both conditions for $1 \leq |\alpha| < m + 1$.
\end{definition}

The $k$-linear maps of NC Jordan jets are replaced by ordinary Taylor coefficients in the commutative case, and so we only have to consider a family of vectors. The corresponding commutative $Q$-spectral classification of zeros up to homogeneous orders is therefore the following. Here, we suppose $f$ corresponds to the transfer-function of some unitary colligation $U = \bsmallmat{A & B \\ C & D}$.

\begin{theorem}\label{thm:commutative.spectral.char.zero.orders}
    For every $\lambda \in \cZ_{\bD_Q}(f)$, the following statements hold:
    \begin{enumerate}[itemsep=2mm]
        \item[(i)] For $v_0 := [I - D \widehat Q(\lambda)]^{-1} C$, we have
        \begin{equation*}
            \ker [D^* - \widehat Q(\lambda)] = \spn \{v_0\}, \quad C^* v_0 = 1.
        \end{equation*}

        \item[(ii)] $m_\lambda = m$ if and only if $v_0$ is the initial vector of a normalized $Q$-Jordan jet of maximal length $m$. Moreover, 
        \begin{equation*}
            v_\alpha = [I - D \widehat Q(\lambda)]^{-1} D \sum_{j \, : \, \alpha_j > 0} \widehat Q_j v_{\alpha - e_j}, \quad 1 \leq |\alpha| < m.
        \end{equation*}
        Equivalently, for $V(z) := [I - D \widehat Q(z)]^{-1} C$, we have $v_\alpha = \tfrac{1}{\alpha!} \partial^\alpha V(\lambda)$, and so the vectors $v_\alpha$ are canonically determined by the unitary colligation $U$.
    \end{enumerate}
\end{theorem}

The proof follows exactly the same steps as \Cref{thm:NC.spectral.char.of.order}. That is, take the vector-valued function $V(\lambda)$ as defined above and use the state-space identities as well as unitarity of $U$ to get
\begin{equation}\label{eq:comm.state-space.identity.V}
    C^* V(z) = 1 - \overline{A} f(z), \quad [D^* - \widehat Q(z)] V(z) = - B^* f(z).
\end{equation}
Then, compare the power-series coefficients of $V(z)$ and $f(z)$ in a small neighborhood centered at $\lambda$. All calculations are the simpler versions of those from \Cref{thm:NC.spectral.char.of.order} by taking $n = 1$.

\subsection{Local and global admissible subspaces}

For the zeros of $f$, assuming $f(0)\neq0$, we now define the local and global admissible spaces as in the NC case. Let us write $v_\alpha^\lambda$ for the vectors in the canonical maximal Jordan jet family given by the recursive relationship from \Cref{thm:commutative.spectral.char.zero.orders} (ii) for any given $\lambda \in \cZ_{\bD_Q}(f)$.

\begin{definition}\label{def:comm.local.global.Jordan.spaces}
    The \emph{local $Q$-Jordan space} at $\lambda \in \cZ_{\bD_Q}(f)$ is defined as
    \begin{equation*}
        \fJ_\lambda := \spn \left\{ v_\alpha^\lambda \ : \ 0 \leq |\alpha| < m_\lambda \right\},
    \end{equation*}
    and the \emph{local admissible space} $\cJ_\lambda \subset \cU \otimes \cH$ is then defined as $\cJ_\lambda := \overline \spn (\fA \fJ_\lambda)$, where
    \begin{equation*}
        \fA := \alg \left\{ I, D^{-*} \widehat Q_j, \widehat Q_j^* D^* \in \cB(\cU \otimes \cH) \ : \ 1 \leq j \leq d \right\}.
    \end{equation*}
    This gives the local admissible subspace pair $(\cJ_\lambda, \cK_\lambda := D^* \cJ_\lambda)$. Similarly, the \emph{global $Q$-Jordan space} is defined as
    \begin{equation*}
        \fJ_\cZ := \underset{\lambda \in \cZ_{\bD_Q}(f)}{\spn} \fJ_\lambda ,
    \end{equation*}
    and the \emph{global admissible space} $\cJ_\cZ$ is defined as $\cJ_\cZ := \overline \spn (\fA \fJ_\cZ)$, along with the global admissible pair $(\cJ_\cZ, \cK_\cZ := D^* \cJ_\cZ)$.
\end{definition}

Similar to the NC case, it is clear that both $(\cJ_\lambda, \cK_\lambda)$ and $(\cJ_\cZ, \cK_\cZ)$ are both admissible pairs for factorization.

\section{Local and global factorization results}\label{section_thmA}

\subsection{NC factorization}\label{subsec:loc.and.global.NC.factorization}

We have now developed the NC $Q$-Jordan jets needed for our first main result, the local NC factorization theorem for $\ncSADQ$.

\begin{theorem}\label{thm:NC.local.factorization.main}
    Fix $F \in \ncSADQ$ with $F(0) \neq 0$ associated with a unitary colligation $U = \bsmallmat{A & B \\ C & D} : \bsmallmat{\bC \\ \cV \otimes \cH} \to \bsmallmat{\bC \\ \cU \otimes \cH}$. For any $\Lambda \in \cZ_{\bD_Q^\nc}(F)$, the local admissible subspace pair $(\cJ_\Lambda, \cK_\Lambda)$ provides a factorization $F = G_\Lambda b_\Lambda$ with $G_\Lambda, b_\Lambda \in \ncSADQ$, $b_\Lambda(0) > 0$, and $G_\Lambda$ invertible in a uniformly open neighborhood of $\Lambda$. In particular, for each $\widetilde \Lambda \in S_\Lambda$ we get
    \begin{equation}\label{eqn:local.NC.factor.criteria}
        \ker F(\widetilde \Lambda) = \ker b_\Lambda(\widetilde \Lambda), \quad m_{\widetilde \Lambda, y}^F = m_{\widetilde \Lambda, y}^{b_\Lambda} \quad (0 \neq y \in \ker F(\widetilde \Lambda)), \quad m_{\widetilde \Lambda}^F = m_{\widetilde \Lambda}^{b_\Lambda}.
    \end{equation}
    
    Moreover, each of the following properties holds.
    \begin{enumerate}[itemsep=2mm]
        \item[(i)] Both $G_\Lambda$ and $b_\Lambda$ admit unitary realizations as in \eqref{eqn:TFR.NC.factors} through a block decomposition of $U$ given by $\cU \otimes \cH = {\cJ_\Lambda}^\perp \oplus \cJ_\Lambda$ and $\cV \otimes \cH = {\cK_\Lambda}^\perp \oplus \cK_\Lambda$.
        
        \item[(ii)] $G_\Lambda$ is a unimodular constant if and only if $C \in \cJ_\Lambda$, and $b_\Lambda \equiv 1$ if and only if $C \in {\cJ_\Lambda}^\perp$. Consequently, neither is a unimodular constant if and only if $0 < \|P_{\cJ_\Lambda} C\| < \|C\|$.

        \item[(iii)] Suppose $F = G' b'$ is a factorization with respect to an admissible subspace pair $(\cJ', \cK')$. Then the following are equivalent.
        \begin{enumerate}[itemsep=2mm, leftmargin=12mm]
            \item $G'(\Lambda)$ is invertible.

            \item $\ker F(\widetilde \Lambda) = \ker b'(\widetilde \Lambda)$ for every $\widetilde \Lambda \in S_\Lambda$.

            \item $\cJ_\Lambda \subseteq \cJ'$.
        \end{enumerate}
        
        \item[(iv)] $b_\Lambda$ is the unique normalized (i.e., $b_\Lambda(0) > 0$) right factor that maximizes $b'(0)$ among all factorizations $F = G' b'$ satisfying the equivalent conditions in (iii) for the fixed realization $U$.
    \end{enumerate}
\end{theorem}

\begin{proof}
    By admissibility of $(\cJ_\Lambda,\cK_\Lambda)$,
    \Cref{thm:NC.factorization} gives the required
    factorization $F=G_\Lambda b_\Lambda$, with unitary
    realizations as in \eqref{eqn:TFR.NC.factors}.
    In particular,
    \[
        b_\Lambda(0)=\sqrt{1-\|P_{\cJ_\Lambda}C\|^2}>0,
        \quad
        G_\Lambda(0)=\frac{F(0)}{b_\Lambda(0)}.
    \]
    Since $|F(0)|^2=1-\|C\|^2$, these formulas
    immediately give (i) and (ii).

    To prove (iii), fix any factorization $F=G'b'$
    associated to an admissible pair $(\cJ',\cK')$.
    By \Cref{cor:nested.admissible.pairs},
    \begin{align}\label{equation-4.11}
        P_{\cJ'^\perp}V(Z)=V_{G'}(Z)b'(Z),
    \end{align}
    where projections are amplified at the corresponding
    levels.
    If $G'(\Lambda)$ is invertible, so is
    $G'(\widetilde\Lambda)$ for every
    $\widetilde\Lambda\in S_\Lambda$, by upper triangularity.
    Thus (a)$\Rightarrow$(b).
    Under (b), for every such $\widetilde\Lambda$ and
    $\widetilde y\in\ker F(\widetilde\Lambda)$, the above
    identity gives
    $P_{\cJ'^\perp}V(\widetilde\Lambda)\widetilde y=0$.
    Hence $\fJ_\Lambda\subseteq\cJ'$ and admissibility
    gives $\cJ_\Lambda\subseteq\cJ'$, proving
    (b)$\Rightarrow$(c).

    Now assume (c), and suppose $G'(\Lambda)y=0$ for some
    $0\ne y\in\bC^n$. By \Cref{lemma:NC.Jordan.lift},
    choose $\widetilde\Lambda\in S_\Lambda\cap M_{kn}^d$
    and $\widetilde y$ such that
    $b'(\widetilde\Lambda)\widetilde y=e_1\otimes y$.
    By upper triangularity,
    \[
        F(\widetilde\Lambda)\widetilde y
        =G'(\widetilde\Lambda)(e_1\otimes y)
        =e_1\otimes G'(\Lambda)y=0.
    \]
    By definition of $\fJ_\Lambda$ and (c),
    $V(\widetilde\Lambda)\widetilde y
    \in\bC^{kn}\otimes\cJ'$.
    Thus \eqref{equation-4.11} yields
    \[
        0=P_{\cJ'^\perp}V(\widetilde\Lambda)\widetilde y
        =V_{G'}(\widetilde\Lambda)(e_1\otimes y)
        =e_1\otimes V_{G'}(\Lambda)y.
    \]
    But \eqref{eqn:NC.hom.order.proof.2} applied to
    the factor colligation gives
    $(I_n\otimes C_{G'}^*)V_{G'}(\Lambda)y=y\ne0$,
    a contradiction. This proves (c)$\Rightarrow$(a).

    Taking $(\cJ',\cK')=(\cJ_\Lambda,\cK_\Lambda)$ in
    (iii), we obtain invertibility of $G_\Lambda(\Lambda)$
    and equality of the kernels in
    \eqref{eqn:local.NC.factor.criteria}.
    To show uniform local invertibility, write
    $G=G_\Lambda$, $q=\|Q(\Lambda)\|$ and
    $\alpha=\|G(\Lambda)^{-1}\|$.
    For $X\in\bD_Q^\nc(mn)$ with
    $\|Q(X)-Q(I_m\otimes\Lambda)\|<\delta<1-q$,
    the resolvent identity in the realization of $G$
    and contractivity of the factor blocks give
    \[
        \|G(X)-G(I_m\otimes\Lambda)\|
        \leq\frac{\delta}{(1-q-\delta)(1-q)}.
    \]
    In particular, $\delta\leq(1-q)^2/(2\alpha+1-q)$
    implies $\|I-G(X)G(I_m\otimes\Lambda)^{-1}\|\leq1/2$.
    By the Neumann series, $G(X)$ is invertible with
    $\|G(X)^{-1}\|\leq2\alpha$, uniformly in $m$. This includes the uniformly open neighborhood of radius $\delta/\sum_j\|Q_j\|$ in the supremum norm.

    Finally, at any $\widetilde\Lambda\in S_\Lambda$,
    comparison of the TT coefficients of $F=G_\Lambda b_\Lambda$
    gives
    \[
        F_{\widetilde\Lambda}^{(k)}(W)
        =\sum_{j=0}^k
        (G_\Lambda)_{\widetilde\Lambda}^{(j)}
        (W_1,\ldots,W_j)
        (b_\Lambda)_{\widetilde\Lambda}^{(k-j)}
        (W_{j+1},\ldots,W_k).
    \]
    Since $G_\Lambda(\widetilde\Lambda)$ is invertible,
    the first nonzero coefficient of $b_\Lambda$, both
    with and without application to
    $\widetilde y\in\ker F(\widetilde\Lambda)$,
    occurs at precisely the same degree as that of $F$.
    This completes \eqref{eqn:local.NC.factor.criteria}.
    Assertion (iv) follows from (iii)(c) and
    \Cref{cor:nested.admissible.pairs}.
\end{proof}

\begin{remark}
    The zero-carrying factor $b_\Lambda$ need not be irreducible, i.e., it may factor into two nonconstant Schur--Agler functions. Already for $\bD$, a zero of order greater than one gives a power of an elementary Blaschke factor; see \Cref{cor:disk.Blaschke.factorization}.
\end{remark}

\begin{theorem}\label{thm:NC.global.factorization.main}
    Under the hypotheses of \Cref{thm:NC.local.factorization.main}, the global admissible pair $(\cJ_\cZ, \cK_\cZ)$ provides a factorization $F = G b$ with $G, b \in \ncSADQ$, $b(0) > 0$, and $G$ invertible on $\bD_Q^\nc$. In particular, for each $X \in \bD_Q^\nc$, we have
    \begin{equation*}
        \ker F(X) = \ker b(X), \quad m^F_{X,y} = m^b_{X,y} \quad (0 \neq y \in \ker F(X)), \qand m^F_X = m^b_X.
    \end{equation*}
Moreover, the conclusions (i)--(iv) of \Cref{thm:NC.local.factorization.main} hold after replacing the admissible pair $(\cJ_\Lambda, \cK_\Lambda)$ with $(\cJ_\cZ, \cK_\cZ)$, and using the following modification of (iii).
    \begin{enumerate}[itemsep=2mm]
        \item[(iii')] Suppose $F = G' b'$ is a factorization with respect to an admissible subspace pair $(\cJ', \cK')$. Then the following are equivalent.
        \begin{enumerate}[itemsep=2mm, leftmargin=12mm]
            \item $G'$ is invertible on $\bD_Q^\nc$.

            \item $\ker F(X) = \ker b'(X)$ for every $X \in \bD_Q^\nc$.

            \item $\cJ_\cZ \subseteq \cJ'$.
        \end{enumerate}
    \end{enumerate}
\end{theorem}

\begin{proof}
    The proof is identical to that of \Cref{thm:NC.local.factorization.main}, except we only need to show that $G$ is invertible on $\bD_Q^\nc$. However, this is easy since for a zero $\Lambda$ the same argument using the Jordan lift in \Cref{lemma:NC.Jordan.lift} as above yields $G(\Lambda)$ is invertible. For any other $X \in \bD_Q^\nc$, $F(X)$ is already invertible and, therefore, so is $G(X)$.
\end{proof}

\begin{remark}\label{subsec:factorization.at.origin}
    The local and global zero-preserving conclusions extend to
    $F(0)=0$ after a preliminary factorization.
    Indeed, let $F\in\ncSADQ$, $F\not\equiv0$, satisfy
    $F(0)=0$, and fix $U=\bsmallmat{0&B\\C&D}$.
    Choose the least closed subspace pair $(\cJ_0,\cK_0)$
    satisfying
    \[
        \begin{gathered}
            C\in\cJ_0,\qquad
            D^*\cJ_0=\cK_0\cap\ker B,\\
            P_{\cK_0}\widehat Q_j
            =\widehat Q_jP_{\cJ_0},
            \qquad 1\leq j\leq d.
        \end{gathered}
    \]
    Such a pair exists by intersections, since
    $D^*:C^\perp\to\ker B$ is unitary.
    Using the block notation of
    \Cref{thm:NC.factorization} relative to this pair,
    we have $C_1=0$,
    $\ran D_{22}^*=\ker B_2$, and
    $D_{12}D_{22}^*=0$.
    Thus $A_{F_0}:=\|B_2\|>0$, since otherwise
    $D_{12}=0$ and $F\equiv0$, and the colligations
    \[
        U_{F_0}
        :=
        \bmat{
            A_{F_0}&B_1\\
            A_{F_0}^{-1}D_{12}B_2^*&D_{11}
        },
        \qquad
        U_{b_0}
        :=
        \bmat{
            0&A_{F_0}^{-1}B_2\\
            C&D_{22}
        }
    \]
    are unitary and have cascade $U$.
    Since the compressed pencils satisfy
    $\|Q^{(i)}(X)\|\leq\|Q(X)\|<1$, their transfer
    functions belong to $\ncSADQ$ and give
    \[
        F=F_0b_0,\qquad
        F_0(0)=A_{F_0}>0,\qquad b_0(0)=0.
    \]
    For a given $\Lambda$, apply
    \Cref{thm:NC.local.factorization.main} to $F_0$
    to obtain $F_0=G\widehat b$, taking
    $\widehat b=1$ if $F_0(\Lambda)$ is already invertible.
    Then $F=Gb$, where $b:=\widehat b\,b_0$ and
    $G$ is invertible in a uniformly open neighborhood
    of $\Lambda$. Hence $b$ preserves the zero pairs
    and their homogeneous orders there.
    The same argument applies in the commutative setting after lifting $U_{F_0}$ and $U_{b_0}$ as in \Cref{thm:NC.factorization}, using $D_{22}+A_{F_0}^{-1}CB_2$ for the lift of $U_{F_0}$ and the unitary polar part of $D_{11}$ for the lift of $U_{b_0}$.
\end{remark}

\subsection{Commutative factorization}

Using the terminology from \Cref{subsec:commutative.counterparts},
we now establish the commutative counterparts of the local and
global factorization theorems. The basic factorization construction
is unchanged; the zero-preservation property follows directly from
the commutative state-space identities and Taylor coefficients.

\begin{theorem}\label{thm:comm.factorization.local}
    Fix $f \in \cS\cA(\bD_Q)$ with $f(0) \neq 0$ associated with a unitary colligation $U = \bsmallmat{A & B \\ C & D} : \bsmallmat{\bC \\ \cV \otimes \cH} \to \bsmallmat{\bC \\ \cU \otimes \cH}$. For any $\lambda \in \cZ_{\bD_Q}(f)$, the admissible subspace pair $(\cJ_\lambda, \cK_\lambda)$ provides a factorization $f = b_\lambda g_\lambda$ with $b_\lambda, g_\lambda \in \cS\cA(\bD_Q)$, $b_\lambda(0) > 0$, and $g_\lambda$ invertible in an open neighborhood of $\lambda$. In particular, we have $m_\lambda^f = m_\lambda^{b_\lambda}$.

    Moreover, each of the following properties holds.
    \begin{enumerate}[itemsep=2mm]
        \item[(i)] Both $b_\lambda$ and $g_\lambda$ admit unitary realizations as in \eqref{eqn:TFR.NC.factors} through a block decomposition of $U$ given by $\cU \otimes \cH = {\cJ_\lambda}^\perp \oplus \cJ_\lambda$ and $\cV \otimes \cH = {\cK_\lambda}^\perp \oplus \cK_\lambda$.

        \item[(ii)] $g_\lambda$ is a unimodular constant if and only if $C \in \cJ_\lambda$, and $b_\lambda \equiv 1$ if and only if $C \in {\cJ_\lambda}^\perp$. Consequently, neither is a unimodular constant if and only if $0 < \|P_{\cJ_\lambda} C \| < \|C\|$.

        \item[(iii)] Suppose $f = b' g'$ is a factorization with respect to an admissible pair $(\cJ', \cK')$. Then the following are equivalent.
        \begin{enumerate}[itemsep = 2mm, leftmargin=12mm]
            \item $g'(\lambda)$ is invertible.

            \item $m_\lambda^f = m_\lambda^{b'}$.

            \item $\cJ_\lambda \subseteq \cJ'$.
        \end{enumerate}

        \item[(iv)] $b_\lambda$ is the unique normalized (i.e., $b_\lambda(0) > 0$) factor that maximizes $b'(0)$ among all factorizations $f = b' g'$ satisfying the equivalent conditions in (iii) for the fixed realization $U$.
    \end{enumerate}
\end{theorem}

\begin{proof}
    By \Cref{thm:commutative.factorization.criteria}, the
    admissible pair $(\cJ_\lambda,\cK_\lambda)$ gives a
    factorization $f=b_\lambda g_\lambda$ with the stated
    unitary realizations and
    \[
        b_\lambda(0)
        =\sqrt{1-\|P_{\cJ_\lambda}C\|^2}>0,
        \quad
        g_\lambda(0)=\frac{f(0)}{b_\lambda(0)}.
    \]
    This proves (i). Together with
    $|f(0)|^2=1-\|C\|^2$, these formulas and unitarity
    of the factor colligations also give (ii).

    Put $m=m_\lambda^f$ and
    $V(z)=[I-D\widehat Q(z)]^{-1}C$.
    Consider any factorization $f=b'g'$ arising from an
    admissible pair $(\cJ',\cK')$, and let $V_{g'}$ be
    the state map of the corresponding factor colligation
    $U_{g'}$.
    By \Cref{thm:commutative.factorization.criteria} and
    \eqref{eq:comm.state-space.identity.V},
    \[
        P_{\cJ'^\perp}V(z)=V_{g'}(z)b'(z),
        \quad
        C_{g'}^*V_{g'}(z)
        =1-\overline{g'(0)}g'(z).
    \]
    Consequently,
    \[
        b'(z)
        =C_{g'}^*P_{\cJ'^\perp}V(z)
         +\overline{g'(0)}f(z).
    \]
    Since $\partial^\alpha f(\lambda)=0$ for $|\alpha|<m$,
    the above identities give
    \[
        \begin{aligned}
            m_\lambda^{b'}\geq m
            &\iff
            P_{\cJ'^\perp}\partial^\alpha V(\lambda)=0,
            \quad \forall|\alpha|<m\\
            &\iff \cJ_\lambda\subseteq\cJ'.
        \end{aligned}
    \]
    The last equivalence follows because $\fJ_\lambda$
    is spanned by the Taylor coefficients of $V$ of
    degree below $m$, and admissibility makes $\cJ'$
    invariant under $\fA$.
    On the other hand, orders add under multiplication: $m=m_\lambda^f
         =m_\lambda^{b'}+m_\lambda^{g'}$.
    Thus
    \[
        \cJ_\lambda\subseteq\cJ'
        \iff m_\lambda^{b'}=m_\lambda^f
        \iff g'(\lambda)\neq0,
    \]
    proving (iii). Taking $(\cJ',\cK')=
    (\cJ_\lambda,\cK_\lambda)$ shows that
    $g_\lambda(\lambda)\neq0$. Hence $g_\lambda$ is
    invertible in an open neighborhood of $\lambda$,
    and $m_\lambda^{b_\lambda}=m_\lambda^f$.

    Finally, for any normalized factorization as in
    (iii), the inclusion $\cJ_\lambda\subseteq\cJ'$ gives
    \[
        b'(0)
        =\sqrt{1-\|P_{\cJ'}C\|^2}
        \leq
        \sqrt{1-\|P_{\cJ_\lambda}C\|^2}
        =b_\lambda(0).
    \]
    The commutative version of
    \Cref{cor:nested.admissible.pairs} shows that equality
    holds if and only if $b'=b_\lambda$. This proves (iv).
\end{proof}

\begin{theorem}\label{thm:comm.factorization.global}
    Under the hypotheses of \Cref{thm:comm.factorization.local}, the global admissible pair $(\cJ_\cZ, \cK_\cZ)$ provides a factorization $f = bg$ with $b, g \in \cS\cA(\bD_Q)$, $b(0) > 0$, and $g$ invertible on $\bD_Q$. In particular, for each $\lambda \in \bD_Q$, we have
    \begin{equation*}
        f(\lambda) = 0 \iff b(\lambda) = 0 \qand m_\lambda^f = m_\lambda^b.
    \end{equation*}

    Moreover, the conclusions (i)--(iv) of \Cref{thm:comm.factorization.local} hold after replacing the admissible pair $(\cJ_\lambda, \cK_\lambda)$ with $(\cJ_\cZ, \cK_\cZ)$, and using the following modification of (iii).
    \begin{enumerate}
        \item[(iii')] Suppose $f = bg$ is a factorization with respect to an admissible subspace pair $(\cJ', \cK')$. Then the following are equivalent.
        \begin{enumerate}[itemsep=2mm, leftmargin=12mm]
            \item $g'$ is invertible on $\bD_Q$.

            \item $m_\lambda^f = m_\lambda^{b'}$ for all $\lambda \in \bD_Q$.

            \item $\cJ_\cZ \subseteq \cJ'$.
        \end{enumerate}
    \end{enumerate}
\end{theorem}

\begin{proof}
    Apply \Cref{thm:commutative.factorization.criteria}
    to $(\cJ_\cZ,\cK_\cZ)$.
    Since $\cJ_\lambda\subseteq\cJ_\cZ$ for every
    $\lambda\in\cZ_{\bD_Q}(f)$, part (iii) of
    \Cref{thm:comm.factorization.local} gives
    $g(\lambda)\neq0$ at every zero of $f$.
    At all other points, $f=bg\neq0$ already implies
    $g\neq0$. Thus $g$ is invertible on $\bD_Q$,
    and $m_\lambda^f=m_\lambda^b$ everywhere. The equivalences in (iii') follow by applying the local equivalences at every zero of $f$ and using
    \[
        \cJ_\cZ
        =\overline{\spn}
          \{\cJ_\lambda:\lambda\in\cZ_{\bD_Q}(f)\}.
    \]
    Parts (i), (ii), and (iv) follow from the same
    colligation formulas and nested-factorization
    argument as in the local theorem.
\end{proof}

A direct application to the disk case $Q(z) = z$, $\bD_Q = \bD$, is that our local and global factorizations yield the appropriate Blaschke factors. Recall that a \emph{Blaschke product} is a function defined from a finite or countably infinite collection of points $\Lambda = \{\lambda_\iota\}_{\iota \in I} \subset \bD\setminus\{0\}$ along with multiplicities $m_\iota \in \bN$ satisfying the \emph{Blaschke condition} $\sum_{\iota \in I} m_\iota (1 - |\lambda_\iota|) < \infty$, via
\begin{equation*}
    b_\Lambda(z) = \prod_{\iota \in I} \left[ \frac{|\lambda_\iota|}{\lambda_\iota} \cdot \left(\frac{\lambda_\iota - z}{1 - \overline{\lambda}_\iota z}\right)\right]^{m_\iota}.
\end{equation*}
In particular, the global factorization we have is the classical Riesz factorization \cite{Duren-Book}. Recall that for the unit disk, the Schur--Agler class is precisely the Schur class $\cS(\bD)$, which consists of all contractive holomorphic functions on $\bD$.

\begin{corollary}\label{cor:disk.Blaschke.factorization}
    Suppose $f \in \cS(\bD)$ with $f(0) \neq 0$ is associated with the unitary realization $U = \bsmallmat{A & B \\ C & D} \in \cB (\bC \oplus \cH)$. Then the following hold.
    \begin{enumerate}
        \item[(i)] $\cZ_\bD(f) = \sigma_p(D^*) \cap \bD$. Thus, $\sigma_p(D^*) \cap \bD$ is countable.

        \item[(ii)] For any $\lambda \in \cZ_\bD(f)$, its order $m_\lambda = \dim E_\lambda$, where $E_\lambda$ is the generalized eigenspace for $D^*$ corresponding to $\lambda$. Moreover, $D^* \vert_{E_\lambda}$ acts as a single Jordan block of size $m_\lambda$ with respect to the canonical local Jordan basis
        \begin{equation*}
            \left\{v_k^\lambda := \big( D [I - \lambda D]^{-1}\big)^k [I - \lambda D]^{-1} C \ : \ 0 \leq k < m_\lambda\right\}.
        \end{equation*}

        \item[(iii)] In the local factorization $f = b_\lambda g_\lambda$, we have
        \begin{equation*}
            b_\lambda(z) = \left[\frac{|\lambda|}{\lambda} \cdot \left(\frac{\lambda - z}{1 - \overline{\lambda} z}\right)\right]^{m_\lambda}.
        \end{equation*}

        \item[(iv)] In the global factorization $f = b g$, we have
        \begin{equation*}
            b(z) = \prod_{\lambda \in \cZ_\bD(f)} \left[\frac{|\lambda|}{\lambda} \left( \frac{\lambda - z}{1 - \overline \lambda z} \right)\right]^{m_\lambda},
        \end{equation*}
        the Blaschke factor associated to $f$.
    \end{enumerate}
\end{corollary}

\begin{proof}
    Part (i) is precisely the conclusion of \cite[Theorem C]{Kumar-Sampat} for the case $Q(z)=z$. Then (ii) follows from the Jordan chain description of the canonical Jordan jets in \Cref{eg:Q-Jordan.type.chain.level.1} (1) and their maximality via \Cref{thm:commutative.spectral.char.zero.orders} (ii). Indeed, $\ker(D^*-\lambda I)$ is one-dimensional, and any Jordan chain starting with $v_0^\lambda$ can be normalized by adding linear combinations of its lower members, since $C^*v_0^\lambda=1$. The one-dimensional eigenspace and maximality of this chain therefore exclude any further generalized eigenvectors.

    To prove (iii) and (iv), let $S\subset\cZ_\bD(f)$ be any finite subset and define $\cJ_S=\spn_{\lambda\in S}E_\lambda$. By the $D^*$ and $D^{-*}$ invariance of each $E_\lambda$, the pair $(\cJ_S,\cJ_S)$ is admissible and gives a factorization $f=b_Sg_S$, with $b_S(0)>0$. Write $U_{b_S}=\bsmallmat{A_{b_S}&B_{b_S}\\ C_{b_S}&D_S}$ for the corresponding factor colligation, where $D_S=(D^*|_{\cJ_S})^*$. Unitarity gives
    \begin{equation*}
        \bmat{A_{b_S}&zB_{b_S}\\ C_{b_S}&zD_S-I}
        =U_{b_S}\bmat{1&-C_{b_S}^*\\ 0&zI-D_S^*}.
    \end{equation*}
    Taking determinants and using the Schur complement on the left, we obtain
    \begin{equation}\label{eq:blaschke.from.determinant}
        b_S(z)=\det U_{b_S}\frac{\det(D_S^*-zI)}{\det(I-zD_S)}.
    \end{equation}
    The eigenvalues of $D_S^*$ are precisely the $\lambda\in S$, with algebraic multiplicities $m_\lambda$. Since $b_S(0)>0$ and $|\det U_{b_S}|=1$, it follows that
    \begin{equation*}
        b_S(z)=\prod_{\lambda\in S}\left[\frac{|\lambda|}{\lambda}\cdot\left(\frac{\lambda-z}{1-\overline\lambda z}\right)\right]^{m_\lambda}.
    \end{equation*}
    Taking $S=\{\lambda\}$ proves (iii).

    Note that the global admissible space is precisely $\cJ_\cZ = \overline \spn_{\lambda \in \cZ_\bD(f)} E_\lambda$ giving the corresponding global factorization $f = bg$. Now, let $S_N$ increase to the full zero set $\cZ_\bD(f)$, and write $b_N = b_{S_N}$. The projections $P_N$ onto $\cJ_{S_N}$ converge strongly to $P_{\cJ_\cZ}$ onto $\cJ_\cZ$. Thus, the factorization formula gives
    \begin{equation*}
        \prod_{\lambda \in S_N} |\lambda|^{m_\lambda} = b_N(0) = \sqrt{1 - \|P_N C\|^2} \to b(0) > 0.
    \end{equation*}
    In particular, this shows that $\cZ_\bD(f)$ counting orders satisfies the Blaschke condition:
    \begin{equation*}
        \lim_{N \to \infty} \prod_{\lambda \in S_N} |\lambda|^{m_\lambda} > 0 \implies \sum_{\lambda \in \cZ_\bD(f)} m_\lambda(1 - |\lambda|) < \infty.
    \end{equation*}
    Using \Cref{cor:nested.admissible.pairs}, we get a factorization $b=h_Nb_N$ with $h_N\in\cS(\bD)$, $N\in\bN$, for the nested subspaces $\cJ_{S_N}\subset\cJ_\cZ$. Since $h_N(0)=\tfrac{b(0)}{b_N(0)}>0$ tends to $1$, the Schwarz--Pick lemma gives, for $|z|\le r<1$,
    \begin{equation*}
        |h_N(z)-h_N(0)|\le r|1-h_N(0)h_N(z)|.
    \end{equation*}
    By the triangle inequality, we have
    \begin{equation*}
        (1-rh_N(0))|1-h_N(z)|\le(1+r)(1-h_N(0)),
    \end{equation*}
    and so
    \begin{equation*}
        \sup_{|z|\le r}|1-h_N(z)|\le\frac{1+r}{1-r}(1-h_N(0))\longrightarrow0.
    \end{equation*}
    Thus $h_N\to1$ locally uniformly, and hence $b_N\to b$ locally uniformly as well.
\end{proof}

\section{Outer--singular--Blaschke factorization on
\texorpdfstring{$\fC_d$}{the NC column ball}}

We now apply our results to the NC column ball $\fC_d$,
corresponding to $Q(Z)=\col(Z_1,\dots,Z_d)$ with $\cU=\bC$ and $\cV=\bC^d$. Throughout this section,
we include both finite and separable infinite-dimensional levels:
\begin{equation*}
    \fC_d(\cE)
    =
    \Big\{
        X\in\cB(\cE)^d :
        \left\|\textstyle\sum_j X_j^*X_j\right\|^{1/2}<1
    \Big\}.
\end{equation*}
For $\cE=\bC^n$, this recovers $\fC_d(n)$. Since all separable
infinite-dimensional Hilbert spaces are unitarily equivalent, one
fixed choice of $\cE$ suffices for the infinite level.

Every $F\in\cS\cA(\fC_d)$ admits a realization through a unitary
\begin{equation*}
    U=
    \bmat{A&B_1&\cdots&B_d\\C&D_1&\cdots&D_d}
    :
    \bmat{\bC\\\cH^d}
    \to
    \bmat{\bC\\\cH},
\end{equation*}
with transfer function
\begin{equation*}
    F(X)
    =
    I_\cE\otimes A
    +
    \Big(\sum_{j=1}^d X_j\otimes B_j\Big)
    \Big[I-\sum_{j=1}^d X_j\otimes D_j\Big]^{-1}
    (I_\cE\otimes C),
    \quad \forall X\in\fC_d(\cE).
\end{equation*}
Since $D=[D_1\ \cdots\ D_d]$ is contractive,
$\|\sum_j X_j\otimes D_j\|\le\|D\|\,\|Q(X)\|<1$,
so the resolvent is given by its Neumann series at every level.
The proof of \Cref{thm:NC.factorization} therefore extends to the
infinite level: its unitary and resolvent identities, and the block
decomposition forced by \eqref{eqn:NC.factorization.criteria},
do not depend on the dimension of $\cE$.

\subsection{NC Hardy space}

Recall that the \emph{NC Hardy space} $\bH_d^2=H^2(\fC_d)$ consists
of NC power series $F(Z)=\sum_{w}F_wZ^w$ satisfying $\|F\|_2^2
    :=
    \sum_{w}|F_w|^2
    <
    \infty$. With its coefficient inner product, $\bH_d^2$ is an NC reproducing
kernel Hilbert space; see \cite{Ball-Marx-Vinnikov-JFA-2016}.
In our column convention, its \emph{NC Szeg\"o kernel} is
\begin{equation*}
    K(Z,W)[T]
    :=
    \sum_{\alpha\in\bF_d^+}(W^\alpha)^*TZ^\alpha, \quad \forall Z \in \fC_d(\cE), \, W \in \fC_d(\cF), \, T \in \cB(\cE, \cF).
\end{equation*}
Write
\[
    \|X\|_{\mathrm{col}}
    :=
    \Big\|\textstyle\sum_{j=1}^dX_j^*X_j\Big\|^{1/2}.
\]
For $X\in\fC_d(\cE)$ and $m\geq0$, induction gives
\[
    \sum_{|w|=m}(X^w)^*X^w
    \leq
    \|X\|_{\mathrm{col}}^{2m}I_\cE.
\]
Indeed, writing $w=jv$,
\[
    \sum_{|w|=m+1}(X^w)^*X^w
    =
    \sum_{|v|=m}
    (X^v)^*
    \left(\sum_{j=1}^dX_j^*X_j\right)
    X^v
    \leq
    \|X\|_{\mathrm{col}}^{2(m+1)}I_\cE.
\]
Consequently, for $F=\sum_wF_wZ^w\in\bH_d^2$,
\[
    \begin{aligned}
        \|F(X)\|
        &\leq
        \sum_{m\geq0}
        \left(\sum_{|w|=m}|F_w|^2\right)^{1/2}
        \|X\|_{\mathrm{col}}^m \leq
        \frac{\|F\|_2}
             {\sqrt{1-\|X\|_{\mathrm{col}}^2}}.
    \end{aligned}
\]
Applying the same estimate to coefficient tails shows
that the power series converges in operator norm.
Thus point evaluations
\[
    \Xi_X:\bH_d^2\longrightarrow\cB(\cE),
    \quad F\longmapsto F(X),
\]
are bounded at every finite and separable
infinite-dimensional level. The kernel maps
\begin{equation*}
    k_{\Lambda,y,u}
    =
    \sum_{\alpha\in\bF_d^+}
    \overline{u^*\Lambda^\alpha y}\,Z^\alpha, \quad \Lambda \in \fC_d(\cE), \, u, y \in \cE,
\end{equation*}
satisfy the reproducing identity $\ip{F,k_{\Lambda,y,u}}_2
    =
    u^*F(\Lambda)y$, for all $F \in \bH^2_d$. $\bH_d^\infty=H^\infty(\fC_d)$ identifies
isometrically with the right multipliers of $\bH_d^2$:
\begin{equation*}
    \bH_d^\infty
    =
    \left\{
        G :
        M_G^R:F\mapsto FG
        \text{ is bounded on }\bH_d^2
    \right\}.
\end{equation*}
The transformation $F\mapsto[X\mapsto F(X^*)^*]$ passes from the
column-ball convention to the row-ball convention and exchanges
right and left multiplication; see
\cite[\S~2]{Jury-Martin-Shamovic-Blaschke}.
We henceforth write $M_G$ for right multiplication by $G$, and $L_j:F\mapsto Z_jF$, $1\le j\le d$, for the left shifts. To describe the factorization, we need the zero pairs of a function and the Hardy-space functions that vanish on them. For $F\in\bH_d^2$, define
\begin{equation}\label{eq:NC.zero.pairs}
    \cP_F
    :=
    \left\{
        (\Lambda,y) :
        \Lambda\in\fC_d(\cE),\
        0\ne y\in\ker F(\Lambda)
    \right\},
\end{equation}
where $\cE$ ranges over all finite and separable infinite-dimensional
levels. For any collection $\cP$ of such pairs, put
\begin{equation}\label{eq:NC.zero.ideal}
    \cI(\cP)
    :=
    \left\{
        G\in\bH_d^2 :
        G(\Lambda)y=0
        \text{ for every }(\Lambda,y)\in\cP
    \right\}.
\end{equation}
The reproducing identity gives
\begin{equation}\label{eqn:ideal.at.zero.variety.and.kernel}
    \cI(\cP_F)^\perp
    =
    \overline{\spn}^{\bH_d^2}
    \left\{
        k_{\Lambda,y,u} :
        (\Lambda,y)\in\cP_F,\ u\in\cE
    \right\},
\end{equation}
with the span taken over all levels.

The following are the right-multiplier versions of
\cite[Definitions~3.5--3.6]{Jury-Martin-Shamovic-Blaschke}.

\begin{definition}\label{def:outer.singular.Blaschke}
    Let $F\in\bH_d^\infty$.
    \begin{enumerate}
        \item $F$ is \emph{outer} if $M_F$ has dense range,
        equivalently, if $\ker M_F^*=\{0\}$.

        \item $F$ is \emph{inner} if $M_F$ is isometric.

        \item $F$ is \emph{singular inner} if it is inner and
        boundedly invertible at each $\Lambda \in \fC_d$.

        \item $F$ is \emph{NC Blaschke} if it is inner and
        $\bH_d^2F=\cI(\cP_F)$.
    \end{enumerate}
\end{definition}

The following useful fact also follows from \cite[Theorem~4.2]{Jury-Martin-Shamovic-Blaschke}. We include a short proof covering both finite and infinite levels.

\begin{lemma}\label{lem:outer.implies.bounded.inv}
    If $F$ is outer, then $F(\Lambda)$ is boundedly invertible
    at every $\Lambda\in\fC_d$.
\end{lemma}

\begin{proof}
    Using outerness of $F$, choose polynomials $P_n$ with $P_nF\to1$ in $\bH_d^2$.
    Bounded evaluation at $\Lambda\in\fC_d(\cE)$ gives
    $\|I-P_n(\Lambda)F(\Lambda)\|\to0$. Thus, for sufficiently
    large $n$,
    $\|P_n(\Lambda)\|\,\|F(\Lambda)y\|\ge\|y\|/2$,
    so $F(\Lambda)$ is bounded below. The same holds at every
    $t\Lambda$, $0\le t\le1$, and hence the range projections
    \begin{equation*}
        \Pi_t
        =
        F(t\Lambda)
        [F(t\Lambda)^*F(t\Lambda)]^{-1}
        F(t\Lambda)^*
    \end{equation*}
    depend continuously on $t$ in norm. Evaluation at zero gives
    $F(0)\ne0$, so $\Pi_0=I_\cE$. Since
    $\|\Pi_t-I_\cE\|\in\{0,1\}$, continuity forces
    $\Pi_t=I_\cE$ for every $t$. Thus $F(\Lambda)$ is also
    surjective, and therefore boundedly invertible.
\end{proof}

\subsection{Outer--inner factorization}

Fix a Schur function $F \in \bH_d^\infty$ and a unitary realization $U = \bsmallmat{A & B \\ C & D} : \bC \oplus \cH^d \to \bC \oplus \cH$. For each $w \in \bF_d^+$, write $F_w$ for the coefficient of $Z^w$ in the power-series expansion of $F$, and $D^w=D_{w_1}\cdots D_{w_k}$, with $D^\emptyset=I$, and note that the realization formula gives
\begin{equation*}
    F_\emptyset = A \qand F_{jw} = B_j D^w C, \quad \forall 1 \leq j \leq d, \, w \in \bF_d^+.
\end{equation*}
Define for each $n \in \bN$ the positive operators
\begin{equation}\label{eq:state.pure.space}
    E_{n,U} := \sum_{|w| = n} D^w (D^w)^*, \quad E_{\infty, U} = \sotlim_{n \to \infty} E_{n, U}, \quad \cM_U = \ker E_{\infty, U}.
\end{equation}
The $\sotlim$ exists because $DD^* \leq I$, which makes $E_{n, U}$ decreasing. Observe that
\begin{equation}\label{eq:maximal.pure.subspace}
    \cM_U = \left\{ v \in \cH \ : \ \lim_{n \to \infty}\sum_{|w| = n} \|(D^w)^* v \|^2 = 0 \right\},
\end{equation}
hence $\cM_U$ is the maximal ${D_j}^*$-invariant subspace on which $D$ is \emph{pure} (see Popescu's pure decomposition theorem \cite[Theorem 4.1]{Pop06_Char} for more details).

The basic relationship between the state space $\cH$ and $\bH_d^2$ is the following correspondence. It also characterizes when $F$ is an outer function based on $U$.

\begin{lemma}\label{lem:Hardy.state-space.correspondence}
    The conjugate-linear map $\Gamma_U : P \mapsto \sum_w \overline{P_w} D^w C$ defined on NC polynomials $P$ extends continuously to a contraction $\Ga_U : \bH_d^2 \to \cH$ such that
    \begin{equation}\label{eqn:Gamma_U.prop}
        {\Ga_U}^* \Ga_U = I - M_F {M_F}^*, \quad \Ga_U {\Ga_U}^* = I - E_{\infty, U}.
    \end{equation}
    Moreover, its restriction $\Ga_U : \ker {M_F}^* \to \cM_U$ is an anti-unitary, and thus $F$ is outer if and only if $\cM_U = \{0\}$.
\end{lemma}

\begin{proof}
    For any polynomial $P = \sum_{|w| < N} P_w Z^w$ and $\alpha \in \bF_d^+$, define
    \begin{equation*}
        v_\alpha = \sum_{|w| < N} \overline{P_{\alpha w}} D^w C \qand G_\alpha = \sum_{|w| < N} F_w \overline{P_{\alpha w}}.
    \end{equation*}
    A direct computation then shows that
    \begin{equation*}
        \bmat{G_\alpha \\ v_\alpha} = U \bmat{\overline{P_\alpha} \\ (v_{\alpha1}, \dots, v_{\alpha d})^t}.
    \end{equation*}
    Unitarity of $U$ gives
    \begin{equation*}
        |G_\alpha|^2 + \|v_\alpha\|^2 - \sum_{j = 1}^d \|v_{\alpha j}\|^2 = |P_\alpha|^2, \quad \forall \alpha \in \bF_d^+.
    \end{equation*}
    Summing the above equation over all $\alpha \in \bF_d^+$, we have
    \begin{equation*}
        \sum_\alpha |G_\alpha|^2 + \|v_\emptyset\|_\cH^2 = \|P\|_2^2.
    \end{equation*}
    Since
    \begin{equation*}
        [{M_F}^* P](Z) = \sum_{\alpha \in \bF_d^+} \sum_{w \in \bF_d^+} \overline{F_w} P_{\alpha w} Z^\alpha = \sum_{\alpha \in \bF_d^+} \overline{G_\alpha} Z^\alpha
    \end{equation*}
    and $v_\emptyset = \Ga_U P$, we obtain
    \begin{equation*}
        \|{M_F}^* P\|_2^2 + \|\Ga_U P\|_\cH^2 = \|P\|_2^2.
    \end{equation*}
    Thus, the first part of \eqref{eqn:Gamma_U.prop} holds. The second part follows from $C C^* = I - D D^*$, together with the orthonormal-basis expansion $\Ga_U\Ga_U^*=\sum_w D^wCC^*(D^w)^*$ (in the strong operator topology), and the telescoping identity
    \begin{equation*}
        \sum_{|w| < n} D^w (C C^*) (D^w)^* = I - E_{n, U}.
    \end{equation*}
It follows at once from \eqref{eqn:Gamma_U.prop} that $\Gamma_U$ is anti-unitary from $\ker {M_F}^*$ onto $\cM_U$. The final assertion holds automatically from this because $F$ is outer if and only if $\ker {M_F}^* = \{0\}$, by definition, which holds if and only if $\cM_U = \{0\}$.
\end{proof}

The following is an immediate consequence of the above lemma and \eqref{eqn:ideal.at.zero.variety.and.kernel}.

\begin{corollary}\label{cor:Gamma_U.action.on.kernel}
    If $(\Lambda, y) \in \cP_F$, $\Lambda\in\fC_d(\cE)$ then $k_{\Lambda, y, u} \in \ker {M_F}^*$ for all $u \in \cE$ and
    \begin{equation*}
        \Ga_U k_{\Lambda, y, u} = (u^* \otimes I)[I - \textstyle\sum_j \Lambda_j \otimes D_j]^{-1}(y \otimes C) \in \cM_U.
    \end{equation*}
    Consequently, $\Ga_U(\cI(\cP_F)^\perp) \subseteq \cM_U$.
\end{corollary}

Recall from the earlier discussion in this section that the infinite-level inclusion in $\fC_d$ does not interfere with the proof of \Cref{thm:NC.factorization}, and so we can apply it freely. Doing so as follows leads us to the outer--inner factorization for Schur functions on $\fC_d$. Compare \cite[\S2 and Theorem~5.10]{Jury-Martin-Shamovic-Blaschke}. The proof below uses \Cref{thm:NC.factorization}.

\begin{theorem}\label{thm:outer-inner.factorization}
    For $F \in \cS\cA(\fC_d)$ with $F(0) \neq 0$ and $U$ as above, the pair $(\cM_U, \cM_U^d)$ is admissible and the resulting factorization $F = \fO \fI$ satisfies
    \begin{equation*}
        \fI(0) > 0, \quad \fI \text{ is inner}, \quad \fO \text{ is outer}, \qand \bH_d^2\fI = \overline{\bH_d^2 F}.
    \end{equation*}
    The resulting $\fO$ and $\fI$ depend only on $F$ and not the starting realization $U$.
\end{theorem}

\begin{proof}
    By \Cref{lem:D*.invertible}, we know that $D^*$ is invertible with inverse $D^{-*} = D - \tfrac{1}{A} CB$. Thus, let $\iota_j : \cH \hookrightarrow \cH^d$ be the coordinate embedding for $1 \leq j \leq d$, and let $T_j = D^{-*} \iota_j$. Consequently, we have ${D_k}^* T_j = \delta_{jk} I$ for all $1 \leq j,k \leq d$.

    Define $\tau_n(v) = \sum_{|w| = n} \|(D^w)^* v \|^2$ for each $v \in \cH$ and $n \in \bN \cup \{0\}$ and note
    \begin{equation*}
        \tau_n(T_j v) = \tau_{n - 1}(v), \quad \forall v \in \cH, \, 1 \leq j \leq d, \, n \geq 1.
    \end{equation*}
    Therefore, we have $T_j \cM_U \subseteq \cM_U$ for all $j$. By definition, we know that ${D_j}^* \cM_U \subseteq \cM_U$ for all $j$, and hence $D^* \cM_U \subseteq \cM_U^d$. For the reverse inclusion, note that
    \begin{equation*}
        D^* \Big( \textstyle\sum_j T_j v_j \Big) = (v_1, \dots, v_d), \quad \forall v_j \in \cM_U.
    \end{equation*}
    Thus, $D^* \cM_U = \cM_U^d$ and $(\cM_U, \cM_U^d)$ is admissible.

    Applying \Cref{thm:NC.factorization} now yields $\fO, \fI \in \bH_d^\infty$ such that $F = \fO \fI$. We also obtain the colligations $U_\fO$ and $U_\fI$ for each factor. Note that $C_\fI = P_{\cM_U} C$ and ${D_{\fI}}^*_j = {D_j}^* \vert_{\cM_U}$, and therefore $\Ga_{U_\fI} = P_{\cM_U} \Ga_U$. Consequently, \Cref{lem:Hardy.state-space.correspondence} gives
    \begin{equation*}
        M_\fI {M_\fI}^* = I - {\Ga_U}^* P_{\cM_U} \Ga_U = I - {\Ga_U}^* \Ga_U P_{\ker {M_F}^*} = I - P_{\ker {M_F}^*} = P_{\overline{\ran M_F}},
    \end{equation*}
    which means that $M_\fI$ is a partial isometry. It is evident that $M_\fI$ is injective since $\fI(0) > 0$. Thus, $M_\fI$ is an isometry onto $\overline{\ran M_F}$ and $\fI$ is inner.

    To prove that $\fO$ is outer, note that $M_F=M_\fI M_\fO$, since these are right multipliers. As $M_\fI$ is an isometry onto $\overline{\ran M_F}$, we have
    \begin{equation*}
        M_\fI\bigl(\overline{\ran M_\fO}\bigr)
        =\overline{\ran M_F}=M_\fI(\bH_d^2).
    \end{equation*}
    Injectivity of $M_\fI$ therefore gives $\overline{\ran M_\fO}=\bH_d^2$, so $\fO$ is outer.

    To prove the uniqueness of these factors, note that ${M_\fI}^* 1 = \fI(0)$ and thus
    \[
    P_{\cR_F} 1 = M_\fI {M_\fI}^*1 = \fI(0) \fI. \quad (\cR_F := \overline{\ran M_F})
    \]
    Since $\fI$ is inner, $\|\fI\|_2 = 1$, and hence
    \begin{equation}\label{eq:inner.projection.formula}
    \fI(0)=\|P_{\cR_F}1\|_2, \quad \fI=\frac{P_{\cR_F}1}{\|P_{\cR_F}1\|_2}.
    \end{equation}
    The right-hand side depends only on $F$, proving that the normalized inner factor is independent of the realization. Since $\fI(0)\ne0$, $\fO$ is also uniquely determined.
\end{proof}

\subsection{Outer--singular--Blaschke factorization}

To complete the outer--singular--Blaschke factorization, all we need to do is apply our global factorization result to $\fI$ along an appropriate extension of the column-Jordan space $\cJ_\cZ$ as in \Cref{def:local.NC.Q-Jordan.and.admissible.space}, but taking into account the infinite level as well. To this end, let $F\in\cS\cA(\fC_d)$ satisfy $F(0)\ne0$ and define
\begin{equation}\label{eq:column.Jordan.space}
    \fJ^\infty_\cZ := \spn \left\{ (u^* \otimes I_\cH) \vec v^{(\Lambda, y)}_0 \ : \ (\Lambda, y) \in \cP_F, \, u \in \cE \right\}, \quad \cJ_\cZ^\infty := \overline{\spn} (\fA \fJ_\cZ^\infty),
\end{equation}
Here $\vec v_0^{(\Lambda,y)}=V(\Lambda)y$ also at the infinite level, with $V(\Lambda)=[I-\sum_j\Lambda_j\otimes D_j]^{-1}(I_\cE\otimes C)$. For $\fC_d$, $\fA$ is the operator algebra generated by $I, {D_j}^*$ and $T_j := D^{-*} \iota_j$. The following fact is worth noting independently, but it is also needed for the full factorization result.

\begin{proposition}\label{prop:local.column.Jordan.is.global}
    For $F\in\cS\cA(\fC_d)$ with $F(0)\ne0$, we have $\cJ^\infty_\cZ = \overline{\fJ_\cZ^\infty}$. Consequently, $D^* \cJ^\infty_\cZ = (\cJ^\infty_\cZ)^d$ and hence $\big(\cJ^\infty_\cZ, (\cJ^\infty_\cZ)^d \big)$ is an admissible factorization pair. Moreover,
    \begin{equation*}
        \cJ^\infty_\cZ = \Ga_U(\cI(\cP_F)^\perp) \subseteq \cM_U
    \end{equation*}
    and so $\big(\cJ^\infty_\cZ, (\cJ^\infty_\cZ)^d \big)$ is a nested admissible pair inside $(\cM_U, {\cM_U}^d)$.
\end{proposition}

\begin{proof}
    Let $V(X) := [I - \sum_j X_j \otimes D_j]^{-1} (I_\cE \otimes C)$ for any $X \in \fC_d(\cE)$ as before. Unitarity of $U$ gives, for any $(\Lambda, y) \in \cP_F$,
    \begin{equation*}
        (I \otimes {D_j}^*)V(\Lambda)y = (\Lambda_j \otimes I) V(\Lambda) y \qand (I \otimes C^*) V(\Lambda)y = y;
    \end{equation*}
    see \eqref{eqn:NC.hom.order.proof.2} and \eqref{eqn:NC.hom.order.proof.3} above for a direct calculation. Also recall that $\vec v^{(\Lambda,y)}_0 = V(\Lambda)y$, by definition. Thus, the first equality yields $D^* \fJ^\infty_\cZ \subseteq (\fJ^\infty_\cZ)^d$. For invariance under $T_j$, take $v = (u^* \otimes I) V(\Lambda)y$ and set
    \begin{equation*}
        \widetilde \Lambda_i = \bmat{0 & \epsilon \delta_{ij} u^* \\ 0 & \Lambda_i} \qand \widetilde y = \bmat{- \epsilon A^{-1} B_j v \\ y},
    \end{equation*}
    where $\epsilon$ is small enough so that $\widetilde \Lambda \in \fC_d(\bC \oplus \cE)$. Plugging this directly into the realization formula for $F$ gives $F(\widetilde \Lambda)\widetilde y = 0$, whereas the first entry of $V(\widetilde \Lambda) \widetilde y$ is $\epsilon (D_j - A^{-1} CB_j)v = \epsilon T_j v$. Thus, we get
    \begin{equation*}
        T_j (u^* \otimes I) V(\Lambda)y = \epsilon^{-1}(e_1^* \otimes I) V(\widetilde \Lambda) \widetilde y \in \fJ^\infty_\cZ.
    \end{equation*}
    As $v$ above was chosen arbitrarily, this yields the $T_j$-invariance as required above, and thus
    \begin{equation*}
        \cJ^\infty_\cZ = \overline{\fJ^\infty_\cZ} \qand D^* \cJ^\infty_\cZ = \big(\cJ^\infty_\cZ\big)^d.
    \end{equation*}
By \Cref{cor:Gamma_U.action.on.kernel}, $k_{\Lambda,y,u} \in \ker M_F^*$ whenever $(\Lambda, y) \in \cP_F$, and their images under $\Ga_U$ span $\fJ^\infty_\cZ$. Thus \eqref{eqn:ideal.at.zero.variety.and.kernel} and  \Cref{lem:Hardy.state-space.correspondence} give $\cJ^\infty_\cZ=\Ga_U(\cI(\cP_F)^\perp)\subseteq\cM_U$.     This completes the proof.
\end{proof}

The following proposition is the final ingredient that allows us to use the global factorization result for $\fC_d$ even if it includes the separable infinite-dimensional level.

\begin{proposition}\label{prop:global.factorization.in.column.ball}
    If $F,G,H\in\bH_d^\infty$ satisfy $F=GH$, $F(0) \neq 0$ and $\cP_F = \cP_H$, then $G$ is boundedly invertible on $\fC_d$.
\end{proposition}

\begin{proof}
    Let $\cE = (\bH_d^2)^*$ and define the map $\fR_j \in \cB (\cE)$ via
    \begin{equation*}
        [\fR_j \Xi] (\varphi) = \Xi(M_{Z_j} \varphi) = \Xi(\varphi Z_j), \quad \forall \varphi \in \bH_d^2.
    \end{equation*}
    Since ${M_{Z_i}}^* M_{Z_j} = \delta_{ij} I$, it is easy to check that $r\fR := (r\fR_1, \dots, r\fR_d) \in \fC_d(\cE)$ for each $0 \leq r < 1$. Writing $\psi_r(Z) = \psi(rZ)$ for all $0\leq r<1$ and $\psi \in \bH_d^2$, the previous evaluation bound makes $\psi_r$ a bounded multiplier. Thus ordinary evaluation gives
    \begin{equation*}
        [\psi(r \fR) \Xi](\varphi) = \Xi(\varphi \psi_r) \qand \ker \psi(r\fR)=\big(\overline{\bH_d^2\psi_r}\big)^\circ,
    \end{equation*}
    where the superscript symbol ``$\circ$'' denotes the annihilator in $\cE$. The equality $\cP_F=\cP_H$ consequently yields $\overline{\bH_d^2 F_r}=\overline{\bH_d^2 H_r}$. Applying the outer--inner factorization from \Cref{thm:outer-inner.factorization} to $F_r$ and $H_r$ (after scaling to the Schur class if necessary, and absorbing the scalars into the outer factors) gives
    \begin{equation*}
        \fO_{F_r} \fI_{F_r} = F_r = G_r H_r = G_r \fO_{H_r} \fI_{H_r}.
    \end{equation*}
    Since $\cP_F = \cP_H$, the multiplier ranges $\bH_d^2\fI_{F_r}$ and $\bH_d^2\fI_{H_r}$ agree and, therefore, the normalizations $\fI_{F_r}(0) > 0$, $\fI_{H_r}(0) > 0$ show that they are the same inner function. Canceling the common inner factor near zero, then using the identity theorem on each radial line, gives $G_r\fO_{H_r}=\fO_{F_r}$. Both outer factors are boundedly invertible at each point by \Cref{lem:outer.implies.bounded.inv}, hence so is $G_r$. Since any $\Lambda$ belongs to $r \fC_d$ for some $0<r<1$, and since all separable infinite-dimensional Hilbert spaces are unitarily equivalent (and contain a copy of any finite-dimensional space), it then follows that $G$ itself is boundedly invertible on $\fC_d$, as required.
\end{proof}

\begin{theorem}\label{thm:outer-singular-blaschke.factor}
    Let $F \in \cS\cA(\fC_d)$ have $F(0)\ne0$ and unitary realization $U$. The nested admissible pairs corresponding to $\cJ^\infty_\cZ \subseteq \cM_U$ give the factorization
    \begin{equation*}
        F = \fO \fI = \fO \fS \fB,
    \end{equation*}
    with outer $\fO$, inner $\fI = \fS \fB$, singular inner $\fS$ and NC Blaschke $\fB$. Moreover,
    \begin{equation*}
        \fB(0) > 0, \quad \fS(0) > 0, \quad \bH_d^2\fI = \overline{\bH_d^2 F}, \qand \bH_d^2\fB = \cI(\cP_F).
    \end{equation*}
    These normalized factors depend only on $F$ and not on the starting realization $U$.
\end{theorem}

\begin{proof}
    Obtaining the factorizations $F = \fO \fI$ and $\fI = \fS \fB$ is automatic from the nested admissible pairs $\cJ^\infty_\cZ \subseteq \cM_U$ using \Cref{thm:NC.factorization} and \Cref{cor:nested.admissible.pairs}. The properties of $\fO$, $\fI$ are already recorded in \Cref{thm:outer-inner.factorization}, so we need only address the properties of $\fS$, $\fB$.

    As $\fI(0) > 0$, it follows immediately from the construction for $\fI = \fS \fB$ that $\fS(0) > 0$ and $\fB(0) > 0$. $\fB$ is associated with the decomposition block $\cJ^\infty_\cZ$. As in the proof of \Cref{thm:outer-inner.factorization}, $\Gamma_{U_\fB}=P_{\cJ^\infty_\cZ}\Gamma_U$ for the compressed colligation. Hence \Cref{lem:Hardy.state-space.correspondence} and \Cref{prop:local.column.Jordan.is.global} give
    \begin{equation*}
        I - M_\fB {M_\fB}^* = {\Ga_U}^* P_{\cJ^\infty_\cZ} \Ga_U = P_{\cI(\cP_F)^\perp}.
    \end{equation*}
    As in the proof of \Cref{thm:outer-inner.factorization}, the above identity and $\fB(0)>0$ show that $M_\fB$ is an isometry onto $\cI(\cP_F)$. As $\fB\in\cI(\cP_F)$, it follows that $\cP_F\subseteq\cP_\fB$. The fact that $F=\fO\fS\fB$ then shows the reverse inclusion, and so $\cP_F=\cP_\fB$. We have therefore shown that $\bH_d^2\fB=\cI(\cP_\fB)$, which means $\fB$ is NC Blaschke.
    
    For any polynomial $P$, innerness of $\fI$ and $\fB$ gives
    \begin{equation*}
        \|P \fS\|_2 = \|P \fS \fB\|_2 = \|P \fI\|_2 = \|P\|_2.
    \end{equation*}
    This shows that $\fS$ is also inner. That $\fS$ is boundedly invertible now follows from \Cref{prop:global.factorization.in.column.ball}, and so $\fS$ is singular inner, as desired.

    The uniqueness of these factors under the normalizations $\fI(0) > 0$, $\fS(0) > 0$ and $\fB(0) > 0$ is then immediate since both $\fI$ and $\fB$ are determined by the projection of $1$ on their respective ranges, exactly as in the proof of \Cref{thm:outer-inner.factorization}. Both these factors then automatically identify $\fO$ and $\fS$.
\end{proof}

\begin{corollary}\label{cor:characterization.outer.singular.Blaschke}
    Let $F$ and $U$ be as in \Cref{thm:outer-singular-blaschke.factor}.
    Then the following conditions characterize $F$ in terms of $D$.
    \begin{enumerate}
        \item $F$ is outer if and only if $\cM_U=\{0\}$.

        \item $F$ is inner if and only if $\cM_U$ reduces each $D_j$
        and $D|_{(\cM_U^\perp)^d}$ is unitary.

        \item $F$ is singular inner if and only if the condition
        in \textup{(2)} holds and $\cJ_{\cZ}^\infty=\{0\}$.

        \item $F$ is NC Blaschke if and only if the condition
        in \textup{(2)} holds and $\cJ_{\cZ}^\infty=\cM_U$.
    \end{enumerate}
\end{corollary}

\begin{proof}
    Part \textup{(1)} follows from
    \Cref{lem:Hardy.state-space.correspondence}. For \textup{(2)},
    \eqref{eqn:Gamma_U.prop} shows that $M_FM_F^*$ is an orthogonal
    projection if and only if $E_{\infty,U}$ is an orthogonal
    projection. Since $M_F$ is injective, this is equivalent to
    $F$ being inner.

    If $E_{\infty,U}$ is a projection, then
    $E_{\infty,U}=P_{\cM_U^\perp}$. Next,
    $E_{\infty,U}=\sum_j D_jE_{\infty,U}D_j^*$ gives
    \[
        \|h\|^2
        =\sum_j\|P_{\cM_U^\perp}D_j^*h\|^2
        \leq \sum_j\|D_j^*h\|^2
        \leq \|h\|^2,\quad h\in\cM_U^\perp.
    \]
    Hence $D^*$ maps $\cM_U^\perp$ isometrically into
    $(\cM_U^\perp)^d$. Since $D^*$ is invertible and
    $D^*\cM_U=\cM_U^d$ by \Cref{thm:outer-inner.factorization},
    this restriction is onto. Together with $D^*\cM_U=\cM_U^d$, this gives the reducing decomposition for every $D_j$. Conversely, the decomposition in
    \textup{(2)} gives $E_{\infty,U}=P_{\cM_U^\perp}$ by purity
    on $\cM_U$ and unitarity on $\cM_U^\perp$.

    For \textup{(3)}, the zero-pair correspondence gives
    $\cJ_{\cZ}^\infty=\{0\}$ if and only if $\cP_F=\varnothing$.
    By \Cref{prop:global.factorization.in.column.ball} with
    $H\equiv1$, this is equivalent to bounded invertibility of
    $F(\Lambda)$ at every $\Lambda\in\fC_d$.

    Finally, if $F$ is inner, the anti-unitary $\Ga_U$ maps
    $(\bH_d^2F)^\perp$ onto $\cM_U$ and $\cI(\cP_F)^\perp$
    onto $\cJ_{\cZ}^\infty$ by
    \Cref{lem:Hardy.state-space.correspondence} and \Cref{prop:local.column.Jordan.is.global}.
    Thus $\cJ_{\cZ}^\infty=\cM_U$ if and only if
    $\bH_d^2F=\cI(\cP_F)$, proving \textup{(4)}.
\end{proof}

\section{NC Blaschke condition}

Let $\cP$ be a collection of pairs $(\Lambda,y)$ with $\Lambda\in\fC_d(\cE)$ and $0\ne y\in\cE$. We allow both finite and separable infinite-dimensional $\cE$. For an ordered list $E=((\Lambda_i,y_i))_{i=1}^N$ from $\cP$, put $\Lambda_E=\oplus_i\Lambda_i$, $y_E=[y_1\cdots y_N]^t$, and let
\begin{equation}\label{eq:NC.Blaschke.Stein}
    G_{ij}=\sum_{w\in\bF_d^+}(\Lambda_i^w y_i)(\Lambda_j^w y_j)^*,
    \quad G_E=[G_{ij}]_{i,j=1}^N.
\end{equation}
By the column-ball estimate in Section~6.1, the series for $G_E$ converges in trace norm and satisfies $G_E=y_Ey_E^*+\sum_j\Lambda_{E,j}G_E\Lambda_{E,j}^*$. This solution is unique in the trace class, since $T\mapsto\sum_j\Lambda_{E,j}T\Lambda_{E,j}^*$ has trace-norm operator norm at most $\|\sum_j\Lambda_{E,j}^*\Lambda_{E,j}\|<1$. Clearly, $G_E\succeq y_Ey_E^*$ and so we can define
\[
    a(E)=\max\{t\in[0,1]:(1-t^2)G_E\succeq y_Ey_E^*\},
    \quad a(\varnothing)=1.
\]
If $E_1$ is a sublist of $E_2$, then, after a simultaneous permutation, $G_{E_2}$ has the block form $G_{E_2}=\bsmallmat{G_{E_1}&*\\ *&G_{E_2\setminus E_1}}$. Thus $a(E)$ decreases as the list grows.

\begin{definition}\label{def:NC.Blaschke.cost.saturation}
    If $E_j$ is the list of the first $j$ pairs from $E$, with $E_0=\varnothing$, define
    \begin{equation}\label{eq:NC.Blaschke.cost}
        \cC(E)=\sum_{j=1}^N\left(1-\frac{a(E_j)}{a(E_{j-1})}\right),\quad
        \cC(\cP)=\sup_{E\in\fF^o(\cP)}\cC(E),\quad
        a(\cP)=\inf_{E\in\fF^o(\cP)}a(E).
    \end{equation}
    Here $\fF^o(\cP)$ consists of all finite ordered lists from $\cP$, and we set $\cC(E)=+\infty$ if some $a(E_j)=0$. The quantity $\cC(\cP)$ is called the \emph{Blaschke cost of $\cP$}.

    If $r=a(\cP)>0$, let $\widehat{\cP}$ consist of all such pairs $\zeta=(\Lambda,y)$ satisfying
    \begin{equation}\label{eq:NC.Blaschke.saturation}
        (1-r^2)G_{(E,\zeta)}\succeq y_{(E,\zeta)}y_{(E,\zeta)}^*,
        \quad E\in\fF^o(\cP),
    \end{equation}
    where $(E,\zeta)$ is obtained by appending $\zeta$ to $E$. We say that $\cP$ is \emph{saturated} if $\widehat{\cP}=\cP$.
\end{definition}
Permutation and repetition preserve $a(E)$, and therefore $\zeta\in\widehat{\cP}$ if and only if $a(\cP\cup\{\zeta\})=a(\cP)$ whenever $a(\cP)>0$. We also have $\cC(\cP)<\infty$ if and only if $a(\cP)>0$. Indeed, $\cC(E)\le-\log a(E)\le-\log a(\cP)$ when $a(\cP)>0$. If $a(\cP)=0$, either $a(E)=0$ for some $E\in\fF^o(\cP)$, or we can choose successive finite extensions with $a$ at most half its previous value. Each extension then contributes at least $1/2$ to the cost, since $1-\prod_j s_j\le\sum_j(1-s_j)$.

\begin{remark}\label{rem:R_E.finite.dimensional}
    If $\cR_E=\overline{\spn}\{\Lambda_E^w y_E:w\in\bF_d^+\}$ is finite-dimensional, then $G_E>0$ on $\cR_E$. Here and below, inverses and determinants involving $G_E$ are taken on $\cR_E$. For $v=G_E^{-1/2}y_E$, the test for $a(E)$ becomes $I-vv^*\succeq t^2I$. All but at most one eigenvalue of $I-vv^*$ are $1$, giving
    \begin{equation}\label{eqn:a(E).finite-dimensional}
        a(E)^2=\det(I-vv^*)=\frac{\det(G_E-y_Ey_E^*)}{\det G_E}.
    \end{equation}
\end{remark}
Let us describe the intuition behind these definitions. The condition $\cP=\widehat{\cP}$ means that $\cP$ already contains every zero pair that can be adjoined without lowering the extremal value $a(\cP)$. This includes the usual forced zero relations. More precisely, if $H(\Lambda)y=0$, then an upper-triangular lift $\widetilde\Lambda$ within the domain of $H$, with $\Lambda$ on each diagonal, has a zero pair obtained by placing $y$ in the first block. Conversely, a zero pair at a direct sum has a nonzero component giving a zero pair at one of its summands. Saturation includes these relations, but may also add other zero pairs, as our first example shows. The condition $\cC(\cP)<\infty$ reduces to the classical Blaschke condition in the unit disk. Our second example records this precisely. It also explains how $\cP$ accounts for multiplicity and how $a(E)$ gives the value at the origin of the normalized finite Blaschke product associated with $E$.

\begin{example}\label{eg:disk.Blaschke.condition}
    \begin{enumerate}[wide,itemsep=2mm]
        \item Fix $0<r<1$ and let
        \[
            \cP=\{(\Lambda,y):\Lambda\in\fC_1,\ \sigma(\Lambda)=\{r\},\ 0\ne y\in\ker(\Lambda-rI)\}.
        \]
        For every nonempty $E\in\fF^o(\cP)$, we have $G_{ij}=y_i y_j^*/(1-r^2)$, so $a(E)=r$ and $\cC(\cP)=1-r$. For a candidate $\zeta=(\Lambda,y)$, let us test \eqref{eq:NC.Blaschke.saturation} against $E=((r,1))$. We have
        \[
            G_{(E,\zeta)}
            =\sum_{k=0}^\infty\bmat{r^k\\\Lambda^k y}\bmat{r^k&(\Lambda^k y)^*}
            =\bmat{\frac{1}{1-r^2}&((I-r\Lambda)^{-1}y)^*\\(I-r\Lambda)^{-1}y&G_{\{\zeta\}}}.
        \]
        The $(1,1)$ entry of $(1-r^2)G_{(E,\zeta)}-\bsmallmat{1\\y}\bsmallmat{1&y^*}$ is zero, so positivity forces its off-diagonal entries to vanish. This gives
        \[
            (1-r^2)y=(I-r\Lambda)y\iff\Lambda y=ry.
        \]
        Conversely, if $\Lambda y=ry$, then $(1-r^2)G_{(E,\zeta)}=y_{(E,\zeta)}y_{(E,\zeta)}^*$ for every $E\in\fF^o(\cP)$. Thus $\widehat{\cP}$ consists of all pairs $(\Lambda,y\ne0)$ with $\Lambda y=ry$, and $\left(\bsmallmat{r&0\\0&0},\bsmallmat{1\\0}\right)\in\widehat{\cP}\setminus\cP$.

        \item Let $S\subset\bD\setminus\{0\}$, with multiplicities $m_\lambda\in\bN$ for $\lambda\in S$. Fix $0<\varepsilon_\lambda<1-|\lambda|$ and let
        \[
            \cP=\{(\Lambda_{\lambda,k},e_k):\lambda\in S,\ 1\le k\le m_\lambda\},
        \]
        where
        \[
            \Lambda_{\lambda,k}=\bmat{\lambda&\varepsilon_\lambda&&0\\&\lambda&\ddots&\\&&\ddots&\varepsilon_\lambda\\0&&&\lambda}\in M_k,
            \quad e_k=\bmat{0\\\vdots\\0\\1}\in\bC^k.
        \]
        These blocks satisfy $\|\Lambda_{\lambda,k}\|\le|\lambda|+\varepsilon_\lambda<1$.

        For $E\in\fF^o(\cP)$, let $m_\lambda(E)=\max\{k:(\Lambda_{\lambda,k},e_k)\in E\}$, with $m_\lambda(E)=0$ if no such block occurs. For any polynomial $p\in\bC[z]$, we have $p(\Lambda_E)y_E=0$ exactly when $\prod_{\lambda\in S}(z-\lambda)^{m_\lambda(E)}$ divides $p$. This product is therefore the minimal polynomial of $\Lambda_E|_{\cR_E}$. Since the restriction is cyclic, it is also its characteristic polynomial; see \cite[\S~7.2, second corollary to Theorem~3]{HoffmanKunze}. Using \eqref{eqn:a(E).finite-dimensional} and $G_E-y_Ey_E^*=\Lambda_EG_E\Lambda_E^*$, we obtain
        \begin{equation}\label{eq:intuition.for.a(E)}
            a(E)=\sqrt{\frac{\det(\Lambda_EG_E\Lambda_E^*)}{\det G_E}}
            =|\det(\Lambda_E|_{\cR_E})|
            =\prod_{\lambda\in S}|\lambda|^{m_\lambda(E)}.
        \end{equation}
 Fix a finite subset $F\subseteq S$ and list all pairs $(\Lambda_{\lambda,k},e_k)$ for $\lambda\in F$ in increasing order of size at each $\lambda$. Each new block at $\lambda$ multiplies $a$ by $|\lambda|$, so this list has cost $\sum_{\lambda\in F}m_\lambda(1-|\lambda|)$. For any list supported in $F$, a step increasing the largest block at $\lambda$ from size $k$ to size $\ell$ contributes
        \[
            1-|\lambda|^{\ell-k}\le(\ell-k)(1-|\lambda|).
        \]
        The size starts at zero and never exceeds $m_\lambda$, so the displayed list attains the largest cost among lists supported in $F$. Every finite list is supported on some finite $F\subseteq S$, and hence
        \begin{equation}\label{eq:disk.Blaschke.cost.sup}
            \cC(\cP)=\sup_{\substack{F\subseteq S,\ |F|<\infty}}\sum_{\lambda\in F}m_\lambda(1-|\lambda|).
        \end{equation}
Suppose $\cC(\cP)<\infty$. For $0<t<1$, each $\lambda\in S\cap t\bD$ contributes at least $1-t$ to the sum in \eqref{eq:disk.Blaschke.cost.sup}. Thus $S\cap t\bD$ is finite, and letting $t\uparrow1$ shows that $S$ is countable. Formula \eqref{eq:disk.Blaschke.cost.sup} is therefore precisely the classical Blaschke condition, with the prescribed multiplicities. As the following theorem shows, $\widehat{\cP}$ is the full zero-pair collection of the corresponding normalized Blaschke product.
    \end{enumerate}
\end{example}

\begin{theorem}\label{thm:NC.Blaschke.condition}
    For every zero-pair collection $\cP$ from $\fC_d$ with $\cC(\cP)<\infty$, there is a unique NC Blaschke function $\fB$ such that $\fB(0)=a(\cP)>0$ and $\cP_\fB=\widehat{\cP}$. Moreover, $\cP=\cP_F$ for some $F\in \cS\cA(\fC_d)$ with $F(0)\ne0$ if and only if
    \begin{equation}\label{eq:NC.Blaschke.conditions}
        \cC(\cP)<\infty\qand\widehat{\cP}=\cP.
    \end{equation}
\end{theorem}

\begin{proof}
    For $E\in\fF^o(\cP)$, let $L_Eh=h(\Lambda_E)y_E$. Then
    \[
        L_E^*u=\sum_{w\in\bF_d^+}(\Lambda_E^w y_E)^*u\,Z^w=k_{\Lambda_E,y_E,u},
        \quad G_E=L_EL_E^*.
    \]
    The test for $a(E)$ is therefore $(1-t^2)\|L_E^*u\|_2^2\ge|\langle1,L_E^*u\rangle|^2$. As $E$ varies, these vectors form a dense subspace of $\cI(\cP)^\perp$, so the largest $t$ satisfying all the tests is
    \begin{equation}\label{eq:NC.Blaschke.reconstruction}
        a(\cP)=\|P_{\cI(\cP)}1\|_2.
    \end{equation}
If $\cC(\cP)<\infty$, define $\fB=P_{\cI(\cP)}1/a(\cP)$. Then $\|\fB\|_2=1$ and $\fB(0)=a(\cP)$. For each nonempty word $w$, $Z^w\fB\in\cI(\cP)$ and
    \[
        \langle Z^w\fB,\fB\rangle
        =\frac{1}{a(\cP)}\langle Z^w\fB,1\rangle=0.
    \]
    Removing common prefixes shows that the $Z^w\fB$ are orthonormal, so $\fB$ is an inner right multiplier. By \Cref{thm:outer-singular-blaschke.factor}, we have $\fB=\fS\fB_0$, where $\fS$ is singular inner and $\fB_0$ is NC Blaschke, both normalized to be positive at the origin. The outer factor is $1$ since $\fB$ is inner and $\fB(0)>0$. Since $\cP_{\fB_0}=\cP_\fB\supseteq\cP$, we have $\fB_0\in\cI(\cP)$ and $\|\fB_0\|_2=1$. Thus, by \eqref{eq:NC.Blaschke.reconstruction} and Cauchy--Schwarz,
    \begin{equation*}
        a(\cP)=\fB(0)=\fS(0)\fB_0(0)\le\fB_0(0)
        =\ip{\fB_0,P_{\cI(\cP)}1}_2\le a(\cP).
    \end{equation*}
    Equality forces $\fS(0)=1$, so $\fS\equiv1$ and $\fB=\fB_0$ is NC Blaschke.

    Adjoining $\zeta=(\Lambda,y)$ replaces $\cI(\cP)$ by $\cI_\zeta = \cI(\cP\cup\{\zeta\})$, and $\|P_{\cI(\cP)} 1\| = \|P_{\cI_{\zeta}} 1\|$ exactly when $P_{\cI(\cP)}1 \in \cI_{\zeta}$. Thus
    \[
        \zeta\in\widehat{\cP}
        \iff\fB\in\cI_\zeta
        \iff\fB(\Lambda)y=0,
    \]
    proving $\widehat{\cP}=\cP_\fB$. Any other candidate is a unit vector in $\cI(\cP)$ taking value $a(\cP)$ at zero; equality in Cauchy--Schwarz forces it to be $\fB$.

    Conversely, suppose $\cP=\cP_F$ for some
    $F\in\cS\cA(\fC_d)$ with $F(0)\ne0$.
    From \Cref{thm:outer-singular-blaschke.factor}, we know that its normalized NC Blaschke factor $\fB$ satisfies $\cP=\cP_\fB$ and $\cI(\cP)=\bH_d^2\fB$. Therefore
    \[
        P_{\cI(\cP)}1=\fB(0)\fB,\quad a(\cP)=\fB(0)>0.
    \]
Thus $\cC(\cP) < \infty$ and the normalized reconstruction
returns $\fB$. The earlier projection argument gives
$\widehat{\cP}=\cP_\fB=\cP$.
\end{proof}

\subsection{A family of nonrational NC Blaschke atoms} We end this section with a striking construction: a family of NC Blaschke functions on $\fC_2$ which demonstrates the existence of nonrational NC Blaschke atoms, built directly out of the geometry of zero-pairs. Here, an \emph{atom} is an inner function that cannot be factored into two non-trivial inner functions. Contrast this with the ordinary disk case, where every normalized Blaschke atom $b$ with $b(0) > 0$ is simply a M\"obius map.

\begin{proposition}\label{prop:Blaschke.atom.family}\label{ex:cycle.atom}
    Let $(\alpha_n)_{n\in\bN}\subset [0,\infty)$ be such that $0\neq\alpha=\sum_n\alpha_n<\infty$, and consider the words $w_n=12^n1\in\bF_2^+$. Then
    \begin{equation}\label{eq:Blaschke.atom.family}
        \fB(Z)=\frac{1}{\sqrt{1+\alpha}}
        \Big[I-\sum_{n\in\bN}\alpha_n Z^{w_n}
        (\sqrt{1+\alpha_n}I-Z^{w_n})^{-1}\Big]
    \end{equation}
    is an NC Blaschke atom on $\fC_2$, and it is rational if and only if $(\alpha_n)$ has finite support.
\end{proposition}

\begin{proof}
    For each $n$ with $\alpha_n>0$, use the standard matrix units in $M_{n+2}$ to define
    \[
        X_1^{(n)}=E_{2,1}+E_{1,n+2},
        \quad
        X_2^{(n)}=\sum_{j=2}^{n+1}E_{j+1,j}.
    \]
    These matrices describe the cycle
    \[
        e_1 \xrightarrow{X_1^{(n)}} e_2 \xrightarrow{X_2^{(n)}}e_3 \dots e_{n+1} \xrightarrow{X_2^{(n)}} e_{n+2} \xrightarrow{X_1^{(n)}}e_1.
    \]
    In particular, $\|X^{(n)}\|_{\col} = 1$. The nonempty words returning $e_1$ to itself in the above cycle are exactly $w_n^k$, $k\geq1$. Moreover, matrix-unit multiplication gives
    \begin{equation}\label{eq:cycle.delta.relation}
        (X^{(n)})^{w_m^k}=\delta_{mn} E_{11}, \quad \forall m,k \in \bN.
    \end{equation}
Let us now consider the collection of pairs
    \begin{equation*}
        \cP := \bigg\{ \bigg( \underbrace{\frac{X^{(n)}}{(1 + \alpha_n)^{1/(2(n+2))}}}_{\Lambda_n}, e_1 \bigg) \ : \ n \in \bN \text{ such that } \alpha_n > 0 \bigg\},
    \end{equation*}
    and choose $E=((\Lambda_n,e_1))_{n\in S} \in \fF^o(\cP)$. We may assume that the indices are distinct since repetitions do not affect $a(E)$. If $G_{mn}$ are the blocks of $G_E$ in \eqref{eq:NC.Blaschke.Stein}, then \eqref{eq:cycle.delta.relation} yields
    \[
        G_{mn}e_1=
        \begin{cases}
            (1+\alpha_n^{-1})e_1,&m=n,\\
            e_1,&m\neq n.
        \end{cases}
    \]
    Consequently, $G_E (\oplus_{n \in S} \alpha_n e_1) = (1 + \sum_{n \in S} \alpha_n) y_E$.
    Since $\Lambda_E^{w_n}y_E$ is a nonzero multiple of $e_1$ in the $n$th summand alone, $\oplus_{n\in S}\alpha_ne_1$ belongs to $\cR_E$. In other words, $$G_E^{-1}y_E = \frac{\oplus_{n \in S} \alpha_n e_1}{1 + \sum_{n \in S} \alpha_n},$$ and so the determinant formula from \eqref{eqn:a(E).finite-dimensional} gives
    \begin{equation*}
        a(E)^2 = \frac{\det(G_E - y_E y_E^*)}{\det G_E} = 1 - y_E^* G_E^{-1} y_E = \frac{1}{1 + \sum_{n \in S} \alpha_n} > 0.
    \end{equation*}
    Taking the infimum over all finite $S$ gives
$a(\cP)=1/\sqrt{1+\alpha}>0$, and so $\cC(\cP)<\infty$. \Cref{thm:NC.Blaschke.condition} then provides the corresponding normalized NC Blaschke function at once.

    To identify this function, expand the geometric series in \eqref{eq:Blaschke.atom.family} to obtain
    \[
        \fB(Z)=\frac{1}{\sqrt{1+\alpha}}
        \left[I-\sum_{n\in\bN}\alpha_n
        \sum_{k\in\bN}\frac{Z^{w_n^k}}{(1+\alpha_n)^{k/2}}\right],
    \]
    so that $\|\fB\|_2 = 1$. Moreover, \eqref{eq:cycle.delta.relation} gives $\fB(\Lambda_n)=\fB(0)(I-E_{11})$. Putting this all together, we have shown that $\fB\in\cI(\cP)$ with $\|\fB\|_2=1$ and $\fB(0)=a(\cP)$. Equality in Cauchy--Schwarz therefore gives $\fB=a(\cP)^{-1}P_{\cI(\cP)}1$, which is precisely the normalized reconstruction in \Cref{thm:NC.Blaschke.condition}.

    If $(\alpha_n)$ has finite support then it gives a finite sum of rational functions in \eqref{eq:Blaschke.atom.family}. For infinite support, the coefficient matrix $(\fB_{w_mw_n})_{m,n\geq1}$ is diagonal with entries $-\fB(0)\alpha_n/(1+\alpha_n)$ and has infinite rank. Since the Hankel matrix of any rational NC power series has finite rank \cite[Chapter~2, Theorem~1.6]{Berstel-Reutenauer}, $\fB$ is nonrational.

    Finally, suppose $\fB=GH$ with $G,H\in\cS\cA(\fC_2)$. For $F\in\bH_2^2$ with $e_1^*F(\Lambda_n)e_1=0$, the cycle identity and Cauchy--Schwarz give
    \begin{equation}\label{eq:atom.coefficient.bound}
        \alpha_n|F(0)|^2 \leq \textstyle\sum_k|F_{w_n^k}|^2.
    \end{equation}
    Assign each $n$ with $\alpha_n>0$ to $H$ if $H(\Lambda_n)$ is singular, and to $G$ otherwise. Since $\ker\fB(\Lambda_n)=\bC e_1$, the former implies $H(\Lambda_n)e_1=0$, and the latter $e_1^*G(\Lambda_n)=0$. Let $s$ be the sum of the $\alpha_n$ assigned to $H$. Applying \eqref{eq:atom.coefficient.bound} to both $G, H$, we get
    \[
        \frac{1}{1+\alpha} =|G(0)H(0)|^2 \leq\frac{\|G\|_2^2\|H\|_2^2}{(1+s)(1+\alpha-s)}\leq\frac{1}{(1+s)(1+\alpha-s)}.
    \]
    Thus $s(\alpha-s)=0$, and equality forces the factor with empty assignment to be a unimodular constant. Hence $\fB$ is an atom.
\end{proof}

\section{Jordan jet constructions of unitary realizations}
\label{sec:minreal.zerojets}

We now turn to the commutative polydisk $\bD^d$. Recall that a rational function in $H^\infty(\bD^d)$ is \emph{inner} if its boundary values have modulus one almost everywhere on $\bT^d=(\partial\bD)^d$ with respect to Haar measure. Let $f$ be a rational inner function on $\bD^d$. A theorem
of Pfister \cite{Pfister1962} and Rudin and Stout \cite{RudinStout1965} asserts that $f$ admits a
representation
\begin{equation}\label{eq:RIF.representation}
f=\gamma z^\alpha\frac{\widetilde p}{p}.
\end{equation}
Here, $p$ is zero-free on $\bD^d$, $\gamma$ is a
unimodular constant, $\alpha\in\bN_0^d$, and
\[
\widetilde p(z)=z^{\deg p}\overline{p(1/\overline z)}
\]
is the reflection of $p$, where $\deg p$ denotes the multi-degree $(\deg_1 p, \dots, \deg_d p)$. For $d \leq 2$, $\cS\cA(\bD^d)$ coincides with the Schur class $\cS(\bD^d)$ of holomorphic functions bounded in modulus by one on $\bD^d$, and thus all RIFs are automatically Schur--Agler. Since the Schur--Agler class is closed under locally uniform convergence, the density of RIFs in the Schur class \cite[Theorem~5.5.1]{Rudin-Book-Polydisk} implies that not all RIFs are Schur--Agler. An explicit counterexample is found in \cite[Example~5.1]{Grinshpan-Kaliuzhnyi-Woerdeman}.

\subsection{Jordan jets and a determinantal representation}

To study minimal unitary realizations on $\bD^d$, we admit the
unitary colligation $U=\bsmallmat{A&B\\C&D}$ on $\bC\oplus\cH$,
where $\cH=\bigoplus_{j=1}^d\cH_j$ and the coordinate spaces
$\cH_j$ need not have the same dimension. In this section, $Q_j$
denotes the orthogonal projection onto $\cH_j$, so that
\begin{equation}\label{eq:coordinate.profile.decomp}
    \widehat Q(z)=\sum_{j=1}^d z_j Q_j
    =\diag(z_1I_{\cH_1},\ldots,z_dI_{\cH_d}).
\end{equation}
For $n_j=\dim\cH_j<\infty$, the \emph{coordinate profile} of $U$
is $(n_1,\ldots,n_d)$ and the size of $U$ is $1+\sum_j n_j$.
We refer to RIFs in $\cS\cA(\bD^d)$ as SARIFs. Every SARIF
admits a finite-dimensional unitary realization
\cite[Theorem~2.9]{Knese2011}.

For any holomorphic function $G$ (scalar or vector-valued),
write $G_\alpha$ for its Taylor coefficient at $z^\alpha$. As before,
for $V(z)=[I-D\widehat Q(z)]^{-1}C$ and
$F_U(z)=A+B\widehat Q(z)V(z)$, we have
\begin{equation}\label{eq:commutative.state.identity}
    U\bmat{1\\\widehat Q(z)V(z)}=\bmat{F_U(z)\\V(z)}.
\end{equation}
Applying $U^*$ gives
\begin{equation}\label{eq:jet.algorithm.adjoint}
    C^*V=1-\overline A F_U,\quad
    [D^*-\widehat Q]V=-B^*F_U.
\end{equation}
At a zero $\lambda$ of $F_U$ of order $m_\lambda$, the
coefficients $v_\alpha^\lambda=\partial^\alpha V(\lambda)/\alpha!$
satisfy the normalized Jordan jet equations of
\Cref{thm:commutative.spectral.char.zero.orders}:
\begin{equation}\label{eq:jet.algorithm.Jordan}
    [D^*-\widehat Q(\lambda)]v_\alpha^\lambda
    =\sum_{j \, : \, \alpha_j > 0} Q_jv_{\alpha-e_j}^\lambda,\quad
    C^*v_\alpha^\lambda=\delta_{\alpha,0},\quad \forall 0 \leq |\alpha|<m_\lambda.
\end{equation}
Conversely, for the Taylor coefficients of $V$ these equations
imply the vanishing of the corresponding coefficients of $F_U$,
by \eqref{eq:jet.algorithm.adjoint} and
$|A|^2+BB^*=1$. Moreover, the $v_\alpha$'s can be obtained recursively: start with $v_0^\lambda= [I-D\widehat Q(\lambda)]^{-1} C$ and define
\begin{equation}\label{eq:jet.algorithm.jet.recurrence}
    \begin{aligned}
        [I-D\widehat Q(\lambda)]v_\alpha^\lambda=D\sum_{j \, : \, \alpha_j > 0} Q_jv_{\alpha-e_j}^\lambda,\quad \forall |\alpha|>0.
    \end{aligned}
\end{equation}
In particular, at the origin, we write $v_\alpha := v_\alpha^0$ and obtain $v_0 = C$, $(F_U)_0 = A$,
\begin{equation}\label{eq:jet.algorithm.origin.recurrence}
    v_\alpha=D\sum_{j \, : \, \alpha_j > 0}Q_j v_{\alpha-e_j} \qand (F_U)_\alpha=B\sum_{j \, : \, \alpha_j > 0} Q_j v_{\alpha-e_j},
        \quad \forall |\alpha|>0.
\end{equation}
These relationships force constraints on any unitary realizing $F_U$, and therefore we exploit this structure to obtain a concrete realization at a desired profile. The following theorem, which generalizes the determinant calculation in \eqref{eq:blaschke.from.determinant}, enables us to recover the transfer function directly once such a unitary is constructed.

\begin{proposition}\label{thm:jet.algorithm.SARIF}\label{thm:jet.algorithm.Fd}
    Let $U=\bsmallmat{A&B\\C&D}$ be a finite-dimensional unitary colligation on $\bC\oplus\cH$ with a prescribed coordinate profile. Then
    \begin{equation}\label{eq:jet.algorithm.determinant}
        F_U(z)=\det U\,\frac{\det(D^*-\widehat Q(z))}{\det(I-D\widehat Q(z))},\quad \forall z\in\bD^d.
    \end{equation}
    In particular, if $f=q/p$ is a SARIF in reduced form, then
    $F_U=f$ if and only if
    \[
        p\,\det U\,\det(D^*-\widehat Q)=q\,\det(I-D\widehat Q).
    \]
\end{proposition}

\begin{proof}
    Unitarity gives $AC^*+BD^*=0$ and $CC^*+DD^*=I$, and so
    \[
        U\bmat{1&-C^*\\0&\widehat Q-D^*}
        =\bmat{A&B\widehat Q\\C&D\widehat Q-I}.
    \]
    Taking determinants and using the Schur complement on the
    right gives \eqref{eq:jet.algorithm.determinant} at once. The final assertion then follows
    by cross-multiplication.
\end{proof}

\subsection{Constructing unitary realizations from Jordan jets}\label{app:unitary.F4}

Consider the following family of SARIFs, defined for $d\geq 3$:
\begin{equation}\label{eq:definition.F_d}
    F_d=q_d/p_d,\quad p_d=d-\sum_{j=1}^d z_j,\quad
    q_d=\widetilde p_d=d\prod_{j=1}^d z_j-\sum_{j=1}^d\prod_{k\ne j}z_k.
\end{equation}
That $F_d\in\cS\cA(\bD^d)$ for every $d\geq3$ follows from
\cite[Corollary~5.7]{Grinshpan-Kaliuzhnyi-Woerdeman}.
Now, $F_d$ is invariant if we cycle the variables, i.e., $F_d(z_1,\dots, z_d) = F_d(z_{j+1},\dots z_{j+d})$ for any $j$, where the sum $j + k$ in the coordinate subscript is taken modulo $d$. We therefore seek realizations respecting the cyclic permutation of the coordinate spaces. More precisely, we take $A=0$, $\cH_j=\bC^{d-1}$ and impose
\begin{equation*}
    C_j = Q_j C = c, \quad B_j = B|_{\cH_j} = b, \quad D_{jl} = Q_jD|_{\cH_l}=D_{l-j}, \quad \forall 1 \leq j,l \leq d,
\end{equation*}
with each coordinate space identified with $\bC^{d-1}$ and the block subscripts read modulo $d$. In particular, the desired unitary $U_d$ with coordinate profile $(d-1,\dots,d-1)$ has the \emph{cyclic} form
\begin{equation}\label{eq:Fd.cyclic.proposed.unitary}
    U_d = \begin{bmatrix}
        0 & b & b & \dots & b \\ c & D_0 & D_1 & \dots & D_{d-1} \\ c & D_{d-1} & D_0 & \dots & D_{d-2} \\ \vdots & \vdots & \vdots & \ddots & \vdots \\ c & D_1 & D_2 & \dots & D_0
    \end{bmatrix}.
\end{equation}
In general, unitary realizations cannot be determined uniquely even when the coordinate profile is prescribed. As a result, to simplify the search for an exact unitary realization for \(F_d\), we impose these additional restrictions. In particular, this method is not guaranteed to generalize for a general SARIF, but it works effectively for $F_3$, $F_4$ and $F_5$ as we now show.

Suppose that $U_d$ as in \eqref{eq:Fd.cyclic.proposed.unitary} realizes $F_d$. Here is how the Jordan jets impose restrictions on $U_d$. Summing \eqref{eq:jet.algorithm.origin.recurrence} over $|\alpha|=k$ for any fixed $k \in \bN$, we obtain
\begin{align*}
    \sum_{|\alpha| = k} v_\alpha = D \sum_{j = 1}^d Q_j \sum_{\substack{|\alpha| = k \\\alpha_j > 0}} v_{\alpha - e_j} = D \sum_{j = 1}^d Q_j \sum_{|\beta| = k - 1} v_\beta = D \sum_{|\beta| = k -1} v_\beta.
\end{align*}
Since $v_0 = C$, continuing this process $k-1$ more times yields $\sum_{|\alpha| = k} v_\alpha = D^k C$ for all $k \in \bN_0$. Since $F_d$ has a zero of order $d-1$ at $0$, summing the Jordan jet equations \eqref{eq:jet.algorithm.Jordan} similarly yields
\[
    D^*D^kC=D^{k-1}C,\quad C^*D^kC=0,\quad \forall 1\leq k\leq d-2.
\]
As $C^*C=1$, it follows that $$\ip{D^jC,D^kC}=\delta_{jk}, \quad \forall0\leq j,k\leq d-2.$$ Furthermore, summing the coefficients of degree $d-1$ in $F_d$ and using \eqref{eq:jet.algorithm.origin.recurrence} gives $BD^{d-2}C=-1$. Since $\|B\|=\|D^{d-2}C\|=1$, Cauchy--Schwarz then shows that $D^{d-2}C=-B^*$. Also, $DB^*=0$ gives $D^{d-1}C=0$. By the cyclic form of $U_d$ in \eqref{eq:Fd.cyclic.proposed.unitary}, each $D^kC$ has the same component in each $\cH_j$. Consequently, the orthonormality of $C,DC,\ldots,D^{d-2}C$ implies that
\[
    \left\{\sqrt d\,Q_jD^kC : 0\leq k\leq d-2\right\}
\]
is an orthonormal basis for $\cH_j=\bC^{d-1}$ for every
$1\leq j\leq d$. Thus, by choosing the same basis in each $\cH_j$, we may assume that
\[
    D^kC=\frac{1}{\sqrt d}\bmat{e_{k+1}& \cdots & e_{k+1}}^t,
    \quad \forall 0\leq k\leq d-2.
\]
In particular, the identities $D^{d-2}C=-B^*$ and
$D^{d-1}C=0$ obtained above give
\begin{equation}\label{eq:jet.algorithm.Fd.cyclic}
    c=\frac{e_1}{\sqrt d},\quad
    b=-\frac{e_{d-1}^*}{\sqrt d},\quad
    \sum_{r=0}^{d-1}D_r=S_{d-1} = \begin{bmatrix}
        0 & 0 & \dots & 0 \\ 1 & 0 & \ddots & \vdots \\  & \ddots & \ddots & 0 \\ 0 & & 1 & 0
    \end{bmatrix}.
\end{equation}
With these choices, $C^*C=1$ and $C^*D=0$ follow automatically. Thus, comparing the remaining blocks in $U_d^*U_d=I$, we find that $U_d$ is unitary if and only if
\begin{equation}\label{eq:jet.algorithm.Fd.unitarity}
    \sum_{r=0}^{d-1}D_r^*D_{r+s} =\delta_{s,0}I_{d-1}-b^*b, \quad \forall 0\leq s<d.
\end{equation}
To further simplify the choice of the blocks $D_r$, we first exploit the fact that $F_d(z)=0$ whenever at most $d-2$ coordinates of $z$ are nonzero. In particular, $F_d(te_j)=0$ for every $t\in\bD$. Since $\widehat Q(te_j)=tQ_j$, the origin recurrence gives $$Q_jv_{ke_j}=D_0^kc \qand (F_{U_d})_{(k+1)e_j}=bD_0^kc, \quad \forall k \in \bN_0.$$ Thus
\begin{equation}\label{eq:jordan.jet.te_j}
    0 = F_d(t e_j) = t b (I - t D_0)^{-1} c = \sum_{k \in \bN_0} t^{k+1} b D_0^k c, \quad \forall t \in \bD.
\end{equation}
Consequently we have $bD_0^kc=0$ for all $k\in\bN_0$. Thus, we can ensure these identities by taking $D_0$ upper triangular. Moreover, since $p_d$ and $q_d$ are relatively prime, \Cref{thm:jet.algorithm.SARIF} implies that $p_d$ divides $\det(I-D\widehat Q)$. Restricting to $z=te_j$ shows that $d-t$ divides $\det(I_{d-1}-tD_0)$. Thus, $1/d$ is an eigenvalue of $D_0$, and so we seek upper triangular blocks $D_0$ with all diagonal entries equal to $1/d$. We now determine suitable remaining blocks using \eqref{eq:jet.algorithm.Fd.unitarity} and further coefficient equations wherever necessary, and verify the resulting realizations using \Cref{thm:jet.algorithm.SARIF}.

\subsubsection{A \texorpdfstring{$7\times7$}{7-by-7}
minimal unitary realization of \texorpdfstring{$F_3$}{F3}}

By the discussion following \eqref{eq:jet.algorithm.Fd.unitarity}, choose $D_0=\frac{1}{3} \bsmallmat{1 & 1 \\ 0 & 1}$ so that $(3D_0-S_2)^*(3D_0-S_2)=2I_2$. Since $D_1+D_{-1}=S_2-D_0$, \eqref{eq:jet.algorithm.Fd.unitarity} for $s=0$ gives
\begin{align*}
    (D_1-D_{-1})^*(D_1-D_{-1})
    &=2(I_2-b^*b-D_0^*D_0)
    -(S_2-D_0)^*(S_2-D_0) =\frac23 I_2.
\end{align*}
A suitable choice turns out to be $D_1-D_{-1}=(3D_0-S_2)/\sqrt3$,
giving
\begin{equation}\label{eq:F3.choices}
    D_0=\frac13\bmat{1&1\\0&1},\quad
    D_{\pm 1}=\frac16\bmat{
        -1\pm\sqrt3&-1\pm\sqrt3\\
        3\mp\sqrt3&-1\pm\sqrt3}.
\end{equation}
Also, substituting these into \eqref{eq:jet.algorithm.Fd.unitarity} verifies unitarity of $U_3$ with these blocks. One then directly computes $\det U_3=-1$, $$\det(I-D\widehat Q)=\frac{p_3(p_3-q_3)}{9} \qand \det(D^*-\widehat Q)=\frac{-q_3(p_3-q_3)}{9}.$$ Thus, \Cref{thm:jet.algorithm.SARIF}
confirms that $F_{U_3}=F_3$. The determinant identities here and in the next two examples can be verified by exact arithmetic on $\{0,\ldots,d-1\}^d$, since both sides have degree at most $d-1$ in each variable. Moreover, the coordinate lower
bound $n_j\geq2$ for $F_3$ \cite[Theorem~2.11]{Knese2011}
shows that $U_3$ is minimal.

\subsubsection{A \texorpdfstring{$13\times13$}{13-by-13}
unitary realization of \texorpdfstring{$F_4$}{F4}}

Following the choice of $D_0$ for $F_3$, we take
$D_0=\frac{1}{4} \bsmallmat{1 & 0 & 1 \\ 0 & 1 & 0 \\ 0 & 0 & 1}$. Since $F_4(t_1e_1+t_2e_3)=0$, comparing the coefficient of $t_1t_2$ using \eqref{eq:jet.algorithm.origin.recurrence} gives
$2bD_2c=0$, for which we make the stronger choice
$(D_0+D_2)e_1=0$. Taking the alternating sum of the
equations in \eqref{eq:jet.algorithm.Fd.unitarity},
we obtain
\[
    [2(D_0+D_2)-S_3]^*[2(D_0+D_2)-S_3]=I_3.
\]
By our choice, the unitary $2(D_0+D_2)-S_3$ sends
$e_1$ to $-e_2$. Choosing the unitary that interchanges $e_1,e_2$ with a minus sign and fixes $e_3$, we obtain
\[
    D_0=\frac14\bmat{1&0&1\\0&1&0\\0&0&1},\quad
    D_2=\frac14\bmat{-1&-2&-1\\0&-1&0\\0&2&1}.
\]
Since $D_1+D_{-1}=S_3-D_0-D_2$, subtracting the
equations in \eqref{eq:jet.algorithm.Fd.unitarity}
for $s=0,2$ gives
\begin{align*}
    (D_1-D_{-1})^*(D_1-D_{-1})
    &=I_3-(D_0-D_2)^*(D_0-D_2)\\
    &=\frac14\bmat{1\\-1\\1}\bmat{1&-1&1}
      +\frac12\bmat{1\\0\\-1}\bmat{1&0&-1}.
\end{align*}
Moreover, since $F_4(t_1e_1+t_2e_2)=0$, comparing the coefficient of $t_1^2t_2$ in \eqref{eq:jet.algorithm.origin.recurrence} gives
\[
    b(D_0D_1+D_1D_{-1}+D_{-1}D_0)c
    =bD_1D_{-1}c=0,
\]
where the equality follows from $D_0c=c/4$,
$bD_0=b/4$ and $b(D_1+D_{-1})c=0$.
A suitable choice turns out to be
\[
    D_1-D_{-1}
    =\frac1{2\sqrt3}\bmat{1\\-1\\1}\bmat{1&-1&1}
    -\frac i2\bmat{0\\1\\1}\bmat{1&0&-1},
\]
giving
\begin{equation}\label{eq:F4.phase.blocks}
    D_{\pm 1}=\frac14\bmat{
        \pm\rho&1\mp\rho&\pm\rho\\
        2\mp\rho\mp i&\pm\rho&\mp\rho\pm i\\
        \pm\rho\mp i&1\mp\rho&-1\pm\rho\pm i},
    \qquad \rho=\frac1{\sqrt3}.
\end{equation}
Also, substituting these into
\eqref{eq:jet.algorithm.Fd.unitarity} verifies unitarity
of $U_4$ with these blocks. One then directly computes
$\det U_4=1$, $\det(I-D\widehat Q)=p_4(p_4-q_4)^2/64$ and $\det(D^*-\widehat Q)=q_4(p_4-q_4)^2/64$. Thus, \Cref{thm:jet.algorithm.SARIF} confirms that
$F_{U_4}=F_4$.

\subsubsection{A \texorpdfstring{$21\times21$}{21-by-21}
unitary realization of \texorpdfstring{$F_5$}{F5}}
\label{app:unitary.F5}

Following the form of $D_0$ in the preceding examples,
we take $D_0=(I_4-e_1e_4^*)/5$. Using numerical checks involving similar
computations with the Jordan jet equations and
\eqref{eq:jet.algorithm.Fd.unitarity}, we obtain the
following exact blocks. Let $\alpha=\sqrt5$, $\beta=\sqrt{10+2\sqrt5}$, $\gamma=\sqrt{10-2\sqrt5}$, and choose
\[
    20D_1=\bmat{
        -1-\alpha-i\beta&-2\alpha&i(\beta-\gamma)&1-\alpha-i\gamma\\
        5+\alpha-i\beta&-1+\alpha-i\gamma&2\alpha&i(\beta-\gamma)\\
        i(\beta+\gamma)&5+\alpha+i\beta&-1+\alpha-i\gamma&-2\alpha\\
        -i(\beta+\gamma)&i(\beta+\gamma)&5+\alpha-i\beta&-1-\alpha-i\beta
    }.
\]
The block $D_2$ is obtained from $D_1$ by replacing
$(\alpha,\beta,\gamma)$ with $(-\alpha,\gamma,-\beta)$,
and $D_{-r}=\overline{D_r}$ for $r=1,2$.
Note that $\sum_{r=0}^4D_r=S_4$. Moreover, using
\[
    \alpha^2=5,\quad \beta^2+\gamma^2=20,\quad
    \beta\gamma=4\alpha,\quad
    \alpha\beta=\beta+2\gamma,\quad
    \alpha\gamma=2\beta-\gamma,
\]
direct substitution into \eqref{eq:jet.algorithm.Fd.unitarity}
verifies unitarity of $U_5$ with these blocks.
One then directly computes $\det U_5=1$,
\[
    \det(I-D\widehat Q)=\frac{p_5(p_5+q_5)^3}{625}
    \qand
    \det(D^*-\widehat Q)=\frac{q_5(p_5+q_5)^3}{625}.
\]
Thus, \Cref{thm:jet.algorithm.SARIF} confirms that
$F_{U_5}=F_5$.

\section*{Acknowledgments}

The authors thank Robert T. W. Martin, Greg Knese, 
and Maximilian Tornes for fruitful discussions and valuable comments.

\bibliographystyle{plain}
\bibliography{references}

\end{document}